\documentclass[11pt]{amsart}
\usepackage{amsmath,amssymb,amsthm,mathtools,mathrsfs,comment}
\usepackage{microtype}
\usepackage[margin=1.12in]{geometry}
\usepackage{tikz-cd}
\usepackage{lipsum}
\usepackage[colorlinks=true,linkcolor=blue,citecolor=blue,urlcolor=blue]{hyperref}
\numberwithin{equation}{section}

\theoremstyle{plain}
\newtheorem{theorem}{Theorem}[section]
\newtheorem{proposition}[theorem]{Proposition}
\newtheorem{lemma}[theorem]{Lemma}
\newtheorem{corollary}[theorem]{Corollary}
\newtheorem{claim}[theorem]{Claim}

\newtheorem{maintheorem}{Theorem}

\theoremstyle{definition}
\newtheorem{definition}[theorem]{Definition}

\theoremstyle{remark}
\newtheorem{remark}[theorem]{Remark}

\newcommand{\eps}{\varepsilon}
\newcommand{\ddbar}{\sqrt{-1}\,\partial\bar\partial}
\newcommand{\Ric}{\operatorname{Ric}}
\newcommand{\tr}{\operatorname{tr}}
\newcommand{\C}{\mathbb C}
\newcommand{\R}{\mathbb R}

\newcommand{\cP}{\mathcal P}
\newcommand{\cQ}{\mathcal Q}
\newcommand{\Rm}{\operatorname{Rm}}
\newcommand{\Kpair}{K_{(\overline M,D)}}

\title{Complete K\"ahler--Einstein cusps over Ricci-flat manifolds}
\author{Longteng Chen \and Zehao Sha}


\begin{document}

\begin{abstract} 
Let $D$ be a smooth divisor in a compact complex manifold $\overline{M}$. Suppose that each connected component of $D$ admits a Ricci-flat K\"ahler metric and a holomorphic tubular neighborhood. We prove that $\overline M\setminus D$ admits a complete K\"ahler--Einstein metric with negative scalar curvature if and only if $K_{\overline M}+(1-\varepsilon) D$ is ample for some rational $\varepsilon>0$.

Near each end, such K\"ahler--Einstein metric is modelled on a K\"ahler--Einstein cusp metric defined on a negative holomorphic line bundle over a Ricci-flat K\"ahler manifold. On the model cusp, we establish the existence and uniqueness of complete solutions to the Dirichlet problem of complex Monge--Amp\`ere equations with arbitrary smooth boundary data, and determine their sharp asymptotics. Together, these results provide a complete quantitative description of the asymptotic geometry of canonical K\"ahler--Einstein metrics near isolated log canonical singularities obtained by contracting the components of $D$.
\end{abstract}

\maketitle
\setcounter{tocdepth}{1}
\tableofcontents

\section{Introduction} \label{sec:intro}

\subsection{Background}

A compact complex manifold $\overline M$ admits a K\"ahler--Einstein metric with negative Ricci curvature if and only if the canonical bundle $K_{\overline M}$ is ample, which is known as the celebrated Aubin--Yau theorem \cite{Aubin76KE,Yau78Calabi}. For a complete complex manifold $M$, especially in the case that $M=\overline M \setminus D$ for a divisor in $\overline M$, it is natural to seek an analogue of the existence of a complete K\"ahler--Einstein metric with negative Ricci curvature and to understand how the geometry of $D$ determines asymptotic behaviours of such metrics.

Let $D$ be a reduced divisor in $\overline M$ with simple normal crossing. A classical result of Kobayashi \cite{Kobayashi84} and Tian-Yau \cite{TY1987} establishes that $\overline M \setminus D$ admits a complete K\"ahler--Einstein metric $\omega$ with negative Ricci curvature in the case that the log canonical bundle $K_{\overline M}+D$ is ample. If $D$ is smooth, the adjunction formula gives
\begin{equation} \label{eq:intro-adjunction}
(K_{\overline M} + D)|_D \simeq K_D.
\end{equation}
In particular, $D$ carries a K\"ahler--Einstein metric $\omega_D$ with negative Ricci curvature. Moreover, $\omega_D$ describes the asymptotic behaviour of $\omega$ in the direction tangent to $D$, while in the normal direction $\omega$ is asymptotic to the Poincar\'e metric on the punctured disk (see also \cite{Schumacher1998}). A full asymptotic expansion on the potential in this setting was obtained by Rochon-Zhang \cite{RochonZhang12}.

\vspace{2mm}

In this paper, we consider the case when $D=D_1 \sqcup \cdots \sqcup D_m$ is a smooth divisor whose connected components admit a Ricci-flat metric. It follows from \eqref{eq:intro-adjunction} that $K_{\overline M}+D$ can not be ample in this case. Our goal is to determine in which case $\overline M \setminus D$ admits a complete K\"ahler--Einstein metric and study its asymptotic geometry towards $D$. In particular, under the above positivity condition, each normal bundle $N_{D_j /\overline{M}}$ is negative (see Lemma~\ref{lem:L-negative}). If $D_j$ has a holomorphic tubular neighborhood, we can therefore identify a neighborhood of $D_j$ with a neighborhood of the zero section in the total space of $N_{D_j /\overline{M}}$. Hence, the study of the asymptotic geometry of each end thus reduces to a local problem that can be formulated independently of the ambient space. Given a negative holomorphic line bundle over a compact Ricci-flat manifold, we seek to establish the existence of a complete K\"ahler--Einstein metric with negative Ricci curvature on punctured neighborhoods of the zero section, and to describe its asymptotical behavior towards the zero section.

When the base is a flat complex torus, Datar-Fu-Song \cite{DFS} established the existence and uniqueness of complete solutions to the Monge–Amp\`ere equation with arbitrary smooth Dirichlet boundary data. Subsequently, Fu-Hein-Jiang \cite{FHJ} determined the precise asymptotics of every complete negative K\"ahler-Einstein metric in comparison with the Calabi model metric near the zero section. A fundamental difficulty in extending such a result from a flat base to a non-flat Ricci-flat base is that the Calabi model has unbounded curvature, as observed in \cite[Section~2]{FHJ} and \cite[Section~1.2]{FHJclosing}. 

\subsection{Local existence and asymptotic geometry} \label{subsec:intro-ex}

Let $(D,\omega_D)$ be a compact connected Ricci-flat K\"ahler manifold of complex dimension $n-1$, with $n\geq2$, and let $\pi:L\to D$ be a negative holomorphic line bundle. Fix a Hermitian metric $h$ on $L$ whose dual metric has curvature form $\omega_D$, and regard $h$ as the squared fiber norm. Identifying $D$ with the zero section, define
\begin{equation}\label{eq:intro-model}
 x=(-\log h)^{-1},\qquad \omega_0=-(n+1)\ddbar\log(-\log h) \quad\text{on }\{0<h<1\}.
\end{equation}
The Calabi ansatz gives $\Ric(\omega_0)=-\omega_0$. This metric is complete at $D$ and has finite volume on any sufficiently small punctured neighborhood of $D$ (see \cite[Theorem~3.2]{FF} and \cite[Section~2]{FHJ}). Approaching $D$ corresponds to $x\to0$.

Fix $x_0>0$ sufficiently small, and let $E=\{0<x\leq x_0\}\subset L \setminus D$ and $Y_t=\{x=t\}$ for $0<t\leq x_0$. We write $Y=Y_{x_0}=\partial E$ for the outer boundary. Given $f\in C^\infty(Y,\mathbb R)$, consider the Dirichlet problem for the complex Monge--Amp\`ere equation
\begin{equation}\label{eq:CMA}
 \begin{cases}
 (\omega_0+\ddbar u)^n=e^u\omega_0^n & \text{on }E^\circ,\\
 \omega_0+\ddbar u>0,\\
 u|_Y=f.
 \end{cases}
\end{equation}
Every solution defines a K\"ahler--Einstein metric $\omega=\omega_0+\ddbar u$ with $\Ric(\omega)=-\omega$. Conversely, a K\"ahler--Einstein metric with this normalization has the canonical potential $u=\log(\omega^n/\omega_0^n)$ and satisfies the same Monge-Amp\`ere equation with boundary condition $f=\log(\omega^n/\omega_0^n)|_Y$.

\begin{maintheorem}[Existence and uniqueness]\label{thm:existence} 
For every $f\in C^\infty(Y,\mathbb R)$, the Dirichlet problem \eqref{eq:CMA} has a unique solution $u$, smooth up to $Y$, so that $\omega_0+\ddbar u$ is complete near $D$.
\end{maintheorem}

We next describe the asymptotic behavior of arbitrary complete K\"ahler-Einstein metrics near $D$. Replacing $h$ with $e^{-c}h$ gives a family of model K\"ahler-Einstein metrics by the Calabi ansatz. For $c\in\mathbb R$ and $x$ sufficiently small, the Calabi model potential relative to $\omega_0$ is
\begin{equation}\label{eq:Uc}
 U_c(x)=-(n+1)\log(1+cx),\qquad \omega_{c}:=\omega_0+\ddbar U_c.
\end{equation}
Let $g_0$ denote the Riemannian metric corresponding to $\omega_0$
\begin{maintheorem}[Asymptotics of solutions]\label{thm:asymptotics}
Let $\omega$ be a complete K\"ahler--Einstein metric on $E$ satisfying $\Ric(\omega)=-\omega$. Let $u=\log(\omega^n/\omega_0^n)$. Then, there is a unique $c\in\mathbb R$ such that, for every integer $k\geq0$,
\begin{equation}\label{eq:sharp-main}
 \bigl|(\nabla^{g_0})^k(u-U_c)\bigr|_{g_0} \leq C_k x^{-\frac n2+\frac14-\frac k2} \exp\!\left(-\frac{2\sqrt{\lambda_1}}{\sqrt{x}}\right).
\end{equation}
Here $\lambda_1>0$ is the first positive eigenvalue of $-\Delta_{\omega_D}$. 
\end{maintheorem}

Here, Theorem~\ref{thm:asymptotics} gives the same sharp rate for a compact Ricci-flat base compared with \cite{FHJ}. Together, Theorems~\ref{thm:existence} and~\ref{thm:asymptotics} show that every complete solution of \eqref{eq:CMA} approaches the uniquely scaled Calabi model potential. The remainder in \eqref{eq:sharp-main}, together with all its covariant derivatives, decays faster than every power of $x$. The parameter $c$ is determined by $\omega$ and the initial choice of $h$.

\vspace{2mm}

We next describe the geometry of such ends precisely. Let $\omega$ satisfy the hypotheses of Theorem~\ref{thm:asymptotics}. Write $g$ and $g_D$ for the Riemannian metrics associated with $\omega$ and $\omega_D$, respectively. We extend $g$ smoothly across $Y$ to a Riemannian manifold $M$.

\begin{maintheorem}[Geometry of cusp ends]\label{thm:cusp-end-geometry}
Keep the geometric setting as in Theorems \ref{thm:existence} and \ref{thm:asymptotics}. Then the following holds:
\begin{enumerate}
    \item $E$ has finite volume and as $R \to \infty$,
    \begin{equation}
      C^{-1}\exp\!\left(-n\,\sqrt{\frac2{n+1}}\,R\right)  \le \operatorname{Vol}_g\{p\in E:d_g(p,Y)>R\}\le C\exp\!\left(-n\,\sqrt{\frac2{n+1}}\,R\right)
    \end{equation}
 holds for some uniform constant $C\ge 1$.   
    \item Let $p_j\in E$ satisfy $t_j:=x(p_j)\to0$ and $\pi(p_j)\to q\in D$. Then
    \begin{equation}
    \left(M,\frac{g}{(n+1)t_j},p_j\right)\longrightarrow (D\times\R,g_D+ds^2,(q,0)),
    \end{equation}
    in the pointed Gromov--Hausdorff topology.

    \item As $x(p) \to 0$ uniformly,
    \begin{equation}
      \operatorname{inj}_g(p)=\pi\sqrt{2(n+1)}\,x(p)(1+o(1)).   
    \end{equation}
    
    \item The following conditions are equivalent:
    \begin{equation} \label{eq:intro-curvature-end}
     g_D\text{ is flat}\quad\Longleftrightarrow\quad\sup_E|\Rm(g)|_g<\infty\quad\Longleftrightarrow\quad \int_E|\Rm(g)|_g^n\,dV_g<\infty.
    \end{equation}
\end{enumerate}
\end{maintheorem}

In complex dimension three, a ball quotient cusp over an abelian surface has potential $-4\log(-\log h)+O(1)$ relative to a smooth background metric \cite[Example~2]{DNGGCorr26}. The same leading term occurs on the punctured disk bundle of $\mathcal O_S(-1)$ over a smooth quartic K3 surface $S\subset\mathbb P^3$, by \eqref{eq:intro-model} and Theorem~\ref{thm:asymptotics}. In particular, the complete K\"ahler--Einstein cusp over abelian surfaces has bounded curvature, while over K3 surfaces it has unbounded curvature (see Table~\ref{tab:cusp-curvature} for more examples).

\subsection{A global existence criterion}

We return to the existence problem on the complement of a smooth divisor in a compact complex manifold, as we introduced at the beginning.

Let $\overline M$ be a compact complex manifold of complex dimension $n \ge 2$, and let $D=D_1\sqcup \cdots \sqcup D_m $ be a smooth reduced divisor with connected components $D_j$. Write $M = \overline M \setminus D$. Suppose that each $D_j$ is K\"ahler and $c_1(D_j)=0$ in $H^2(D_j,\mathbb R)$. We further assume that each $D_j$ admits a \emph{holomorphic tubular neighborhood}, namely, a neighborhood of $D_j$ biholomorphic to a neighborhood of the zero section in $N_{D_j/\overline M}$ by a map restricting the identity on $D_j$ (see Remark~\ref{rk:holo-nbd}).

\begin{maintheorem} \label{thm:iff}
  In the above setting, the following conditions are equivalent:
  \begin{enumerate}
    \item $M$ admits a unique complete K\"ahler--Einstein metric with $\operatorname{Ric}(\omega)=-\omega$, and
    \begin{equation}
    \int_M \omega^n =(2\pi)^n (K_{\overline M}+D)^n.
    \end{equation}
    \item The $\mathbb Q$-divsor $K_{\overline M}+(1-\eps)D$ is ample for some $\eps \in \mathbb Q_{>0}$.
  \end{enumerate}
  Moreover, near each $D_j$, $\omega$ satisfies the conclusion of Theorem~\ref{thm:cusp-end-geometry}.
\end{maintheorem}

In complex dimension $2$, the implication $(2)\implies (1)$ follows from \cite[Theorem~1]{Kobayashi1984}. For related results in arbitrary dimension, see also \cite{Wu2008,BG2014,DangVu2025}. Under condition $(2)$, our local analysis shows that the canonical K\"ahler--Einstein metric constructed by Berman-Guenancia \cite[Theorem~3]{BG2014} is complete and has the precise asymptotic behavior described in Theorem~\ref{thm:asymptotics} and Theorem~\ref{thm:cusp-end-geometry}. Conversely, the existence of a K\"ahler--Einstein metric on $M$ already implies $(2)$, even without assuming completeness.

Finally, we consider the compactification of complete K\"ahler--Einstein manifolds with finitely many ends as in Section~\ref{subsec:intro-ex}. In an analogue of \cite{Mok2012}, we obtain two canonical compactification of $M$. Patching the zero sections to each end gives a smooth compactification $(\overline M, D)$, while the birational morphism $\mu: \overline M \to X$ contracts each $D_j$ to a point $p_j$ which is a log canonical singularity of a normal projective variety $X$ with ample canonical divisor. Both the compactifications are uniquely determined by the complex structure of $M$. Their boundaries have a natural geometric interpretation (see Section~\ref{subsec:compactification} for more details).

\subsection{Outline of proof}
In Section \ref{sec:geometry}, we first present the notation and conventions used throughout the paper. We then introduce the notion of a cuspidal neighborhood, which provides the geometric setting for localizing our estimates at the small scale $x^{\frac12}$. 
As a consequence, we highlight the general curvature decay estimate
\begin{equation*}
    |(\nabla^{g_0})^k\Rm(g_0)|_{g_0}\lesssim x^{-1-\frac{k}{2}},
\end{equation*}
which holds when the base manifold is generically Ricci-flat.

Then the paper is organized into four main parts:
\begin{enumerate}
    \item \label{Outline:1} Section~\ref{sec:construction of sol}: Construction of a solution $u$ to the Dirichlet problem \eqref{eq:CMA}, whose induced metric is bi-Lipschitz equivalent to the reference metric, via approximation by solutions on truncated domains.
    \item \label{Outline:2} Section~\ref{sec:asymptotic x^infty}, Appendix~\ref{sec:sharp}: Derivation of sharp asymptotic estimates for $u$, establishing its precise decay rate towards the cusp end.
    \item \label{Outline:4} Section~\ref{sec:geometry of cusp}: A detailed quantitative description of the geometry of the cuspidal ends, including volume and injectivity radius estimates, as well as the characterization of pointed Gromov--Hausdorff limits at various scales.
    \item \label{Outline:3} Section~\ref{sec:compactification}: Establishment of an algebro-geometric criterion for the existence of negatively curved K\"ahler--Einstein metrics with cuspidal ends.
\end{enumerate}

(\ref{Outline:1}): 
We briefly outline the proof of Theorem~\ref{thm:existence}. The existence of a solution $u$ to \eqref{eq:CMA} follows essentially from \cite[Theorem~1.1]{GuanLi}. More precisely, for each sufficiently small $\varepsilon>0$, we truncate the cusp end along the level set $\{x=\varepsilon\}$, obtaining a compact K\"ahler manifold with boundary $(M_\varepsilon,\omega_0)$, where
\begin{equation*}
    M_\varepsilon=\{\varepsilon\le x\le x_0\}.
\end{equation*}
We then solve the Dirichlet problem \eqref{eq:CMA} on $M_\varepsilon$. We retain the prescribed boundary value $f$ on the upper boundary $Y$. Choose $c_->0$ sufficiently large so that $\max_Y(U_{c_-}-f)<-2$ and prescribe $U_{c_-}|_{\{x=\varepsilon\}}$ as the Dirichlet boundary data on the lower boundary. By the choice of $c_-$, we can construct an extension $S_K$ of $f$ to $M_\varepsilon$ such that $S_K>U_{c_-}$ in a sufficiently small collar neighborhood of $Y$, while $S_K\le U_{c_-}$ outside a slightly larger collar neighborhood. Moreover, $S_K$ can be chosen to satisfy
\begin{equation*}
    \begin{split}
        \frac{(\omega_0+\ddbar S_K)^n}{\omega_0^n}\ge e^{S_K}.
    \end{split}
\end{equation*}
Consequently, the function $\max\{S_K,U_{c_-}\}$ defines a viscosity subsolution to \eqref{eq:CMA} on $M_\varepsilon$ with the prescribed boundary values. The existence of a solution $u_\varepsilon$ to the Dirichlet problem on $M_\varepsilon$ then follows from \cite[Theorem~1.1]{GuanLi}.

Following the argument \cite{GuanLi}, adapted to the small scale $\sqrt{\varepsilon}$, we establish uniform $C^0$ estimates on $M_\varepsilon$ and $C^1$ estimates along the boundary $\partial M_\varepsilon$ for the approximate solutions $u_\varepsilon$. 
In Subsection~\ref{sec:gradient-estimate}, we establish precise gradient estimates for $u_\varepsilon$ under the prescribed boundary conditions, which constitute the key step in our analysis. The maximum principle then yields the uniform estimate $|\partial u_\varepsilon|_{g_0}\lesssim x^{\frac{1}{2}}$ on $M_\varepsilon$ with constants independent of $\varepsilon$. With these uniform $C^0$ and $C^1$ estimates in hand, we adapt the argument of \cite{GuanLi} at the small scale $\sqrt{\varepsilon}$ to obtain a uniform bound for $(\nabla^{g_0})^2u_\varepsilon$ along $\partial M_\varepsilon$. Combined with the Chern--Lu inequality and the maximum principle, this yields a uniform global $C^2$ estimate on $M_\varepsilon$ in the spirit of Yau's classical second-order estimate.

Letting $\varepsilon\to 0$, the uniform $C^k$ estimates ($k=0,1,2$) for $u_\varepsilon$, together with the Evans--Krylov estimates for the complex Monge--Amp\`ere equation, allow us to extract a subsequence converging to a global solution $u$ of \eqref{eq:CMA}, which inherits the same uniform $C^k$ bounds ($k=0,1,2$). Standard elliptic Schauder estimates then yield the polynomial decay estimates $ |(\nabla^{g_0})^k u|_{g_0}\lesssim x^{1-\frac{k}{2}}.$ However, these decay rates are far from optimal.

(\ref{Outline:2}):
To obtain sharper decay estimates, we need to refine the $C^0$ bound for $u$. In Section~\ref{sec:asymptotic x^infty}, we develop an asymptotic expansion of $u$ in powers of $x$. In Subsection~\ref{sec:natural}, we establish the asymptotic decay $x^{-\frac12}|\partial u|_{g_0}+|\ddbar u|_{g_0}=o(1)$ as we approach the cuspidal end. To this end, we first establish the uniqueness of Calabi--Yau metrics on $D\times\C$ admitting bounded K\"ahler potentials. We then argue by contradiction. If the desired $o(1)$ decay fails, a suitable rescaling around a sequence of points where the decay estimate is violated yields, after passing to a subsequence, a non-trivial Calabi--Yau metric on $D\times\C$ with a bounded K\"ahler potential. This contradicts the uniqueness result established at the beginning of the subsection.

Let $(\mathcal{R}_{\theta})_{\theta\in\mathbb S^1}$ denote the natural circle action on $L$. In Subsection \ref{subsec: strong estimate on theta direction}, following the approach of \cite{FHJ}, we establish rapid decay estimates for $\mathcal{L}_{\partial_\theta}u$. Consequently, it suffices to study the circle average of $u$, defined by
\begin{equation*}
    \overline{u}=\frac{1}{2\pi}\int_{\mathbb S^1}\mathcal{R}_\theta^\ast u\,d\theta.
\end{equation*}
Since $\overline{u}$ is invariant under the circle action generated by $\partial_\theta$, it follows from \cite[Lemma~2.5]{FHJ} that
\begin{equation*}
    (\Delta_{\omega_0}-\operatorname{Id})\overline{u}=\frac{1}{n+1}\left(x^2\overline{u}_{xx}+(n+1)x\overline{u}_x-(n+1)\overline{u}+x^{-1}\Delta_{\omega_D}\overline{u}\right).
\end{equation*}
Introducing the logarithmic coordinate
\begin{equation*}
      \rho=-\sqrt{\frac{n+1}{2}}\log x,
\end{equation*}
we can rewrite the above identity as
\begin{equation*}
    (\Delta_{\omega_0}-\operatorname{Id})\overline{u}=\frac{1}{2}\overline{u}_{\rho\rho}-\frac{n}{\sqrt{2(n+1)}}\overline{u}_\rho-\overline{u}+\frac{1}{(n+1)x}\Delta_{\omega_D}\overline{u}.
\end{equation*}
The dominated term of operator $\Delta_{\omega_0}-\operatorname{Id}$ applying on $\overline u$ is $\partial_\rho^2+\frac{1}{(n+1)x}\Delta_{\omega_D}$. Near $\{x=t\}$, this dominated term can be regarded as 
\begin{equation*}
    \frac{1}{t}\partial_{\rho t^{-1/2}}^2+\frac{1}{(n+1)x}\Delta_{\omega_D}.
\end{equation*}
The elliptic operator $\Delta_{\omega_0}-\operatorname{Id}$ can be approximated by an elliptic operator whose principal part is $\frac{1}{t}(\partial_s^2+\Delta_{g_D})$. Here, $\partial_s^2+\Delta_{g_D}$ coincides with the Laplacian associated with the cylindrical metric $ds^2+g_D$. The Schauder estimates established in \cite{HT20} will then allow us to derive the desired bound.

In Subsection \ref{subsec:long}, we collapse the $\mathbb S^1$-fibres in the region $\{x\sim t\}$ via a fibration $\Psi_t$ and introduce the rescaled radial coordinate $s=t^{-\frac12}\rho$. We then apply the cylindrical Schauder estimates developed in \cite{HT20} to the modified elliptic operator $\cP_t$, whose principal part is given by
\begin{equation*}
    \partial_s^2+\frac{t}{(n+1)x}\Delta_{\omega_D},
\end{equation*}
on the reduced cylinder $D\times\R$. The restriction to the region $\{x\sim t\}$ ensures uniform $C^k$ bounds for the coefficient $tx^{-1}$, with constants independent of $t$. This allows us to develop a Schauder theory analogous to that of \cite{HT20}.

In Subsection~\ref{subsec:formal}, we reduce the complex Monge-Amp\`ere equation \eqref{eq:CMA} for $u$ to a linear elliptic equation for the rescaled function $w:=t^{-1}(\Psi_t)_*\overline{u},$ up to negligible error terms. More precisely, we obtain
\begin{equation*}
    \cP_t w=\cQ_t (w)+E_t,
\end{equation*}
Here $\cQ_t$ denotes a quadratic term in $w$ arising from the nonlinear structure of the complex Monge-Amp\`ere equation, while $E_t$ represents the error introduced by the collapse of the circle fibres, which can be controlled in terms of $\mathcal{L}_{\partial_\theta}u$.
Both terms can be shown to be negligible in appropriately weighted H\"older norms with weight of order $t^{-\frac12}$ thanks to the $o(1)$-asymptotics of $x^{-\frac12}|\partial u|_{g_0}+|\ddbar u|_{g_0}=o(1)$ in Subsection~\ref{sec:natural} and rapid decay of $\mathcal{L}_{\partial_\theta}u$ in Subsection~\ref{subsec: strong estimate on theta direction}. The cylindrical Schauder estimates established above then yield polynomial decay estimates for the radial derivatives of $w$, namely,
\begin{equation*}
    |\partial_s^k w|\lesssim t^{\frac{k}{2}}.
\end{equation*}
Combining these estimates with a Poincar\'e-type inequality, as in \cite[Lemma~3.3]{HT20}, we further establish that the tangential derivatives of $w$ decay faster than any polynomial in $t$.

Pulling these estimates back to the original manifold, we obtain the $\mathbf{O}(x)$ asymptotic behavior of $u$ in the sense of \cite[Definition~3.2]{FHJ}. We can then invoke the arguments developed in \cite[Section~3]{FHJ} to conclude that $u-U_c$ decays faster than any polynomial in $x$ as we approach the cuspidal end. In Appendix~\ref{sec:sharp}, we provide a detailed proof following the strategy of \cite{FHJ}, with a key modification to Claim~2. More precisely, we establish Claim~2 without imposing the flatness assumption on the base manifold. Apart from this generalization, the proof proceeds exactly as in \cite{FHJ}.

(\ref{Outline:4}): In Section~\ref{sec:geometry of cusp}, we first prove Theorem~\ref{thm:cusp-end-geometry} as a corollary of our estimates. We then construct examples and summarize their curvature properties.

(\ref{Outline:3}):
 We then give an algebro-geometric criterion for realizing the cusp ends studied above in complete K\"ahler-Einstein metrics on complements of smooth divisors. The criterion combines the positivity of the log canonical class with a holomorphic neighborhood condition.

\subsection*{Acknowledgment}
The authors would like to thank Alix Deruelle, Xin Fu, and Hans-Joachim Hein for their interest in this work and for many useful discussions. The authors are grateful to Hans-Joachim Hein for introducing this question and for simplifying the proof of Theorem~\ref{thm: asymptotics by power of x}.

\subsection*{AI disclosure}
The early idea for this paper emerged through a series of discussions with GPT-5.6 Sol, which brought \cite{GuanLi} to our attention and presented a strategy on the $C^2$-estimate of Theorem~\ref{thm:existence}. From that starting point, the authors independently developed the subsequent results, worked out the proofs, and wrote the manuscript. Once the draft was complete, the authors used GPT-6.3~Astra to help review the proofs and check the consistency of the notation. At this time, GPT-6.3~Astra suggested the converse direction $(1)\implies(2)$ in Theorem~\ref{thm:iff} which provided a full existence criterion. The authors take full responsibility for the mathematical content and the final text.

\section{Preliminaries}\label{sec:geometry}

\subsection{Notations and conventions}\label{subsec:notations}
Let $(X,\omega)$ be a K\"ahler manifold of complex dimension $m\ge1$, and let $g$ be the associated Riemannian metric. 
Throughout this paper, unless otherwise specified, whenever $\omega$ denotes a K\"ahler form, we use $g$ with the same decorations (including any subscripts or superscripts) to denote its associated Riemannian metric, and vice versa.

In local holomorphic coordinates $(z^1,\ldots,z^m)$, the K\"ahler metric can be written in the form
\begin{equation}\label{eq:notation-kahler-form}
 \omega=\sqrt{-1}\,g_{i\bar j}\,dz^i\wedge d\bar z^j.
\end{equation}
We use the Einstein summation convention. Let $g^{i\bar j}$ denote the inverse metric coefficients so that $g^{i\bar j}g_{k\bar j}=\delta^i_k$. We denote the Levi-Civita connection of $g$ by $\nabla^g$ and the tensor norms induced by $g$ by $|\cdot|_g$. For a smooth real-valued function $\phi$, we have $|\nabla^g \phi|^2_g = 2 |\partial \phi|_g^2$. We take $\Delta_g=\operatorname{div}_g(\nabla^g\cdot)$ as the usual Laplace-Beltrami operator and use the K\"ahler Laplacian
\begin{equation}\label{eq:notation-laplacian-gradient}
 \Delta_\omega =g^{i\bar j}\nabla^g_i\nabla^g_{\bar j}.
\end{equation}

Let $\pi:L\to X$ be a negative holomorphic line bundle equipped with a Hermitian metric $h$ whose dual metric $h^{-1}$ has curvature form $\omega$. Over a coordinate neighborhood $U\subset X$ with coordinates $z=(z^1,\ldots,z^m)$, choose a holomorphic frame $s$ of $L$. We write a point of $L|_U$ as $s(z)\cdot\xi$, so that $(z,\xi)$ are local coordinates on the total space and $\xi$ is the fiber coordinate. Where $\xi\ne0$, we choose a local branch of the logarithm and write $\zeta=\log\xi$. Then $d\zeta=d\xi/\xi$, and the angular coordinate $\theta=\arg\xi$ is given by $\operatorname{Im}\zeta$ modulo $2\pi$. Write $|s|_h^2=e^{-\varphi}$, so that the dual frame satisfies $|s^*|_{h^{-1}}^2=e^\varphi$. Our curvature convention gives
\begin{equation}\label{eq:notation-dual-curvature}
  \omega=-\ddbar\log|s^*|_{h^{-1}}^2=-\ddbar\varphi, \qquad g_{i\bar j}=-\partial_i\partial_{\bar j}\varphi.
\end{equation}
We identify $X$ with the zero section and also write $h$ for the squared fiber norm on $L$. Thus
\begin{equation}\label{eq:notation-fiber-norm}
  h(z,\xi)=e^{-\varphi(z)}|\xi|^2,\qquad \ddbar\log h=\pi^*\omega \quad\text{on }L\setminus X.
\end{equation}
We also identify all tensors on $X$ with their pullbacks on the total space $L \to X$ if there is no confusion.

\subsection{Cusps models}\label{subsec:models}

We now turn to our setting. The geometric model and the basic calculations are described in \cite[Section~2]{FHJ}. For the reader's convenience, we give a self-contained account of the model in the case of a general Ricci-flat base.

Let $(D^{n-1},\omega_D)$ be a compact Ricci-flat K\"ahler manifold, with $n\geq2$, and let $\pi:L\to D$ be a negative holomorphic line bundle. Fix a Hermitian metric $h$ on $L$ whose dual metric has curvature form $\omega_D$, and identify $D$ with the zero section. On $\{0<h<1\}\subset L\setminus D$, define
\begin{equation}\label{eq:geom-variables}
 x:=(-\log h)^{-1}.
\end{equation}
Thus, approaching $D$ corresponds to $x\to0$. With $x_0>0$ fixed small enough, we write
\begin{equation}\label{eq:geom-domain}
  E=\{0<x\leq x_0\},\qquad Y_t=\{x=t\}\quad \forall t\in (0,x_0],\qquad Y:=Y_{x_0}=\partial E.
\end{equation}
The model metric, obtained by Calabi ansatz (see \cite[Example 2.7]{FHJ}), is defined by
\begin{equation}\label{eq:geom-calabi}
 \omega_0=(n+1)\ddbar\log x.
\end{equation}
Write $g_0$ and $g_D$ for the Riemannian metrics associated with $\omega_0$ and $\omega_D$, respectively. In the local coordinates $(z,\zeta)$ convention as in Subsection~\ref{subsec:notations}, we have
\begin{equation}\label{eq:geom-local-h}
  x^{-1}=\varphi(z)-\zeta-\bar\zeta,\qquad \partial x=x^2(d\zeta-\partial\varphi).
\end{equation}
Since $\ddbar(x^{-1})=-\omega_D$, it follows that
\begin{equation}\label{eq:geom-form}
  \omega_0=(n+1)\left(x\,\omega_D+\frac{\sqrt{-1}}{x^2}\,\partial x\wedge\bar\partial x\right).
\end{equation}
We then have
\begin{equation} \label{eq:geom-model-vol}
\frac{\omega_0^n}{n!}=(n+1)^n x^{n+1}\,\!\left(\frac{\omega_D^{n-1}}{(n-1)!}\right)\wedge\sqrt{-1}\,d\zeta\wedge d\bar\zeta.
\end{equation}
As $\omega_D$ is Ricci-flat, this gives
\begin{equation}\label{eq:geom-ke}
  \Ric(\omega_0)=\pi^*\Ric(\omega_D)-(n+1)\ddbar\log x=-\omega_0.
\end{equation}
In particular, by \eqref{eq:geom-model-vol}, $E$ has finite $g_0$-volume. Moreover, it follows from \eqref{eq:geom-form} that
\begin{equation*}
    g_0\geq (n+1)\,\partial(\log x)\otimes \bar\partial(\log x),
\end{equation*}
which implies the restriction of $\omega_0$ on $E$ is complete. 

Let $s$ be a holomorphic local frame of $L$ over $U\subset D$. Writing $v= \xi s(z) \in L_z$, we define the angular coordinate by $\theta=\arg\xi\in\mathbb R/(2\pi\mathbb Z)$. Then the map
\begin{equation}\label{eq:radial-circle-coordinates}
v\longmapsto \left(z,x(v),\theta(v)\right)
\end{equation}
identifies $E\cap\pi^{-1}(U)$ smoothly with $U\times(0,x_0]\times\mathbb S^1$, with inverse given by
\[
(z,x,\theta)\longmapsto\exp\!\left(\frac{\varphi(z)-x^{-1}}{2}+\sqrt{-1}\,\theta\right)s(z).
\]
Under a change of frame $s'=a(z)s$, the angular coordinate becomes $\theta'=\theta-\arg a(z)$ modulo $2\pi$, so $\partial_\theta$ is the global generator of fiber rotation. 

Since $S^1$ acts by translation in $\theta$, the map $(\pi,x)$ induces a diffeomorphism $E/\mathbb S^1\simeq D\times(0,x_0]$. Accordingly, we regard a circle-invariant function $w$ on $E$ as a function $w=w(z,x)$ on $D\times(0,x_0]$ and take its base derivatives at fixed $x$. To relate these derivatives to those in holomorphic coordinates, we use the following identities (see \cite[(2.32)]{FHJ}):
\begin{equation}\label{eq:radial-circle-derivatives}
\left.\partial_{z^\alpha}\right|_{\xi}=\left.\partial_{z^\alpha}\right|_{x,\theta} -x^2\varphi_\alpha\partial_x,\qquad\partial_\zeta=\xi\partial_\xi=x^2\partial_x-\frac{\sqrt{-1}}{2}\partial_\theta.
\end{equation}

We first compute the following radial identities.
\begin{lemma}
    We have
\begin{equation}\label{eq:geom-radial-identities}
 |\partial x|_{g_0}^2=\frac{x^2}{n+1},\qquad \Delta_{\omega_0}x=x.
\end{equation}
\end{lemma}
\begin{proof}
By \eqref{eq:geom-local-h} and \eqref{eq:geom-form}, we obtain $|\partial x|_{g_0}^2=x^2/(n+1)$. Taking trace of \eqref{eq:geom-calabi} with respect to $\omega_0$, we obtain $\Delta_{\omega_0}\log x=n/(n+1)$. Hence \[\Delta_{\omega_0}x=x\Delta_{\omega_0}\log x+x^{-1}|\partial x|_{g_0}^2=x,\] which completes the proof.
\end{proof}

By \eqref{eq:geom-ke}, a solution $u$ determines a K\"ahler--Einstein metric $\omega=\omega_0+\ddbar u$ with $\Ric(\omega)=-\omega$. Conversely, any K\"ahler--Einstein metric $\omega$ with this normalization on a punctured neighborhood of $D$ has the globally defined potential $u=\log\frac{\omega^n}{\omega_0^n}$ with $\omega=\omega_0+\ddbar u$, and hence satisfies the Monge--Amp\`ere equation in \eqref{eq:CMA}; see \cite[Section~2.3]{FHJ}. 

To describe the model family appearing in Theorem~\ref{thm:asymptotics}, replace $h$ by $e^{-c}h$, for $c\in\mathbb R$, which replaces $x$ by $x/(1+cx)$. On any region where $1+cx>0$, define
\begin{equation}\label{eq:geom-shift-potential}
 U_c(x)=-(n+1)\log(1+cx).
\end{equation}
The corresponding model metric satisfies
\begin{equation}\label{eq:geom-shift}
 \omega_{c}=\omega_0+\ddbar U_c,\qquad \frac{\omega_{c}^{\,n}}{\omega_0^n}=(1+cx)^{-(n+1)}=e^{U_c}.
\end{equation}
The potentials $U_c$ are the standard radial solutions described in \cite[Example~2.7]{FHJ}. For $c>-x_0^{-1}$, $U_c$ solves \eqref{eq:CMA} on $E$ with constant boundary value $f=U_c(x_0)$, and the corresponding metric $\omega_{c}$ is complete at $D$. Moreover, the potentials $U_c$ serve as comparison functions for the Dirichlet problem, while the metrics $\omega_{c}$ serve as the asymptotic models in Theorem~\ref{thm:asymptotics}.

On $Y_t$, horizontal lengths have scale $\sqrt t$, while fiber circles have length of order $t$ (see \cite[Lemmas~2.2--2.3]{FHJ}). We construct locally biholomorphic maps $\Phi_t$ such that $t^{-1}\Phi_t^*g_0$ has uniformly bounded geometry on interior subdomains.
\begin{definition}[Cuspidal neighbourhood] \label{def:cuspidal-neighbourhood}
Fix a finite cover
\[
 \mathcal X:=\{(U_i,\phi_i)\}_{i\in I},\qquad\phi_i:\pi^{-1}(U_i)\longrightarrow U_i\times\mathbb C,
\]
of $D$ by holomorphic coordinates and holomorphic trivializations of $L$. Assume that the coordinates and trivializations extend to neighborhoods of $\overline U_i$. Choose $i_0>0$ such that $i_0<\inf_{z\in D}\operatorname{inj}_{g_D}(z)$ and, for every $z\in D$, the ball $\overline{B_{g_D}(z,2i_0)}$ is contained in $U_i$ for some $(U_i,\phi_i)\in\mathcal X$. Under each trivialization, write $h=e^{-\varphi_i(z)}|\xi|^2$. Set $a:=\max\{1,\max_{i\in I}\sup_{U_i}|\varphi_i|\}$.

For every $p\in E$ with $t:=x(p)\leq\min\{(100a^2)^{-1},x_0/2\}$, define a \textit{cuspidal neighbourhood} $\mathcal D_p(t)$ as follows:
\begin{enumerate}
\item Choose $(U,\phi)\in\mathcal X$ such that $\overline{B_{g_D}(\pi(p),2i_0)}\subset U$. Choose $\zeta_0\in\mathbb C$ satisfying $\phi(p)=(\pi(p),e^{\zeta_0})$.

\item Let $\mathbb D:=\{W\in\mathbb C:|W|<1\}$ and define $\Phi_t:B_{g_D}(\pi(p),i_0)\times\mathbb D
 \rightarrow\pi^{-1}(U)\setminus D$ by
\begin{equation}\label{eq:cusp-chart}
 \Phi_t(z,W):=\phi^{-1}\!\left(z,e^{\zeta_0+W t^{-\frac{1}{2}}}\right).
\end{equation}
The map $\Phi_t$ is locally biholomorphic and satisfies $\Phi_t(\pi(p),0)=p$.
\item Define
\begin{equation*}
    \mathcal D_p(t):=\Phi_t\bigl(B_{g_D}(\pi(p),i_0)\times\mathbb D\bigr).
\end{equation*}
\end{enumerate}
\end{definition}

\begin{remark}\label{rem:cusp-chart-estimates}
Write $\varphi$ for the local weight of $h$ in the chosen trivialization. Since $x(p)=t$, we have
\begin{equation*}
    2\Re\zeta_0=\varphi(\pi(p))-t^{-1}.
\end{equation*}
For $q=\Phi_t(z,W)\in\mathcal D_p(t)$, it follows that
\begin{equation}\label{eq:cusp-chart-sigma}
x^{-1}(q)=t^{-1}+\varphi(z)-\varphi(\pi(p))-2t^{-\frac12}\Re W.
\end{equation}
The choice of $a$ and $t$ gives $2at+2\sqrt t\leq1/2$, so that $x(q)\leq 2t$. On the one hand,
\begin{equation*}
     x(q)\leq\bigl(t^{-1}-2a-2t^{-\frac12}\bigr)^{-1}\leq2t.
\end{equation*}
On the other hand,
\begin{equation*}
    x(q)\geq\bigl(t^{-1}+2a+2t^{-\frac12}\bigr)^{-1}\geq\frac t2.
\end{equation*}
Consequently,
\begin{equation}\label{eq:cusp-chart-range}
 \mathcal D_p(t)\subset\{\frac{t}{2}\leq x\leq2t\}\subset E.
\end{equation}
The map $\Phi_t$ is locally biholomorphic but need not be injective, because the exponential is periodic.

More precisely, from \eqref{eq:cusp-chart-sigma} and \eqref{eq:cusp-chart-range}, one can further conclude that
\begin{equation*}
    |x(q)-t|\le Ct^2+Ct^{\frac 32}\le Ct^{\frac 32},\qquad \forall q\in \mathcal{D}_p(t).
\end{equation*}
For any function of the form $e^{-\frac{\delta}{\sqrt{x}}}$, we will see that
\begin{equation*}
    \sup_{\mathcal{D}_p(t)}e^{-\frac{\delta}{\sqrt{x}}+\frac{\delta}{\sqrt{t}}}\le C,
\end{equation*}
holds for some uniform constant $C>0$. This fact will be crucially important and would be omitted over through this paper when we aim to get sharp higher-order estimates in the form as in \eqref{eq:sharp-main}. When we try to get polynomial high order estimates, \eqref{eq:cusp-chart-range} will be enough.
\end{remark}
\begin{lemma}\label{lem:bounded geometry of cuspidal neighborhood}
    There exist constants $\delta_0>0,\{C_k>0\}_{k\in\mathbb N}$, such that for all $p\in E$ with $t:=x(p)\leq\min\{(100a^2)^{-1},x_0/2\}$ as in Definition \ref{def:cuspidal-neighbourhood}, on $B_{g_D}(\pi(p),i_0)\times\mathbb D$, let $\widehat g_{0,t}:=t^{-1}\Phi_t^\ast g_0$, we have
    \begin{equation}
        \begin{split}
            &\operatorname{inj}_{\widehat g_{0,t}}(y)\ge \delta_0,\quad \forall y\in B_{g_D}(\pi(p),i_0)\times\mathbb D\\
           & \sup_{B_{g_D}(\pi(p),i_0)\times\mathbb D}\left|(\nabla^{\widehat g_{0,t}})^k\Rm(\widehat g_{0,t})\right|_{\widehat g_{0,t}}\le C_k,\quad \forall k\in\mathbb N.
        \end{split}
    \end{equation}
\end{lemma}
\begin{proof}
    Let $\widehat \omega_{0,t}$ be the K\"ahler form of $\widehat g_{0,t}$. Let $(U,\phi)$ be the local trivialization such that $h=e^{-\varphi}|\cdot|^2$. Define $s_t:=t/(x\circ\Phi_t)$, for $(z,W)\in B_{g_D}(\pi(p),i_0)\times\mathbb D$,
    \begin{equation}\label{eq:pre-st}
 s_t(z,W)=\frac{t}{x\circ\Phi_t(z,W)}=1+t\bigl(\varphi(z)-\varphi(\pi(p))\bigr)-2\sqrt t\,\Re W,\qquad \Phi_t^\ast x=\frac{t}{s_t}.
\end{equation}
    Formula~\eqref{eq:geom-form} gives
\begin{equation}\label{eq:pre-omega-scaled}
 \widehat\omega_{0,t}=(n+1)\left(s_t^{-1}\omega_D+\sqrt{-1}\,s_t^{-2}(dW-\sqrt t\,\partial\varphi)\wedge(d\bar W-\sqrt t\,\bar\partial\varphi)\right).
\end{equation}
As we discussed in Remark \ref{rem:cusp-chart-estimates}, $\frac{1}{2}\le s_t\le 2$ on $B_{g_D}(\pi(p),i_0)\times\mathbb D$. In the charts of Definition~\ref{def:cuspidal-neighbourhood}, $\omega_D$ has bounded geometry and $\varphi$ has uniform bounds. Hence, functions $s_t$ and $s_t^{-1}$ both have uniform bounds with respect to reference metric $\omega_D+\sqrt{-1}d W\wedge d\bar W$ on $B_{g_D}(\pi(p),i_0)\times\mathbb D$. Therefore, $\widehat \omega_{0,t}$ has uniformly bounded geometry as expected on $B_{g_D}(\pi(p),i_0)\times\mathbb D$.
\end{proof}

\subsection{Basic estimates}\label{subsec:curvature}

We first estimate the covariant derivatives of $x$.

\begin{lemma}\label{lem:derivatives of x}
For every integer $k\geq0$, there is a constant $C_k>0$ such that
\begin{equation}\label{eq: derivatives of x}
 |(\nabla^{g_0})^k x|_{g_0}\leq C_k x^{1-\frac{k}{2}}\qquad\text{on }\{x\leq1\}\cap(E).
\end{equation}
\end{lemma}

\begin{proof}
Fix $p$ with $t:=x(p)\leq t_*$, where $t_*>0$ is sufficiently small, and use the map $\Phi_t$ from Definition~\ref{def:cuspidal-neighbourhood}, centered at $p$.
Let $\widehat\omega_{0,t}:=t^{-1}\Phi_t^*\omega_0$. By Lemma \ref{lem:bounded geometry of cuspidal neighborhood}, we obtain
\[
 |(\nabla^{\widehat g_{0,t}})^k(s_t^{-1})|_{\widehat g_{0,t}}(\pi(p),0)\leq C_k.
\]
Since $\Phi_t$ is locally biholomorphic, scaling gives
\[
 t^{\frac{k}{2}-1}|(\nabla^{g_0})^k x|_{g_0}(p)=|(\nabla^{\widehat g_{0,t}})^k s_t^{-1}|_{\widehat g_{0,t}}(\pi(p),0)\leq C_k.
\]
This proves \eqref{eq: derivatives of x} for $x\in (0, t_*]$. On the compact region $\{t_*\leq x\leq1\}\cap E$, the same estimate follows from smoothness of $x$ and $\omega_0$ and positivity of $x$, after enlarging $C_k$.
\end{proof}

In local holomorphic coordinates, the curvature tensor $\Rm(\omega)$ of K\"ahler metric $\omega$ has components
\begin{equation}\label{eq:curvature-convention}
 \Rm(\omega)_{i\bar j k\bar l}=-\partial_i\partial_{\bar j}g_{k\bar l}+g^{p\bar q}(\partial_i g_{k\bar q})(\partial_{\bar j}g_{p\bar l}).
\end{equation}
Let $\Rm^0_{i\bar j k\bar l}$ and $\Rm^D_{i\bar j k\bar l}$ denote the corresponding local components of $\Rm(\omega_0)$ and $\Rm(\omega_D)$, respectively.

\begin{lemma}\label{lem:curvature}
In local coordinates $(z_1,...,z_{n-1},z_n)$, where $z_n=\xi$ is the fiber coordinate, we have
\begin{equation}\label{eq:model-curvature}
 \begin{aligned}
 \Rm^0_{i\bar j k\bar l}=(n+1)x\Rm^D_{i\bar j k\bar l}-\frac{1}{n+1}\left((g_0)_{i\bar j}(g_0)_{k\bar l} +(g_0)_{i\bar l}(g_0)_{k\bar j}\right).
 \end{aligned}
\end{equation}
Moreover, on $E$, for all $k\in\mathbb N_{\ge 0}$, we have
\begin{equation}\label{eq:model-curvature-bound C^k}
 |(\nabla^{g_0})^k\Rm(g_0)|_{g_0}\leq C_kx^{-1-k/2}.
\end{equation}
\end{lemma}

\begin{proof}
Fix $q\in L\setminus D$, and write $p=\pi(q)$. Choose normal holomorphic coordinates centered at $p\in D$ with respect to $\omega_D$. After changing the local holomorphic frame of $L$, we may assume that $\varphi_\alpha=\varphi_{\alpha\gamma}=0$ at $p$. Here Greek indices range from $1$ to $n-1$ as tangential directions. We use $\zeta$ as the fiber coordinate introduced in Subsection~\ref{subsec:models}. At $p$, by \eqref{eq:geom-form}, we obtain
\[
 (g_0)_{\alpha\bar\beta}=(n+1)x\delta_{\alpha\beta},\qquad (g_0)_{\alpha\bar\zeta}=0,\qquad (g_0)_{\zeta\bar\zeta}=(n+1)x^2.
\]
Differentiating the potential $-(n+1)\log(\varphi-\zeta-\bar\zeta)$ and using \eqref{eq:curvature-convention}, we obtain
\[
 \begin{aligned}
 \Rm^0_{\alpha\bar\beta\gamma\bar\delta} &=(n+1)x\Rm^D_{\alpha\bar\beta\gamma\bar\delta}-(n+1)x^2(\delta_{\alpha\beta}\delta_{\gamma\delta}+\delta_{\alpha\delta}\delta_{\gamma\beta}),\\
 \Rm^0_{\alpha\bar\beta\zeta\bar\zeta}&=-(n+1)x^3\delta_{\alpha\beta},\\
 \Rm^0_{\zeta\bar\zeta\zeta\bar\zeta}&=-2(n+1)x^4,
 \end{aligned}
\]
while all other components with index $\zeta$ or $\bar\zeta$ vanish. This proves \eqref{eq:model-curvature} at $p$, and hence everywhere by tensoriality. Since $D$ is compact, by \eqref{eq:geom-form}, we have $|\Rm(g_0)|_{g_0}\leq C(1+x^{-1})$, which implies \eqref{eq:model-curvature-bound C^k} for $k=0$ since $x\leq x_0$. Consequently, we obtain \eqref{eq:model-curvature-bound C^k} thanks to Lemma~\ref{lem:derivatives of x}.
\end{proof}

When $\Rm(g_D)=0$, \eqref{eq:model-curvature} becomes to the curvature tensor of the complex hyperbolic metric. For a general Ricci-flat base, the additional term is supported in the horizontal directions and has norm of order $x^{-1}|\Rm(g_D)|_{g_D}$.

\subsection{Uniqueness of complete solutions}\label{subsec:uniqueness}

The following result combines the theorem of Datar--Fu--Song \cite[Theorem~1.3]{DFS}, in the form recalled in \cite[Theorem~2.6]{FHJ}, with the radial comparison argument of \cite[Lemma~3.4]{FHJ}.

\begin{proposition}\label{prop:initial-decay}
Let $\omega$ be a K\"ahler--Einstein metric with $\Ric(\omega)=-\omega$ on a punctured neighborhood of $D$, and assume that $\omega$ is complete at $D$. Then its potential $u=\log\frac{\omega^n}{\omega_0^n}$ satisfies
\begin{equation}\label{eq:initial-decay}
 |u|\leq Cx
\end{equation}
on a sufficiently small punctured neighborhood of $D$. The constant $C$ may depend on $\omega$.
\end{proposition}
\begin{proof}
To see this, fix a smaller neighborhood with smooth compact outer boundary. Completeness implies that the distances to this boundary with respect to both $\omega$ and $\omega_0$ tend to infinity as $x\to0$. \cite[Theorem~1.3]{DFS} therefore gives
\begin{equation}\label{eq:initial-o1}
 u=o(1)\qquad\text{as }x\to0.
\end{equation}
By \cite[Lemma~3.4]{FHJ}, we then obtain \eqref{eq:initial-decay}.
\end{proof}
Moreover, by \eqref{eq:initial-o1}, we also have the uniqueness of the solution for the Dirichlet problem thanks to the maximum principle.

\begin{corollary}\label{cor:complete-uniqueness}
For each $f\in C^\infty(Y,\mathbb R)$, the Dirichlet problem \eqref{eq:CMA} has at most one solution $u$ smooth up to $Y$ so that $\omega_0+\ddbar u$ is complete on $E$.
\end{corollary}
\begin{proof}
    See the discussion as in \cite[Theorem~2.6]{FHJ}.
\end{proof}

\section{Dirichlet problems and a priori estimates}\label{sec:construction of sol}

In this section, we prove Theorem~\ref{thm:existence}. We first construct a family of approximation solutions for the Dirichlet problem on compact truncations of $E$ and establish uniform $C^k$-estimates independent of the truncation parameter. This allows us to pass the limit and obtain a solution on $E$.

\subsection{Approximation metrics}\label{subsec:exhaustion}

We prescribe the given boundary data on $Y$ and the value of a fixed radial model on the inner boundary. For $0<\varepsilon<x_0$, define $M_\varepsilon:=\{\varepsilon\leq x\leq x_0\}$. Recall that the model potential $U_c$ is defined in \eqref{eq:geom-shift-potential}. Choose $c_->0$ with $U_{c_-}(x_0)<\min_Yf-2$ and impose
\begin{equation}\label{eq:truncated-data}
\underline u_\varepsilon=f\quad\text{on }Y,
 \qquad \underline u_\varepsilon=U_{c_-}(\varepsilon)
 \quad\text{on }Y_\varepsilon.
\end{equation}

\begin{lemma}\label{lem:subsolution}
For all sufficiently small $\varepsilon>0$, there is a function $u_\varepsilon\in C^{\infty}(M_\varepsilon)$ with the following properties:
\begin{enumerate}
    \item The function $u_\varepsilon$ is strictly $\omega_0$-plurisubharmonic, i.e.,
    \begin{equation}
        \omega_\varepsilon:=\omega_0+\sqrt{-1}\partial\bar\partial u_\varepsilon>0.
    \end{equation}
    \item The function $u_\varepsilon$ solves the Dirichlet problem for the complex Monge--Amp\`ere equation
    \begin{equation}\label{eq:MA-epsilon}
        \begin{cases}
            \omega_\varepsilon^n=e^{u_\varepsilon}\omega_0^n\quad &\textnormal{on } M_\varepsilon,\\
            u_\varepsilon=\underline u_\varepsilon\quad &\textnormal{on }\partial M_\varepsilon.
        \end{cases}
    \end{equation}
    \item  There exists a constant $C>0$ independent of $\varepsilon$ such that
    \begin{equation}\label{eq:uniform-C0}
        |u_\varepsilon|\le Cx\quad \textnormal{on } M_\varepsilon.
    \end{equation}
\end{enumerate}

\end{lemma}
\begin{proof}
Fix a small outer collar $\mathcal U$ of $Y$ whose closure is contained in $E$, and extend $f$ radially to $\mathcal{U}$, retaining the notation $f$. Define $r:=h-e^{-x_0^{-1}}$. Then $r\le 0$ identically on $M_\varepsilon$. We consider $S_K:=f+K r$ with $K>0$ to be determined later and we compute
\begin{equation}\label{eq:appro-omega01}
    \begin{split}
        \omega_0+\ddbar S_K=&\omega_0+K\ddbar h+\ddbar f\\
        =&\omega_0+K\ddbar (e^{-1/x})+\ddbar f\\
        =&\omega_0+Ke^{-1/x}\left(\omega_D+\frac{\sqrt{-1}}{x^4}\partial x \wedge\bar\partial x\right)+\ddbar f.
    \end{split}
\end{equation}
By \eqref{eq:geom-form}, on the collar neighborhood $\mathcal{U}$ of $Y$, we have
\begin{equation} \label{eq:appro-omega02}
    \omega_0\le (n+1)\sup_\mathcal{U} \max\{x,x^2\}\left(\omega_D+\frac{\sqrt{-1}}{x^4}\partial x \wedge\bar\partial x\right).
\end{equation}
Combining \eqref{eq:appro-omega01} and \eqref{eq:appro-omega02}, we obtain, for all $N>0$, there is a $K_0=K_0(N, x_0,f)>0$ such that for all $K\ge K_0$,
\begin{equation}
      \omega_0+\ddbar S_K\ge N\omega_0.
\end{equation}
Taking $N\ge \max\{1,\exp(\sup_\mathcal{U}f/n)\}$, and taking $K\ge K_0(N,x_0,f)$, on the collar neighborhood $\mathcal{U}$, we have
\begin{equation}\label{eq:det-Sk-lower}
    \frac{(\omega_0+\ddbar S_K)^n}{\omega_0^n}\ge N^n\ge e^{f}\ge e^{S_K}.
\end{equation}
Moreover, on $M_\varepsilon$, $U_{c_-}$ satisfies \eqref{eq:geom-shift}. Take $K>0$ sufficiently large such that $S_K<U_{c_-}$ holds outside a small collar neighborhood $\mathcal{V}$ of $Y$ and define $\widetilde u_\varepsilon=\max\{U_{c_-},S_K\}$. By \cite[Corollary~3.28, Theorem~6.25]{BlueBible}, $\widetilde u_\varepsilon$ satisfies
  \begin{equation}
        \begin{cases}
           ( \omega_0+\ddbar\widetilde u_\varepsilon)^n\ge e^{\widetilde u_\varepsilon}\omega_0^n\quad &\textnormal{on } M_\varepsilon,\\
            \widetilde u_\varepsilon=\underline u_\varepsilon\quad &\textnormal{on }\partial M_\varepsilon,
        \end{cases}
    \end{equation}
in the sense of viscosity. It follows from \cite[Theorem 1.1]{GuanLi} that there is a smooth strictly $\omega_0$-plurisubharmonic function $u_\varepsilon$ that solves \eqref{eq:MA-epsilon}.

The $C^0$ control \eqref{eq:uniform-C0} is due to the maximum principle. First, we observe that
\begin{equation}
    u_\varepsilon-U_{c_-}=\log\frac{\omega_\varepsilon^n}{\omega_{c_-}^n}\ge\Delta_{{\omega_\varepsilon}}(u_\varepsilon-U_{c_-}).
\end{equation}
Then the weak maximum principle implies that
\begin{equation}
    \min_{M_\varepsilon}(u_\varepsilon-U_{c_-})\ge \min\{0,\min_{\partial M_\varepsilon}(u_{\varepsilon}-U_{c_-})\}=0.
\end{equation}
Now take $c_+\in\left(-x_0^{-1},0\right)$ such that $U_{c_+}(x_0)-\max_Yf\ge 2$. Again, we have
\begin{equation}
     u_\varepsilon-U_{c_+}=\log\frac{\omega_\varepsilon^n}{\omega_{c_+}^n}\le\Delta_{\omega_{c_+}}(u_\varepsilon-U_{c_+}).
\end{equation}
Since $U_c$ decreases with $c$ and $c_+<c_-$, the prescribed boundary values satisfy $u_\varepsilon\leq U_{c_+}$ on both boundary components. The weak maximum principle therefore gives
\begin{equation}
    \max_{M_\varepsilon}(u_\varepsilon-U_{c_+})\le \max\{0,\max_{\partial M_\varepsilon}(u_{\varepsilon}-U_{c_+})\}=0.
\end{equation}
Consequently, we have
\begin{equation}\label{eq:C0}
   U_{c_-}\le  u_\varepsilon\le U_{c_+}.
\end{equation}
By taking $C:=(n+1)\max\{c_-,-c_+/(1+c_+ x_0)\}$, we obtain \eqref{eq:uniform-C0} on $M_\varepsilon$ as expected.
\end{proof}

\subsection{Uniform gradient estimates} \label{sec:gradient-estimate}

We next establish gradient estimates for the approximate solutions $u_\varepsilon$. We begin with the boundary estimates, treating the fixed outer boundary and the moving inner boundary separately. Near the inner boundary $\{x=\varepsilon\}$, we rescale the geometry as we did in Definition \ref{def:cuspidal-neighbourhood} to obtain estimates independent of $\varepsilon$.

\begin{lemma}\label{lem:boundary-gradient}
There is a constant $C$, independent of $\varepsilon$, such that
\begin{equation}\label{eq:boundary-C1-1}
 |\partial u_\varepsilon|_{g_0}^2\leq C\varepsilon
 \quad\text{on }\{x=\varepsilon\},
\end{equation}
\begin{equation}\label{eq:boundary-C1-2}
 |\partial u_\varepsilon|_{g_0}\leq C
 \quad\text{on }Y.
\end{equation}
\end{lemma}
\begin{proof}
We first prove \eqref{eq:boundary-C1-1}. Let $\nu$ be the inward unit normal on $\{x=\varepsilon\}$. Since $u_\varepsilon=U_{C_-}$ is constant on $\{x=\varepsilon\}$, it suffices to show
\begin{equation}
    |\partial_\nu u_\varepsilon|\le C\varepsilon^{\frac{1}{2}},
\end{equation}
for some uniform constant $C>0$. 

First, observe that $u_\varepsilon\ge U_{c_-}$ holds uniformly on $M_\varepsilon$. Together with the boundary value $u_\varepsilon=U_{c_-}$ on $\{x=\varepsilon\}$, we conclude that 
\begin{equation}
    \partial_\nu u_{\varepsilon}\ge \partial_\nu U_{c_-}\ge -C\varepsilon\ge -C\varepsilon^{\frac{1}{2}}.
\end{equation}
Define $r_\varepsilon:=\varepsilon^{-\frac{1}{2}}(x-\varepsilon)\ge 0$ and $\Theta_\varepsilon:=r_\varepsilon-a\varepsilon^{-\frac{1}{2}}r_\varepsilon^2$ with $a= n+1$ on $M_\varepsilon$. By \eqref{eq:geom-radial-identities}, we have
\begin{equation*}
    \begin{split}
        \Delta_{\omega_0}\Theta_\varepsilon=&\varepsilon^{-\frac{1}{2}}\Delta_{\omega_0}x-2a\varepsilon^{-1}r_\varepsilon\Delta_{\omega_0}x-2a\varepsilon^{-\frac{3}{2}}|\partial x|_{\omega_0}^2\\
        =& \varepsilon^{-\frac{1}{2}}x-2ar_\varepsilon\varepsilon^{-1}x-2a\varepsilon^{-\frac{3}{2}}\frac{x^2}{n+1}\\
        \le& \varepsilon^{-\frac{1}{2}}x-2a\varepsilon^{-\frac{3}{2}}\frac{x^2}{n+1}\\
        \le&\varepsilon^{\frac{1}{2}}\left(\frac{x}{\varepsilon}-2\frac{x^2}{\varepsilon^2}\right)\le -\varepsilon^{\frac12}
    \end{split}
\end{equation*}
By \eqref{eq:MA-epsilon} and \eqref{eq:uniform-C0}, $\Delta_{\omega_0}u_{\varepsilon}\ge u_{\varepsilon}\ge -Cx\ge-C\varepsilon$ holds on $\{\varepsilon< x\le 2\varepsilon\}$. For sufficiently small $\varepsilon$, it follows that
\begin{equation}
    \Delta_{\omega_0}(A\Theta_\varepsilon+c_\varepsilon-u_\varepsilon)<0,
\end{equation}
holds for all $A\ge 1$ and $c_\varepsilon=U_{c_-}(\varepsilon)$ on $\{\varepsilon< x\le 2\varepsilon\}$. 
Fix $A\geq1$ independent of $\varepsilon$ and choose $b=\min\{1,(2a)^{-1}\}$. On $\{x=\varepsilon\}$, we have
\begin{equation*}
    A\Theta_\varepsilon+c_\varepsilon-u_\varepsilon=0.
\end{equation*}
On $\{x=(1+b)\varepsilon\}$, we have
\begin{equation*}
    A\Theta_\varepsilon+c_\varepsilon-u_\varepsilon
\geq A\varepsilon^{\frac12}(b-ab^2)-C\varepsilon
\geq \frac{Ab}{2}\varepsilon^{\frac{1}{2}}-C\varepsilon,
\geq0
\end{equation*}
for sufficiently small $\varepsilon$. The weak maximum principle therefore gives
\begin{equation*}
    u_\varepsilon\leq A\Theta_\varepsilon+c_\varepsilon
\quad\text{on }\{\varepsilon\leq x\leq(1+b)\varepsilon\}.
\end{equation*}
Consequently, on $\{x=\varepsilon\}$, we obtain
\begin{equation}
    \partial_\nu u_\varepsilon\le A\partial_\nu\Theta_\varepsilon=A\partial_\nu r_\varepsilon\le C\varepsilon^{\frac{1}{2}}.
\end{equation}

\vspace{2mm}

We now prove \eqref{eq:boundary-C1-2}. The methodology is basically the same, but with different choice of scales for the auxiliary function. First we extend $f$ radially over a fixed collar of $Y$. Consider the function $S_K$ as in the proof of Lemma \ref{lem:subsolution}. By \eqref{eq:MA-epsilon} and \eqref{eq:det-Sk-lower}, we have
\begin{equation}
    \Delta_{\omega_\varepsilon}(S_K-u_\varepsilon)\ge \log\frac{(\omega_{0}+\ddbar S_K)^n}{\omega_\varepsilon^n}\ge S_K-u_\varepsilon.
\end{equation}
On $Y$, $S_K=u_\varepsilon$, while on the inner boundary of the collar, Taking $K$ large enough to ensure that 
\begin{equation}
   S_K < U_{c_-} = u_\varepsilon,
\end{equation}
holds outside a small collar neighborhood of $Y$. By the weak maximum principle, we have
\begin{equation*}
    S_K \le u_\varepsilon,
\end{equation*}
on a small collar neighborhood of $Y$.
Let $\nu$ be the inward unit normal on $Y$. Then, we obtain
\begin{equation}
    \partial_\nu u_\varepsilon\ge\partial_\nu S_K\ge -C.
\end{equation}

Now we define $r:=x_0-x$. On a fixed collar $\{x_0/2\le x\le x_0\}$, we compute
\begin{equation}
        \Delta_{\omega_0}r=-\Delta_{\omega_0}x=-x.
\end{equation}
Hence, for all $A>1$ sufficiently large, on $\{x_0/2\le x\le x_0\}$ we have
\begin{equation}
    \Delta_{\omega_0}(Ar-u_{\varepsilon}+f)\le -Ax+n+C_f<0.
\end{equation}
Moreover, we can take $A>0$ sufficiently large such that $Ar-u_\varepsilon+f\ge Ar-Cx_0+f>0$ on $\{x=x_0/2\}$. On $Y$ we have $Ar-u_\varepsilon+f=0$. Then by the weak maximum principle, we obtain
\begin{equation}
    Ar+f\ge u_\varepsilon.
\end{equation}
Therefore, we have
\begin{equation}
    \partial_\nu u_{\varepsilon}\le \partial_\nu (Ar+f)\le C.
\end{equation}
The tangential derivatives of $u_\varepsilon$ on $Y$ agree with those of $f$. Together with the normal derivative bounds, this completes the proof.
\end{proof}

We now prove the interior gradient estimate. This method is based on general gradient estimates of complex Monge-Amp\`ere equations, which is the core of the analysis part in this section.

\begin{proposition}\label{prop:weighted-gradient}
Let $u$ be a smooth solution of the Monge--Amp\`ere equation in \eqref{eq:CMA} on a compact cuspidal annulus $\mathcal A=\{x_1\le x \le x_2\}$ for fixed $0<x_1<x_2\leq x_0$, and suppose that $\sup_{\mathcal{A}}|x^{-1} u|\leq K$. If 
\begin{equation}
    \sup_{\partial\mathcal A}x^{-1}|\partial u|_{g_0}^2\leq K_1,
\end{equation} then
\begin{equation}\label{eq:weighted-gradient}
\sup_{\mathcal{A}}x^{-1}|\partial u|_{g_0}^2\leq C,
\end{equation}
where $C$ depends only on $K,x_0$ and $K_1$.
\end{proposition}

\begin{proof}
Write $\omega=\omega_0+\ddbar u$ and let $g$ be its Riemannian metric. Define $v:=|\partial u|_{g_0}^2$
    \begin{claim}\label{claim: eq of logbeta}
There is a uniform constant $C_{1}>0$ such that wherever $v>0$, we have
\begin{equation}\label{eq: eq of logbeta}
    (\Delta_\omega+ \mathcal Y)\log v\ge 2-C_1x^{-1} \tr_{\omega}\omega_0.
\end{equation}
Here, $\mathcal{Y}:=v^{-1}\left(\nabla^{g_0}u-\nabla^{g}u\right)$ is a smooth vector field defining on the interior of $\mathcal A$.
    \end{claim}
    \begin{proof}[Proof of Claim \ref{claim: eq of logbeta}]
    Fix a point where $v>0$. Choose holomorphic coordinates normal for $\omega_0$ at this point and diagonalize $\omega$, so that $(g_0)_{i\bar j}=\delta_{ij}$ and $g_{i\bar j}=\lambda_i\delta_{ij}$. All computations below are at this point, and subscripts on functions denote ordinary partial derivatives. By \cite[Lemma 1]{GuoPhongTong}, we have
        \begin{equation}\label{eq: eq of beta}
         \Delta_\omega v= \Delta_\omega|\partial u|_{g_0}^2=2v+g^{i\bar j}g_{0}^{k\bar l}(u_{ki}u_{\bar j\bar l}+u_{k\bar j}u_{i\bar l})+g^{i\bar j}\Rm^0_{i\bar j k\bar l}u_{p}u_{\bar q}g_{0}^{k\bar q}g_0^{p\bar l}.
        \end{equation}
        Therefore,
        \begin{equation}\label{eq:delta-v}
            \begin{split}
                 \Delta_\omega\log v =&v^{-1}\Delta_\omega |\partial u|_{g_0}^2-v^{-2}|\partial v|_g^2\\
                 =&2+v^{-1}g^{i\bar j}g_{0}^{k\bar l}(u_{ki}u_{\bar j\bar l}+u_{k\bar j}u_{i\bar l})-v^{-2}g^{i\bar j}v_i v_{\bar j}\\
                 &+v^{-1}g^{i\bar j}\Rm^0_{i\bar j k\bar l}u_{p}u_{\bar q}g_{0}^{k\bar q}g_0^{p\bar l}.
            \end{split}
        \end{equation}
        By \eqref{eq:model-curvature-bound C^k}, the last term on the right-hand side of \eqref{eq:delta-v} gives that
        \begin{equation}\label{eq:bound-of-last-term}
            v^{-1}g^{i\bar j}\Rm^0_{i\bar j k\bar l}u_{p}u_{\bar q}g_{0}^{k\bar q}g_0^{p\bar l}\ge -C_1x^{-1}\tr_{\omega}\omega_0,
        \end{equation}
        holds for some uniform constant $C_1>0$.
        
         It follows from a direct computation that
        \begin{equation*}
            v_i=\sum_{k} \left(u_{ki}u_{\bar k}+u_{\bar k i}u_k\right)=\sum_{k}u_{ki}u_{\bar k}+(\lambda_i-1)u_i.
        \end{equation*}
Hence,
\begin{align*}
|\partial v|_g^2
&=\sum_i\lambda_i^{-1}
\left|\sum_k u_{ki}u_{\bar k}+(\lambda_i-1)u_i\right|^2\\
&=\sum_i\lambda_i^{-1}\left[
\left|\sum_k u_{ki}u_{\bar k}\right|^2
+(\lambda_i-1)^2|u_i|^2
+2(\lambda_i-1)\Re\left(
\sum_k u_{ki}u_{\bar k}u_{\bar i}\right)\right]\\
&=\sum_i\lambda_i^{-1}\left[
\left|\sum_k u_{ki}u_{\bar k}\right|^2
-(\lambda_i-1)^2|u_i|^2
+2(\lambda_i-1)\Re(v_i u_{\bar i})\right]\\
&\leq v\sum_{i,k}\lambda_i^{-1}|u_{ki}|^2
+2\sum_i(1-\lambda_i^{-1})\Re(v_i u_{\bar i}).
\end{align*}
For the middle two terms on the right-hand side of \eqref{eq:delta-v}, we conclude that
        \begin{equation*}
      \begin{split}
             v^{-1}g^{i\bar j}g_{0}^{k\bar l}(u_{ki}u_{\bar j\bar l}+u_{k\bar j}u_{i\bar l})-v^{-2}g^{i\bar j}v_i v_{\bar j}&\ge -v^{-2}\sum_i 2(1-\lambda_i^{-1})\Re(v_i u_{\bar i})   \\
             &=-\mathcal Y\cdot \log v.
      \end{split}
        \end{equation*}
        Hence, by combining with \eqref{eq:bound-of-last-term}, we have
        \begin{equation*}
            (\Delta_\omega+\mathcal Y)\log v\ge 2-C_1x^{-1} \tr_{\omega}\omega_0,
        \end{equation*}
        as expected.
    \end{proof}

\begin{claim}\label{claim: auxillary function}
There are a smooth function $\Phi$ on $\mathcal A$ and a uniform constant $C>0$ such that $|\Phi-\log (x^{-1})|\leq C$ and
\begin{equation}
(\Delta_\omega+\mathcal Y)\Phi
\geq \tr_{\omega}\omega_0+(C_1+1)x^{-1}\tr_{\omega}\omega_0+x^{-2}|\partial u|^2_g-Cx^{-1},
\end{equation}
on $\{x^{-1} v\geq1\}$, where $C_1$ is the constant in Claim~\ref{claim: eq of logbeta}.
\end{claim}
\begin{proof}[Proof of Claim~\ref{claim: auxillary function}]
Write $\mathcal L=\Delta_\omega+\mathcal Y$. On $\{v>0\}$, the definition of $\mathcal Y$ gives
\begin{equation}\label{eq:auxiliary-u}
\mathcal Y\cdot u=2-\frac{2|\partial u|^2_g}{v}\leq2, \qquad \mathcal Lu=n-\tr_{\omega}\omega_0+\mathcal Y\cdot u\leq n+2-\tr_{\omega}\omega_0.
\end{equation}
Recall $\sup_{\mathcal A}|x^{-1} u|\leq K$ by the hypothesis of Proposition~\ref{prop:weighted-gradient}. Fix $A=K+2$ and write $F=A+x^{-1} u$. Then
\begin{equation}\label{eq:auxiliary-F-bounds}
2\leq F\leq2K+2.
\end{equation}
We compute
\begin{align*}
\mathcal L\log F
&=F^{-1}\left(
u\Delta_\omega (x^{-1})+x^{-1}(n-\tr_{\omega}\omega_0)
+2\Re\bigl(g^{i\bar j}u_i(x^{-1})_{\bar j}\bigr)
+x^{-1}\mathcal Y\cdot u+u\mathcal Y\cdot (x^{-1})\right)\\
&\quad-F^{-2}\left(
u^2|\partial(x^{-1})|_g^2+x^{-2}|\partial u|_g^2
+2x^{-1} u\Re\bigl(g^{i\bar j}u_i(x^{-1})_{\bar j}\bigr)\right).
\end{align*}
By the bound $|x^{-1} u|\leq K$, we have
\begin{equation*}
    |u\Delta_\omega (x^{-1})|\leq\frac{K}{n+1}\tr_{\omega}\omega_0,\qquad|\partial(x^{-1})|_g^2\leq\frac{x^{-2}\tr_{\omega}\omega_0}{n+1}.
\end{equation*}
By using $F-x^{-1} u=A$ and discarding the non-positive term $-F^{-2}u^2|\partial(x^{-1})|_g^2$, together with \eqref{eq:auxiliary-u}, and \eqref{eq:auxiliary-F-bounds}, we obtain
\begin{align*}
\mathcal L\log F
&\leq-F^{-1}x^{-1}\tr_{\omega}\omega_0-F^{-2}x^{-2}|\partial u|_g^2
+\frac{2A}{F^2}\Re\bigl(g^{i\bar j}u_i(x^{-1})_{\bar j}\bigr)\\
&\quad+F^{-1}u\mathcal Y\cdot (x^{-1})+C(\tr_{\omega}\omega_0+x^{-1}).
\end{align*}
By Cauchy--Schwarz inequality,
\begin{equation*}
    \left|\Re\bigl(g^{i\bar j}u_i(x^{-1})_{\bar j}\bigr)\right|\leq|\partial u|_g\,|\partial(x^{-1})|_g\leq Cx^{-1}|\partial u|_g\sqrt{\tr_{\omega}\omega_0}.
\end{equation*}
Therefore, by the Cauchy--Schwarz inequality,
\begin{equation}\label{eq:auxiliary-drift-sigma}
\begin{aligned}
|\mathcal Y\cdot (x^{-1})|&\leq\frac{2}{v}\left(|\partial u|_{g_0}|\partial(x^{-1})|_{g_0}+|\partial u|_g|\partial(x^{-1})|_g\right)\\
&\leq Cx^{-1}\left(v^{-\frac12}+v^{-1}|\partial u|_g\sqrt{\tr_{\omega}\omega_0}\right).
\end{aligned}
\end{equation}
On $\{x^{-1} v\geq1\}$, we have $v^{-1}\leq x^{-1}$. Hence \eqref{eq:auxiliary-drift-sigma} and $|x^{-1} u|\leq K$ give
\begin{equation} \label{eq:u-Ysigma}
|u\mathcal Y\cdot(x^{-1})|\leq C\left(v^{-\frac12}+v^{-1}|\partial u|_g\sqrt{\tr_{\omega}\omega_0}\right)\leq Cx^{-\frac12}+Cx^{-1} |\partial u|_g\sqrt{\tr_{\omega}\omega_0}.
\end{equation}
For every $\eta>0$, the Cauchy--Schwarz inequality gives
\begin{equation*}
    Cx^{-1}|\partial u|_g\sqrt{\tr_{\omega}\omega_0}\leq\eta x^{-2}|\partial u|_g^2+C_\eta \tr_{\omega}\omega_0.
\end{equation*}
Since $0<x\le x_0$ on $\mathcal A$, we have $x^{-1/2}\le\sqrt{x_0}\,x^{-1}$. Taking $\eta$ sufficiently small and using \eqref{eq:auxiliary-F-bounds}, we obtain uniform constants $c,C_2>0$ such that
\begin{equation}\label{eq:auxiliary-logF-estimate}
\mathcal L\log F
\leq-cx^{-1} \tr_{\omega}\omega_0-cx^{-2}|\partial u|_g^2+C_2(\tr_{\omega}\omega_0+x^{-1})
\end{equation}
on $\{x^{-1} v\geq1\}$.

We next estimate $\mathcal L\log(x^{-1})$. On the same set, the Cauchy-Schwarz inequality and \eqref{eq:u-Ysigma} yield
\begin{equation*}
    x|\mathcal Y\cdot (x^{-1})|\leq Cx^{-\frac12}+Cx^{-1}|\partial u|_g\sqrt{\tr_{\omega}\omega_0}\leq x^{-2}|\partial u|_g^2+C\tr_{\omega}\omega_0+Cx^{-1}.
\end{equation*}
Since $\Delta_\omega\log(x^{-1})=-\tr_{\omega}\omega_0/(n+1)$, it follows that, for a uniform
constant $C_3>0$,
\begin{equation}\label{eq:auxiliary-log-sigma-estimate}
\mathcal L\log(x^{-1})
\geq-x^{-2}|\partial u|_g^2-C_3(\tr_{\omega}\omega_0+x^{-1}).
\end{equation}
Define $\Phi:=\log(x^{-1})-N\log F-Bu$, with $N,B>0$ to be determined later. Combining \eqref{eq:auxiliary-u},
\eqref{eq:auxiliary-logF-estimate}, and \eqref{eq:auxiliary-log-sigma-estimate}, we obtain
\begin{align*}
\mathcal L\Phi
&\geq Ncx^{-1} \tr_{\omega}\omega_0+(Nc-1)x^{-2}|\partial u|_g^2
+(B-NC_2-C_3)\tr_{\omega}\omega_0\\
&\quad-(NC_2+C_3)x^{-1}-B(n+2).
\end{align*}
Choose $N>1$ so that $Nc\geq\max\{C_1+1,2\}$, and then choose $B\geq NC_2+C_3+1$. Since $x^{-1}\geq x_0^{-1}$, the constant $B(n+2)$ is bounded by $B(n+2)x_0x^{-1}$. Thus
\begin{equation*}
    \mathcal L\Phi
\geq \tr_{\omega}\omega_0+(C_1+1)x^{-1} \tr_{\omega}\omega_0+x^{-2}|\partial u|_g^2-Cx^{-1},
\end{equation*}
on $\{x^{-1} v\geq1\}$. Finally, it follows from \eqref{eq:auxiliary-F-bounds} and $|u|\leq Kx_0$ that $|\Phi-\log(x^{-1})|\leq C$ on $\mathcal A$. All constants only depend on $K,x_0$ and $K_1$. This proves the claim.
\end{proof}

\vspace{2mm}
   
We now complete the proof of Proposition~\ref{prop:weighted-gradient}. Write $Q=ve^\Phi$. By Claim~\ref{claim: auxillary function}, we have
\begin{equation*}
    C^{-1}x^{-1} v\leq Q\leq Cx^{-1} v\quad\text{on }\mathcal A.
\end{equation*}
Let $p$ be a maximum point of $Q$ on $\overline{\mathcal A}$. If $p\in\partial\mathcal A$, the assumption gives $Q(p)\leq CK_1$. If $x^{-1}(p)v(p)<1$, then $Q(p)\leq C$.

It remains to consider an interior maximum point $p$ with $x^{-1}(p)v(p)\geq1$. In this case, $\log Q=\log v+\Phi$ is smooth near $p$, and $\partial\log Q(p)=0$. Claims~\ref{claim: eq of logbeta} and \ref{claim: auxillary function} therefore give
\begin{equation*}
    0\geq(\Delta_\omega+\mathcal Y)\log Q(p)\geq x^{-1}(p)(\tr_{\omega}\omega_0)(p)+x(p)^{-2}|\partial u|_g^2(p)-Cx^{-1}(p).
\end{equation*}
Consequently,
\begin{equation*}
    (\tr_{\omega}\omega_0)(p)\leq C,\qquad x^{-1}(p)|\partial u|^2_g(p)\leq C.
\end{equation*}
Since $\frac{\omega^n}{\omega_0^n}=e^{u}\le C$, we have $\tr_{\omega_0}\omega(p)\le C$. Hence,
\begin{equation*}
    x^{-1}(p)|\partial u|_{g_0}^2(p)\leq(\tr_{\omega_0}\omega)(p)x^{-1}(p)|\partial u|^2_g(p)\leq C,
\end{equation*}
and thus $Q(p)\leq C$. In every case, 
\begin{equation*}
    x^{-1} v\leq CQ\leq CQ(p)\leq C\quad\text{on }\mathcal A.
\end{equation*}
This proves \eqref{eq:weighted-gradient}.
\end{proof}

\begin{corollary}\label{cor:scaled-C1}
For all sufficiently small $\varepsilon>0$,
\begin{equation}\label{eq:scaled-C1}
\left|\varepsilon^{-1}u_\varepsilon\right|+\left|\partial\bigl(\varepsilon^{-1}u_\varepsilon\bigr)\right|_{\varepsilon^{-1}g_0}\leq C\quad\text{on }\{\varepsilon\leq x\leq2\varepsilon\},
\end{equation}
where $C$ is independent of $\varepsilon$.
\end{corollary}

\begin{proof}
Lemma~\ref{lem:boundary-gradient} and \eqref{eq:uniform-C0} verify the hypotheses of Proposition~\ref{prop:weighted-gradient} for $u_\varepsilon$. Thus
\begin{equation*}
    |\partial u_\varepsilon|_{g_0}^2\leq Cx \quad\text{on }M_\varepsilon.
\end{equation*}
Combining this with \eqref{eq:uniform-C0} and rescaling gives
\begin{equation*}
    \left|\varepsilon^{-1}u_\varepsilon\right| \leq C\frac{x}{\varepsilon},
\qquad
\left|\partial\bigl(\varepsilon^{-1}u_\varepsilon\bigr)\right|_{\varepsilon^{-1}g_0}^{2}=\varepsilon^{-1}|\partial u_\varepsilon|_{g_0}^2 \leq C\frac{x}{\varepsilon}.
\end{equation*}
The conclusion follows since $x\leq2\varepsilon$
on the stated region.
\end{proof}

\subsection{The \texorpdfstring{$C^2$}{C2}-estimates}\label{sec:weighted}
We first estimate the trace on $\partial M_\varepsilon$ in using Guan-Li's boundary Hessian estimate \cite{GuanLi} and then use the maximum principle to obtain uniform metric equivalence on $M_\varepsilon$.

\begin{lemma}\label{lem:inner-boundary}
There is a constant $C>0$, independent of $\varepsilon$, such that
\begin{equation}\label{eq:boundary-trace}
\tr_{\omega_\varepsilon}\omega_0\leq C \quad\text{on }\partial M_\varepsilon.
\end{equation}
\end{lemma}

\begin{proof}
Define $\nu=\frac{\nabla^{g_0}x}{|\nabla^{g_0}x|_{g_0}}$ as the global normal of the level set of $x$. It suffices to show
\begin{equation}\label{eq:boundary-trace1}
    \sup_{\partial M_\varepsilon}|(\nabla^{g_0})^2u_\varepsilon|_{g_0}\le C
\end{equation}
the uniform lower bound of $\frac{\omega_\varepsilon^n}{\omega_0^n}$.

Recall the auxiliary function $S_K$ constructed in the proof of Lemma~\ref{lem:subsolution}. On a fixed collar $\mathcal U$ of $Y$, $S_K$ is $C^4$-bounded and satisfies
\begin{equation*}
    S_K\leq u_\varepsilon,\qquad f=S_K=u_\varepsilon\ \text{on }Y,\qquad \omega_0+\ddbar S_K\geq\kappa\omega_0
\end{equation*}
for a fixed $\kappa>0$. The geometry of $\mathcal U$ is fixed as well. Estimate \eqref{eq:uniform-C0} and Proposition~\ref{prop:weighted-gradient} give a uniform $C^1$ bound for $u_\varepsilon$ on $\mathcal U$. By the Guan-Li local boundary Hessian estimate (Proposition \ref{Prop:app;guanLi}) with $\phi$ replaced by $u_\varepsilon$, $\underline\phi $ replaced by $S_K$, $F(z,\phi)$ replaced by $e^{u_\varepsilon}$, applying along $Y$, we obtain that
\begin{equation} \label{eq:out-hessian}
   \begin{split}
        &\sup_{p\in Y}\max_{\substack{\xi\in T_pY,\\|\xi|_{g_0}=1}}\left\{\left|\left((\nabla^{g_0})^2u_\varepsilon\right)(\xi,\xi)\right|+\left|\left((\nabla^{g_0})^2u_\varepsilon\right)(\nu,\xi)\right|\right\}\le C,\\
         &\inf_{p\in Y}\min_{\substack{v\in T_pY,\\|v|_{g_0}=1,\\v\perp_{g_0}J\nu}}g_\varepsilon(\xi,\xi)\ge c_0,
   \end{split}
\end{equation}
holds on $Y$ for constants $C,c_0$ independent of $\varepsilon$. Then the upper bound of $\frac{\omega_\varepsilon^n}{\omega_0^n}$ together with \eqref{eq:out-hessian} implies that
\begin{equation*}
    \sup_Y|(\nabla^{g_0})^2u_\varepsilon|_{g_0}\le C.
\end{equation*}

For the lower boundary, fix $q\in\{x=\varepsilon\}$ and use $\Phi_\varepsilon$ from Definition \ref{def:cuspidal-neighbourhood}, with $p=q$ and $t=\varepsilon$. Write $W$ for the rescaled fiber coordinate. Thus $\Phi_\varepsilon(\pi(q),0)=q$ and
\begin{equation}\label{eq:boundary-rescaling}
\begin{gathered}
\Phi_\varepsilon(z,W):=(z,\zeta_q+\varepsilon^{-\frac12}W),\qquad \widehat\omega_{0,\varepsilon}:=\varepsilon^{-1}\Phi_\varepsilon^*\omega_0,\\
v_\varepsilon:=\varepsilon^{-1}u_\varepsilon\circ\Phi_\varepsilon,\qquad s_\varepsilon:=\varepsilon/(x\circ\Phi_\varepsilon).
\end{gathered}
\end{equation}
By \eqref{eq:cusp-chart-sigma} and \eqref{eq:geom-form},
\begin{equation}\label{eq:boundary-rescaled-model}
\begin{aligned}
s_\varepsilon&=1+\varepsilon\bigl(\varphi(z)-\varphi(0)\bigr)-2\sqrt\varepsilon\,\Re W,\\
\widehat\omega_{0,\varepsilon}&=(n+1)\left(s_\varepsilon^{-1}\omega_D+\sqrt{-1}\,s_\varepsilon^{-2}(dW-\sqrt\varepsilon\,\partial\varphi)\wedge(d\bar W-\sqrt\varepsilon\,\bar\partial\varphi)\right).
\end{aligned}
\end{equation}
By the choice of atlas in Definition~\ref{def:cuspidal-neighbourhood}, we may assume that for any $i\in I, (U_i,\phi_i)\in\mathcal{X}$, $\varphi$ have uniform $C^k$ bounds with respect to $\omega_D$ on $U_i$ for every $k\geq0$. Let $\omega_{\operatorname{model}}:=\omega_D+\sqrt{-1}dW\wedge d\bar W$ and $B_q=B_{g_D}(\pi(q),i_0)$.
The first identity in \eqref{eq:boundary-rescaled-model} gives
\begin{equation*}
    \|s_\varepsilon-1\|_{C^k(B_q\times\mathbb D,g_{\operatorname{model}})}\leq C_k\sqrt\varepsilon.
\end{equation*}
Hence, for sufficiently small $\varepsilon$, $1/2\leq s_\varepsilon\leq3/2$ on $B_q\times\mathbb D$. The second identity in \eqref{eq:boundary-rescaled-model} then yields
\begin{equation}\label{eq:boundary-rescaled-bounds}
C^{-1}g_{\operatorname{model}}\leq\widehat g_{0,\varepsilon}\leq Cg_{\operatorname{model}},
\qquad
\|\widehat g_{0,\varepsilon}\|_{C^k(B_q\times\mathbb D,g_{\operatorname{model}})}\leq C_k \quad \forall k\geq0,
\end{equation}
where all norms are coordinate norms and the constants are independent of $q$ and $\varepsilon$. 

Define
\begin{equation*}
    b_\varepsilon(z,W):=\Re W-\frac{\sqrt\varepsilon}{2}\bigl(\varphi(z)-\varphi(0)\bigr).
\end{equation*}
Since $s_\varepsilon=1-2\sqrt\varepsilon\,b_\varepsilon$, we define
\begin{equation}\label{eq:boundary-rescaled-domain}
\Omega_\varepsilon:=(B_q\times\mathbb D)\cap\{s_\varepsilon\leq1\}=(B_q\times\mathbb D)\cap\{b_\varepsilon\geq0\}.
\end{equation}
By \eqref{eq:cusp-chart-range} and the condition $s_\varepsilon\le1$ on $\Omega_\varepsilon$,
\begin{equation*}
    \varepsilon\leq x\circ\Phi_\varepsilon=\frac{\varepsilon}{s_\varepsilon}\leq2\varepsilon,
\end{equation*}
for sufficiently small $\varepsilon$. The boundary portion corresponding to $x=\varepsilon$ is
\begin{equation*}
    \partial\Omega_\varepsilon\cap (B_q\times\mathbb D)=\{(z,W)\in B_q\times\mathbb D:b_\varepsilon(z,W)=0\}.
\end{equation*}
The uniform bounds for $\varphi$ give
\begin{equation}\label{eq:boundary-defining-function}
\partial_{\Re W}b_\varepsilon=1,
\qquad
\|b_\varepsilon\|_{C^k(B_q\times\mathbb D,\widehat\omega_{0,\varepsilon})}\leq C_k\quad \text{for }k\geq0.
\end{equation}
Equation~\eqref{eq:MA-epsilon} becomes
\begin{equation}\label{eq:boundary-rescaled-MA}
(\widehat\omega_{0,\varepsilon}+\ddbar v_\varepsilon)^n=e^{\varepsilon v_\varepsilon}\widehat\omega_{0,\varepsilon}^n.
\end{equation}
Corollary~\ref{cor:scaled-C1} and \eqref{eq:boundary-rescaled-bounds} give
\begin{equation}\label{eq:boundary-coordinate-C1}
\|v_\varepsilon\|_{C^1(\Omega_\varepsilon,\widehat\omega_{0,\varepsilon})}\leq C.
\end{equation}
Define
\begin{equation*}
    \underline v_\varepsilon:=\varepsilon^{-1}U_{c_-}(x\circ\Phi_\varepsilon)=-\frac{n+1}{\varepsilon}\log\left(1+\frac{c_-\varepsilon}{s_\varepsilon}\right).
\end{equation*}
By \eqref{eq:geom-shift}, $\underline v_\varepsilon$ solves \eqref{eq:boundary-rescaled-MA}. Equations~\eqref{eq:truncated-data} and \eqref{eq:C0} give
\begin{equation*}
    \underline v_\varepsilon=v_\varepsilon\quad\text{on }\partial\Omega_\varepsilon\cap (B_q\times\mathbb D),
\qquad
\underline v_\varepsilon\leq v_\varepsilon\quad\text{on }\Omega_\varepsilon.
\end{equation*}
Since
\begin{equation*}
    \underline v_\varepsilon=-(n+1)c_-\int_0^1\frac{dt}{s_\varepsilon+t c_-\varepsilon},
\end{equation*}
the lower bound $s_\varepsilon\geq\frac12$ and \eqref{eq:boundary-rescaled-model} imply
\begin{equation}\label{eq:boundary-subsolution-C4}
\|\underline v_\varepsilon\|_{C^4(B_q\times\mathbb D,\widehat\omega_{0,\varepsilon})}\leq C.
\end{equation}
Moreover, \eqref{eq:geom-form} and \eqref{eq:geom-shift} yield
\begin{equation}\label{eq:boundary-subsolution-positive}
\widehat\omega_{0,\varepsilon}+\ddbar\underline v_\varepsilon\geq(1+2c_-\varepsilon)^{-2}\widehat\omega_{0,\varepsilon}\geq\kappa\widehat\omega_{0,\varepsilon}\quad\text{on }\Omega_\varepsilon
\end{equation}
for a fixed $\kappa>0$. For $|t|\leq C$ and $0<\varepsilon\leq1$, the nonlinear term in \eqref{eq:boundary-rescaled-MA} satisfies
\begin{equation*}
    e^{-C}\leq e^{\varepsilon t}\leq e^C.
\end{equation*}
The geometric bounds \eqref{eq:boundary-rescaled-bounds} and \eqref{eq:boundary-defining-function}, the solution bound \eqref{eq:boundary-coordinate-C1}, and the subsolution bounds \eqref{eq:boundary-subsolution-C4}-\eqref{eq:boundary-subsolution-positive} are uniform for every $q\in\{x=\varepsilon\}$. Define $\nu_\varepsilon=\varepsilon^{\frac12}\Phi_\varepsilon^\ast\nu$. By the Guan--Li boundary Hessian estimate (Proposition \ref{Prop:app;guanLi}), applied to $\varepsilon^{-1}u_\varepsilon$ with background $v_\varepsilon$ along $\partial\Omega_\varepsilon$, we obtain 
\begin{equation*}
\max_{\substack{\xi\in T_{(\pi(q),0)}\partial\Omega_\varepsilon,\\|\xi|_{\widehat g_{0,\varepsilon}=1}
}}
    \left|\left((\nabla^{\widehat g_{0,\varepsilon}})^2 v_\varepsilon\right)(\xi,\xi)\right|+ \left|\left((\nabla^{\widehat g_{0,\varepsilon}})^2 v_\varepsilon\right)(\xi,\nu_\varepsilon)\right|\leq C.
\end{equation*}
By \eqref{eq:boundary-rescaling},
\begin{equation} 
\max_{\substack{\xi\in T_q\partial M_\varepsilon,\\|\xi|_{ g_{0}=1}
}}
    \left|\left((\nabla^{g_{0}})^2 u_\varepsilon\right)(\xi,\xi)\right|+ \left|\left((\nabla^{ g_{0}})^2 u_\varepsilon\right)(\xi,\nu)\right|\leq C.
\end{equation}
By performing similar argument on the minimum point $p\in \{x=\varepsilon\}$ of the function 
\begin{equation*}
    \mathcal{B}(q):=\min_{\substack{\xi\in T_q\partial M_\varepsilon,\\|\xi|_{g_0}=1,\\\xi\perp_{g_0}J\nu}}g_\varepsilon(\xi,\xi),\quad\forall q\in\{x=\varepsilon\},
\end{equation*}
we obtain
\begin{equation*}
\inf_{q\in \{x=\varepsilon\}}\min_{\substack{\xi\in T_q\partial M_\varepsilon,\\|\xi|_{g_0}=1,\\\xi\perp_{g_0}J\nu}}g_\varepsilon(\xi,\xi)\ge c_0,
\end{equation*}
for constant $c_0$ independent of $\varepsilon$. Therefore, we have
\begin{equation}\label{eq:in-hessian}
    \sup_{\{x=\varepsilon\}}|(\nabla^{g_0})^2u_\varepsilon|_{g_0}\le C,
\end{equation}
which proves \eqref{eq:boundary-trace1}.
\end{proof}

\begin{proposition}\label{cor:exhaustion-elliptic}
The solutions $u_\varepsilon$ of \eqref{eq:MA-epsilon} satisfy
\begin{equation}\label{eq:uniform-equivalence}
C^{-1}\omega_0\leq\omega_\varepsilon=\omega_0+\ddbar u_\varepsilon\leq C\omega_0 \quad\text{on }M_\varepsilon,
\end{equation}
where $C$ is independent of $\varepsilon$.
\end{proposition}

\begin{proof}
By \eqref{eq:MA-epsilon} and \eqref{eq:geom-ke}, $\Ric(\omega_\varepsilon)=-\omega_\varepsilon$. The Chern--Lu inequality \cite{Chern1968,Lu1968} therefore gives
\begin{equation}\label{eq:CL-C2}
\Delta_{\omega_\varepsilon}\log \tr_{\omega_\varepsilon}\omega_0\geq-1-ax^{-1} \tr_{\omega_\varepsilon}\omega_0
\end{equation}
for a uniform constant $a>0$. By \eqref{eq:uniform-C0}, together with the application of Proposition~\ref{prop:weighted-gradient} to $u_\varepsilon$ give
\begin{equation}\label{eq:u-du-eps}
|x^{-1} u_\varepsilon|\leq C,\qquad |\partial u_\varepsilon|_{g_0}^2\leq Cx.
\end{equation}
We compute
\begin{align*}
\Delta_{\omega_\varepsilon}(x^{-1} u_\varepsilon) =x^{-1}(n-\tr_{\omega_\varepsilon}\omega_0)+u_\varepsilon\Delta_{\omega_\varepsilon}(x^{-1}) +2\Re\left((g_\varepsilon)^{i\bar j} (\partial_i(x^{-1}))(\partial_{\bar j}u_\varepsilon)\right).
\end{align*}
It follows from $|x^{-1} u_\varepsilon|\leq C$ that
\begin{equation}\label{eq:u-deltasigma}
    |u_\varepsilon\Delta_{\omega_\varepsilon}(x^{-1})|\leq C\tr_{\omega_\varepsilon}\omega_0
\end{equation}
Moreover, the Cauchy-Schwarz inequality together with \eqref{eq:geom-variables}, \eqref{eq:geom-radial-identities} and \eqref{eq:u-du-eps} give
\begin{equation}\label{eq:mixed-CS}
\left|\Re\left((g_\varepsilon)^{i\bar j} (\partial_i(x^{-1}))(\partial_{\bar j}u_\varepsilon)\right)\right| \leq \tr_{\omega_\varepsilon}\omega_0|\partial(x^{-1})|_{g_0} |\partial u_\varepsilon|_{g_0} \leq Cx^{-\frac12}\,\tr_{\omega_\varepsilon}\omega_0.
\end{equation}
Since $Cx^{-\frac12}\leq x^{-1}/2+C'$, by \eqref{eq:u-deltasigma} and \eqref{eq:mixed-CS} we obtain a uniform constant $b>0$ such that
\begin{equation}\label{eq:C2-weighted-potential}
\Delta_{\omega_\varepsilon}(x^{-1} u_\varepsilon) \leq-\frac12x^{-1} \tr_{\omega_\varepsilon}\omega_0+nx^{-1}+b\tr_{\omega_\varepsilon}\omega_0.
\end{equation}
Choose $A=2a+2$ and $B=Ab+1$, and define
\begin{equation*}
    Q:=\log \tr_{\omega_\varepsilon}\omega_0-Ax^{-1} u_\varepsilon-Bu_\varepsilon.
\end{equation*}
Combining \eqref{eq:C2-weighted-potential} and \eqref{eq:CL-C2}, we have
\begin{align}\label{eq:Delta-Q-C2}
\Delta_{\omega_\varepsilon}Q &\geq(A/2-a)x^{-1}\tr_{\omega_\varepsilon}\omega_0+(B-Ab)\tr_{\omega_\varepsilon}\omega_0-Anx^{-1}-Bn-1\\
&\geq x^{-1} \tr_{\omega_\varepsilon}\omega_0+\tr_{\omega_\varepsilon}\omega_0-Cx^{-1}.
\end{align} By \eqref{eq:uniform-C0}, $|Q-\log \tr_{\omega_\varepsilon}\omega_0|\leq C$ on $M_\varepsilon$. 
Let $p$ be a maximum point of $Q$. If $p\in\partial M_\varepsilon$, Lemma~\ref{lem:inner-boundary} gives $\tr_{\omega_\varepsilon}\omega_0(p)\leq C$. If $p$ is an interior point, \eqref{eq:Delta-Q-C2} also gives $\tr_{\omega_\varepsilon}\omega(p)\leq C$. Thus $Q(p)\leq C$, and hence $\tr_{\omega_\varepsilon}\omega\leq C$ throughout $M_\varepsilon$. The opposite direction is obtained by \eqref{eq:CMA} and \eqref{eq:uniform-C0}. This proves \eqref{eq:uniform-equivalence}.
\end{proof}

\subsection{Existence and uniqueness}

We now pass to the limit of the approximation metrics and prove Theorem~\ref{thm:existence}. Uniqueness then allows us to extend the metric comparison to arbitrary complete solutions on $E$.

\begin{proof}[Proof of Theorem~\ref{thm:existence}]

Fix $a\in(0,x_0)$ and consider $M_a=\{a\leq x\leq x_0\}$. For $0<\varepsilon<a/2$, by \eqref{eq:uniform-C0} and Proposition~\ref{prop:weighted-gradient}, we obtain uniform $C^0$ and $C^1$-bounds for $u_\varepsilon$ on $M_{a/2}$:
\begin{equation*}
    |u_\varepsilon|\le Cx,\quad |\partial u_\varepsilon|_{g_0}^2\le Cx,\qquad \forall 0<\varepsilon<\frac{a}{2}.
\end{equation*}
The metric comparison \eqref{eq:uniform-equivalence} gives
\begin{equation*}
    \Delta_{\omega_0}u_\varepsilon=\tr_{\omega_0}\omega_\varepsilon-n,\qquad\|\Delta_{\omega_0}u_\varepsilon\|_{L^\infty(M_{a/2})}\leq C.
\end{equation*}
Fix $b\in(a/2,3a/4)$. Since $\Delta_{\omega_0}$ has fixed smooth coefficients and is uniformly elliptic on $M_{a/2}$, and $(E,\omega_0)$ has finite volume. The interior estimate \cite[Theorem 9.13]{GilbargTrudinger}, boundary estimates of inhomogeneous Dirichlet problem as stated in \cite[Lemma 9.17]{GilbargTrudinger} and \cite[Theorem 1.5.1.2]{Grisvard} shows that, for every $1<p<\infty$, we have
\begin{equation*}
    \|u_\varepsilon\|_{W^{2,p}(M_b)}\leq C(a,b,p,\|u_\varepsilon\|_{L^\infty(M_{a/2})},\|\partial u_\varepsilon\|_{L^\infty(M_{a/2})},\|\Delta_{\omega_0}u_\varepsilon\|_{L^\infty(M_{a/2})},f):=C_1,
\end{equation*}
where the constant $C_1$ is independent of $\varepsilon$. Here the boundary estimates use $u_\varepsilon|_Y=f$, while the level set $\{x=b\}$ is covered by interior estimates. Since the real dimension is $2n$, for any $\gamma\in(0,1)$ we may choose $p>2n/(1-\gamma)$ and apply the Sobolev--Morrey embedding to obtain
\begin{equation}\label{eq:u-C1gamma}
\|u_\varepsilon\|_{C^{1,\gamma}(M_b)}\leq C({C_1,\gamma}):=C_2.
\end{equation}
In a fixed holomorphic coordinate chart, write $(g_\varepsilon)_{i\bar j}=(g_0)_{i\bar j} +\partial_i\partial_{\bar j}u_\varepsilon$. The logarithmic form of \eqref{eq:MA-epsilon} is
\begin{equation}\label{eq:compact-local-MA}
 \log\det\bigl((g_\varepsilon)_{i\bar j}\bigr)=u_\varepsilon+\log\det\bigl((g_0)_{i\bar j}\bigr).
\end{equation}
Consequently, since $\omega_0$ is fixed and smooth, the right-hand side of \eqref{eq:compact-local-MA} has uniform $C^{1,\gamma}$ bounds in fixed coordinate charts on $M_b$, including up to $Y$.

Since $\log(\det(\cdot))$ in \eqref{eq:compact-local-MA} is concave, \eqref{eq:u-C1gamma}, the Evans--Krylov estimate gives uniform interior $C^{2,\alpha}$ bounds for some $\alpha\in(0,1)$ independent of $\varepsilon$. At $Y$, by \eqref{eq:out-hessian}, together with \eqref{eq:u-C1gamma}, and the smooth boundary datum $f$, we obatin a uniform boundary $C^{2,\alpha}$ bound by the argument in \cite[Section~5, Remark~5.3]{GuanLi}. Combining the interior estimate of \cite[Theorem~1.1]{YuWang} with the boundary argument of \cite[Remark~5.3]{GuanLi}, which uses \cite[Theorem~7.3, p.~126]{ChenWu98}, we obtain
\begin{equation*}
     \|u_\varepsilon\|_{C^{2,\alpha}(M_{3a/4})}\leq C_a.
\end{equation*}
Differentiating \eqref{eq:compact-local-MA} gives
\begin{equation*}
    (\Delta_{\omega_\varepsilon}-\operatorname{Id})(\partial_k u_\varepsilon)=\partial_k\log\det\bigl((g_0)_{i\bar j}\bigr)-(g_\varepsilon)^{i\bar j}\partial_k(g_0)_{i\bar j}.
\end{equation*}
The coefficients of operators $\Delta_{\omega_\varepsilon}-\operatorname{Id}$ and the right-hand side have uniform $C^\alpha$ bounds, so interior Schauder estimates give uniform $C^{3,\alpha}$ bounds of $u_\varepsilon$ on smaller regions. 
Near $Y$, we consider a smooth vector field $X$ on a fixed inner collar neighborhood of $Y$ and differentiate \eqref{eq:compact-local-MA} by $X$:
\begin{equation}\label{eq: equation differentiated by X}
    \begin{aligned}
    (\Delta_{\omega_{\varepsilon}}-1)X\cdot u_\varepsilon = &X\cdot\log\det((g_0)_{i\bar j})-g_{\varepsilon}^{i\bar j}X\cdot (g_0)_{i\bar j}\\
    &+g_{\varepsilon}^{-1}*((\nabla^{g_0})^2X*\nabla^{g_0}u_\varepsilon+\nabla^{g_0}X*(\nabla^{g_0})^2u_\varepsilon).
    \end{aligned}
\end{equation}
Notice that the coefficients of the operators $\Delta_{\omega_\varepsilon}-\operatorname{Id}$ and RHS both have uniform $C^{0,\alpha}$ norm on the fixed inner collar neighborhood of $Y$. By the Schauder estimates as in \cite[Theorem 6.6]{GilbargTrudinger} with $u_\varepsilon|_Y=f$, function $X\cdot u_{\varepsilon}$ has uniform $C^{2,\alpha}$-norm if $X|_Y$ is tangential to $Y$. Hence, all third derivatives containing at least one tangential direction are uniformly under control. The remaining pure normal derivative is then controlled by the differentiated equation and uniform ellipticity. To see this, let $\nu$ be the inward normal vector field of $Y$ with respect to metric $g_0$, then \eqref{eq: equation differentiated by X} gives
\begin{equation*}
    \Delta_{\omega_\varepsilon}\partial_\nu u_{\varepsilon}=F,
\end{equation*}
where $F$ has uniform $C^{0,\alpha}$-norm. Notice that $\Delta_{\omega_\varepsilon}\partial_\nu u_{\varepsilon}=\frac{1}{2}|\nu|_{g_\varepsilon}^{-2}\partial_{\nu}^3u_\varepsilon+E$, where $E$ has uniform $C^{0,\alpha}$-norm because the third derivatives contained in it have at least one tangential direction. Therefore, $\partial_\nu^3u_\varepsilon$ has uniform $C^{0,\alpha}$-norm and $u_\varepsilon$ has uniform $C^{3,\alpha}$-norm near $Y.$
Elliptic bootstrapping then gives
\begin{equation}\label{eq:compact-regularity}
 \|u_\varepsilon\|_{C^{k,\alpha}(M_a)}\leq C_{a,k}\qquad \text{for all } k\geq0,,
\end{equation}
where $C_{a,k}$ is independent of $\varepsilon$.

By the Arzel\`a--Ascoli theorem and a diagonal argument applied to \eqref{eq:compact-regularity}, there exist a sequence $\varepsilon_j\to0$ and a function $u$ such that $u_{\varepsilon_j}\to u$ in $C^\infty(M_a)$ for every $a\in(0,x_0)$. 
In particular, $u|_Y=f$ since $u_{\varepsilon_j}|_Y=f$.

Passing to the limit in \eqref{eq:uniform-C0} and \eqref{eq:uniform-equivalence} gives
\begin{equation}\label{eq:limit-estimates}
 |u|\leq Cx,\qquad
 C^{-1}\omega_0\leq\omega_0+\ddbar u\leq C\omega_0
 \quad\text{on }E.
\end{equation}
Moreover, passing to the limit in \eqref{eq:MA-epsilon} shows that $u$ solves \eqref{eq:CMA}. Since $\omega_0$ is complete at $D$, the lower bound in \eqref{eq:limit-estimates} implies that $\omega_0+\ddbar u$ is complete at $D$. Uniqueness then follows from Corollary~\ref{cor:complete-uniqueness}.
\end{proof}

We conclude this section with the following completeness criterion.

\begin{proposition} \label{prop:complete-trace}
Let $\omega$ be a K\"ahler--Einstein metric on $E$ with $\Ric(\omega)=-\omega$, smooth up to $Y$. Write $u=\log(\omega^n/\omega_0^n)$. Then the following conditions are equivalent.
\begin{enumerate}
  \item $\omega$ is complete on $E$.
  \item There exists a constant $C>1$ such that
  \begin{equation}\label{eq:complete-equivalence}
   C^{-1}\omega_0\leq\omega\leq C\omega_0.
  \end{equation}
  \item $u=O(x)$ uniformly as $x \to 0$.
  \item $u=o(x^{-1})$ uniformly as $x \to 0$.
\end{enumerate}
\end{proposition}
\begin{proof}
Clearly, $u$ solves \eqref{eq:CMA} with boundary value $f=u|_Y$. Let $\tilde{u}$ be the complete solution \eqref{eq:CMA} with the same boundary data given by Theorem~\ref{thm:existence}. If (1) holds, by the uniqueness, we have $u=\tilde u$. Hence (2) and (3) are true by \eqref{eq:limit-estimates}. Taking determinant in \eqref{eq:complete-equivalence} gives $|u|\le n \log C$, so (2) implies (4). Clearly, (3) also implies (4).

It remains to prove (4) implies (1). For $\delta>0$, the function \begin{equation*}
    v_\delta=u-\widetilde u-\delta(x^{-1}-x_0^{-1})
\end{equation*} 
vanishes on $Y$ and tends uniformly to $-\infty$ at $D_j$. At a positive interior maximum, since $\ddbar(x^{-1})=-\pi^*\omega_{D_j}$, we have 
\begin{equation*}
    \omega_0+\ddbar u\leq\omega_0+\ddbar\widetilde u-\delta\pi^*\omega_{D_j}\leq\omega_0+\ddbar\widetilde u.
\end{equation*}
Taking the determinant on both sides, we obtain $u \le \widetilde u$, which implies that $v_\delta \le 0$. Hence $v_\delta \le 0$ on $\{0<x\le x_0\}$. Letting $\delta\searrow0$, we obtain $u\leq\widetilde u$.

Since both $u$ and $\widetilde u$ are $o(x^{-1})$, interchanging $u$ with $\widetilde u$ gives $\widetilde u \le u$. Consequently, $u = \widetilde u$, and $\omega$ is complete on $E$.
\end{proof}

\section{Asymptotic expansions according to \texorpdfstring{$x$}{x}}\label{sec:asymptotic x^infty}

Throughout this section, let $\omega$ be a complete K\"ahler--Einstein metric on $E$ with $\Ric(\omega)=-\omega$, and let $u=\log(\omega^n/\omega_0^n)$. By Proposition~\ref{prop:complete-trace}, $\omega$ is uniform equivalent to $\omega_0$ and $u=O(x)$. Our first step towards Theorem~\ref{thm:asymptotics} is to show the following asymptotics of $u$ according to the power of $x$.
\begin{theorem}\label{thm: asymptotics by power of x}
   There exists a constant $c\in\R$ such that, for any $N,k\ge0$, 
    \begin{equation} \label{eq:asym-expansion}
\left|(\nabla^{g_0})^k(u-U_c)\right|_{g_0} \le C_{N,k}\,x^N. 
    \end{equation}
\end{theorem}

\subsection{Rough asymptotics by product rigidity}\label{sec:natural}

In this subsection, we aim to show the rough asymptotics of $\ddbar u$ and $\partial u$ at $D$:
\begin{equation}\label{eq: rough asymptotics of ddbar u and gradient u}
    |\ddbar u|_{g_0}+x^{-\frac{1}{2}}|\partial u|_{g_0}=o(1).
\end{equation}

Hein's Liouville theorem classifies Ricci-flat metrics on $\C^m\times D$ that are uniformly equivalent to a product metric, up to an automorphism \cite[Theorem~A]{Hein19}. Our rescaling limit has a globally bounded potential and the product volume form. The following lemma shows that the potential is constant.

\begin{lemma}\label{lem:product-rigidity}
Let $v\in C^\infty(D\times \C;\mathbb R)\cap L^\infty(D\times\C;\R)$ satisfy
\begin{equation*}
     \omega_v:=\omega_P+\ddbar v>0,\qquad \omega_v^n=\omega_P^n.
\end{equation*}
Here $\omega_P:=(n+1)(\omega_D+\sqrt{-1}\,dW\wedge d\bar W)$. Then $v$ is constant.
\end{lemma}

\begin{proof}
The idea of the proof is analogous to the uniqueness of the Calabi-Yau metric on a closed manifold.
Consider the following positive closed $(n-1,n-1)$ form:
\[
 \mathcal S:=\sum_{j=0}^{n-1}\omega_v^j\wedge\omega_P^{n-1-j},
\]
and observe that
\begin{equation}
    \ddbar v\wedge\mathcal S=(\omega_v-\omega_P)\wedge S=\omega_v^n-\omega_P^n=0.
\end{equation}
Let $\chi:\R\to[0,1]$ be a standard cut-off function such that $\chi\equiv1$ on $(-\infty,1]$ and $\chi\equiv0$ on $[2,\infty)$. Write $C_1:=\sup_{\R}|\chi'|+|\chi''|$. Define $\chi_R=\chi(R^{-1}\log|W|)$ for $W\in\C$ and $R\ge 100$. The Stokes theorem shows that
\begin{equation}
   \begin{split}
       \int_{D\times\C}\chi_R\sqrt{-1}\partial v\wedge \bar\partial v\wedge\mathcal{S}=&\frac{1}{2}\int_{D\times\C}v^2\ddbar \chi_R\wedge \mathcal{S}.
   \end{split}
\end{equation}
Let $A_R:=B_0(e^{2R})\setminus B_0(e^R)\subset \C.$
Since $\ddbar \chi_R=\chi''(R^{-1}\log|W|)\cdot (2R|W|)^{-2}\sqrt{-1}dW\wedge d\bar W$, 
\begin{equation}
   \begin{split}
        \int_{D\times\C}\chi_R\sqrt{-1}\partial v\wedge \bar\partial v\wedge\mathcal{S}=&\frac{1}{2}\int_{D\times\C}v^2\ddbar \chi_R\wedge \mathcal{S}\\
        \le &CR^{-2}\|v\|_{L^\infty}^2\int_{D\times A_R}|W|^{-2}\sqrt{-1}\,dW\wedge d\bar W\wedge \mathcal{S}\\
        =&CR^{-2}\int_{W\in A_R}|W|^{-2}\sqrt{-1}\,dW\wedge d\bar W\int_{D\times \{W\}}\mathcal{S}|_{D\times \{W\}}\\
=&CR^{-2}\int_D\omega_D^{n-1}\int_{W\in A_R}|W|^{-2}\sqrt{-1}\,dW\wedge d\bar W.
\end{split}
\end{equation}
Moreover, since
\begin{equation}
    \int_{W\in A_R}|W|^{-2}\sqrt{-1}\,dW\wedge d\bar W=4\pi\int_{e^R}^{e^{2R}}\frac{1}{r}dr=4\pi R.
\end{equation}
Therefore,
\begin{equation}
    \frac{1}{n}\int_{D\times \C}\chi_R|\partial v|_{g_P}^2\omega_P^n\le  \int_{D\times\C}\chi_R\sqrt{-1}\partial v\wedge \bar\partial v\wedge\mathcal{S}\le 4\pi CR^{-1}.
\end{equation}
Letting $R\to\infty$ shows that $v$ is constant.
\end{proof}
The rough asymptotics follow naturally from this product rigidity. Indeed, for $p\in E$ with $t:=x(p)>0$ sufficiently small, consider the map $\Phi_t$ from Definition~\ref{def:cuspidal-neighbourhood}, centered at $q$, and define
\begin{equation}\label{eq:natural-rescale}
 \widehat\omega_{0,t}:=t^{-1}\Phi_t^*\omega_0,\qquad v_t:=t^{-1}u\circ\Phi_t.
\end{equation}
Write $W$ for the rescaled fiber coordinate. It is straightforward to see that, for all sufficiently small $t>0$, $\Phi_t$ can be chosen to be defined on
\begin{equation*}
    B_{g_D}(\pi(q),i_0)\times \{|\Re W|\le t^{-\frac{1}{4}}\}.
\end{equation*}
 By \eqref{eq:cusp-chart-range}, Proposition~\ref{prop:initial-decay}, and Proposition~\ref{prop:complete-trace}, there is a uniform constant $C>0$ such that
\begin{equation}\label{eq:comparison-scaled-v}
 |v_t|\leq C,\qquad C^{-1}\widehat\omega_{0,t}\leq\widehat\omega_{0,t}+\ddbar v_t\leq C\widehat\omega_{0,t}.
\end{equation}
The rescaled equation is
\begin{equation}\label{eq:scaled-equation}
 (\widehat\omega_{0,t}+\ddbar v_t)^n=e^{tv_t}\widehat\omega_{0,t}^n.
\end{equation}
Moreover, as $t \to 0$, 
\begin{equation}\label{eq:product-background}
\widehat\omega_{0,t}\longrightarrow \omega_P \qquad \text{in }C_{\mathrm{loc}}^\infty(B_{g_D}(\pi(q),i_0)\times \mathbb C).
\end{equation}
In the following proposition, we show that the torsion terms arising from the fixed trivializations vanish in the limit as $t \to 0$. Consequently, after passing to a subsequence, $\widehat{\omega}_{0,t}$ converges locally smoothly to $\omega_P$ on $D \times \mathbb{C}$, while $v_t$ converges locally smoothly to a bounded smooth function $v \in L^\infty(D \times \mathbb{C})$. By Lemma \ref{lem:product-rigidity}, the limiting function $v$ must be constant. Rescaling back to the original setting then yields \eqref{eq: rough asymptotics of ddbar u and gradient u}.

\begin{proposition}\label{prop:natural-smallness}
For every complete solution $u$ of \eqref{eq:CMA}, we have
\begin{equation}\label{eq:hessian-small}
 \lim_{t\to 0^+}\sup_{\{\frac{t}{2}\leq x\leq2t\}}|\ddbar u|_{g_0} =0.
\end{equation}
\begin{equation}\label{eq:gradient-small}
     \lim_{t\to 0^+}\sup_{\{\frac{t}{2}\leq x\leq2t\}}t^{-\frac{1}{2}}|d u|_{g_0} =0.
\end{equation}
\end{proposition}

\begin{proof}
\eqref{eq:hessian-small}: Let $\mathcal{X}$ be the finite trivialisation of line bundle $L$ as in Definition \ref{def:cuspidal-neighbourhood}. For each $i\in I$, we fix a point $z_i\in U_i$.
 We assume also that the transition map $\phi_j\circ \phi_i^{-1}: U_i\cap U_j\times \C\mapsto  U_i\cap U_j\times \C$ is given by
\begin{equation}
    \begin{split}
       &\phi_j\circ \phi_i^{-1} : U_i\cap U_j\times \C\mapsto  U_i\cap U_j\times \C\\
         &\phi_j\circ\phi_i^{-1}(z,\xi)=(z,e^{G_{ij}(z)}\xi)\\
    \end{split}
\end{equation}
Since those are finite, we assume that $\{G_{ij}\}_{i,j\in I}$ has uniform $C^k$-norm with respect to metric $\omega_D$.

Now we argue by contradiction. Suppose that there is a sequence of points $\{p_k\}_{k\in\mathbb N}$ satisfying $\lim_{k\to\infty}x(p_k)=0$ and positive number $\eta>0$ such that
\begin{equation}\label{eq: contracdction eq in natural scale smallness}
    |\ddbar u|_{g_0}(p_k)\ge\eta.
\end{equation}
Define $t_k:=x(p_k)$ for all $k\in\mathbb N$.

Under each trivialization $(U_i,\phi_i)$, it is obvious that 
\begin{equation}
    \{x=t_k\}\cap \pi^{-1}(U_i)=\phi_i^{-1}\left((U_i\times \C)\cap \{\varphi_i-2\Re\log\xi=t_k^{-1}\}\right).
\end{equation}
Since we have fixed point $z_i\in U_i$, we fix $\zeta_{i}^k\in \R$ such that $\varphi(z_i)-2\zeta_i^k=t_k^{-1}$. We define a holomorphism as follows:
\begin{equation}
    \begin{split}
       & \psi_i^k: U_i\times \{|\Re W|\le t_k^{-\frac{1}{4}}\}\mapsto E,\\
       &\psi_i^k(z,W):=\phi_i^{-1}(z,\exp\{\zeta_i^k+Wt_k^{-\frac{1}{2}}\}).
    \end{split}
\end{equation}
As we did in Definition \ref{def:cuspidal-neighbourhood}, if $t_k$ is sufficiently small, $\psi_i^k$ is a well-defined local biholomorphism and we have
\begin{equation}
    \psi_i^k(U_i\times \{|\Re W|\le t_k^{-\frac{1}{4}}\})\subset \{\frac{t_k}{2}\le x\le 2t_k\}.
\end{equation}
Define $v_i^k:=t_k^{-1}(\psi_i^k)^\ast u$ and $\omega_i^k:=t_k^{-1}(\psi_i^k)^\ast \omega_0$. By previous estimates, there exists a uniform constant $C>1$ such that for all $i\in I$, $k$ sufficiently large, we have
\begin{equation}
    \begin{split}
        &C^{-1}\omega_i^k\le \omega_i^k+\ddbar v_i^k\le C\omega_i^k;\\
   &\sup_{k\in\mathbb N}\sup_{i\in I} \sup_{U_i\times \{|W|\le t_k^{-\frac{1}{4}}\}}|\partial v_i^k|_{g_i^k}+|v_i^k|\le C.
    \end{split}
\end{equation}

We claim that \eqref{eq: contracdction eq in natural scale smallness} implies that 
\begin{equation}\label{eq: contradiction natural scale 2}
    \inf _{k}\sup_{i\in I}\sup_{U_i\times \{|\Re W|\le t_k^{-\frac{1}{4}}\}}|\ddbar v_i^k|_{g_i^k}\ge\eta.
\end{equation}
To view this, it suffices to show that for sufficiently large $k$, there is a $j\in I$ such that $p_k\in \psi_j^k(U_j\times \{|\Re W|\le t_k^{-\frac{1}{4}}\})$. Obviously, there is a $j\in I$ such that $\pi(p_k)\in U_j$. Let $(z_j,\xi_j^k=e^{\zeta^k_j})\in U_j\times \C$ be the fixed point and suppose that $\phi_j(p_k)=(\pi(p_k),\xi_k)$. It remains to show $\sqrt{t_k}|\Re \log(\xi_k(\xi^k_j)^{-1})|\le t_k^{-\frac{1}{4}}$. Indeed, $\sqrt{t_k}|\Re \log(\xi_k(\xi^k_j)^{-1})|=\frac{\sqrt{t_k}}{2}|\varphi_j(z_j)-\varphi_j(\pi(p_k))|$ tends to 0 uniformly as $k$ goes to infinity. Then \eqref{eq: contradiction natural scale 2} holds.

Moreover, on $U_i\times \{|\Re W|\le t_k^{-\frac{1}{4}}\}$, we have
\begin{equation}
    \log\frac{(\omega_i^k+\ddbar v_i^k)^n}{(\omega_i^k)^n}=t_k v_{i}^k.
\end{equation}
For each compact set $K\subset \{|\Re W|\le t_k^{-\frac{1}{4}}\}$, the metric $\omega_i^k$ has uniform bounded geometry on $U_i\times K$. Then by the Evans- Krylov theorem, standard elliptic estimates stated in \cite[Section 5]{GuanLi} and in the proof of Theorem \ref{thm:existence}, the function $v_i^k$ has a bounded local $C^{m,\alpha}$-norm which is uniform on $k$. By the Arzel\`a--Ascoli theorem, after passing to a subsequence of $k$, we assume that $v_i^k$ converges to $v_i$ locally smoothly on $U_i\times \C$.

If $U_i\cap U_j\neq \emptyset$, for fixed $k$, $z\in U_i\cap U_j,W\in \{|\Re \cdot|\le t_k^{-\frac{1}{4}}\}$, we have 
\begin{equation}
    \begin{split}
        v_i^k(z,W)&=t_k^{-1}u(\phi_i^{-1}(z,e^{Wt_{k}^{-\frac{1}{2}}+\zeta_i^k}))\\
        &=t_k^{-1}u(\phi_j^{-1}\circ \phi_j\circ\phi_i^{-1}(z,e^{Wt_{k}^{-\frac{1}{2}}+\zeta_i^k}))\\
        &=t_k^{-1}u(\phi_j^{-1}(z,\exp\{G_{ij}(z)+Wt_k^{-\frac{1}{2}}+\zeta_i^k\}))\\
        &=t_k^{-1}u(\psi_j^k(z,(G_{ij}(z)+\zeta_i^k-\zeta_j^k)\sqrt{t_k}+W))\\
        &=v_j^k(z,(G_{ij}(z)+\zeta_i^k-\zeta_j^k)\sqrt{t_k}+W).
    \end{split}
\end{equation}
Since $|\zeta_i^k-\zeta_j^k|=\frac{1}{2}|\varphi_i(z_i)-\varphi_j(z_j)|$, letting $k$ go to infinity gives 
\begin{equation}
    v_i=v_j,\quad \textnormal{on $(U_i\cap U_j)\times \C$}.
\end{equation}
Hence, there is a well-defined smooth function on $D\times \C$ such that 
\begin{equation}
    \begin{split}
        v\in L^\infty(D\times \C), \quad (\omega_P+\ddbar v)^n=\omega_P^n.
    \end{split}
\end{equation}
Lemma \ref{lem:product-rigidity} implies that $\ddbar v=0$, but \eqref{eq: contracdction eq in natural scale smallness} shows that 
\begin{equation}
    \sup_{D\times \C}|\ddbar v|_{g_{P}}>0,
\end{equation}
which leads to a contradiction.

The proof of \eqref{eq:gradient-small} is verbatim since the limit function $v$ is a constant satisfying $dv=0.$
\end{proof}

Thanks to the above $L^\infty$-estimates, we automatically obtain the following high-order estimates by applying \cite[Lemma A.2]{BamlerKleiner}.

\begin{corollary}\label{cor:higher-order-est}
There exist constants $\{C_k>0\}_{k\in\mathbb N}$ such that the estimate holds for all $p$ sufficiently close to $D$:
    \begin{equation}\label{eq: high order rough estimates}
        |(\nabla^{g_0})^k\ddbar u|_{g_0}(p)\le C_kx(p)^{-\frac{k}{2}}\sup_{\{|xx(p)^{-1}-1|\le \frac{1}{2})\}}|\ddbar u|_{g_0}.
    \end{equation}
\end{corollary}
\begin{proof}
Fix $k\in \mathbb N^*$. Let $\eta_k>0$ be the constant as in \cite[Lemma A.2]{BamlerKleiner}.
    Pick $0<b<x_0/2$ so that $\{x\le 2b\}\subset E$, and such that
    \begin{equation}
        \sup_{\{x\le 2b\}}|\ddbar u|_{g_0}\le \eta_k.
    \end{equation}
    It suffices to prove \eqref{eq: high order rough estimates} on $\{x\le b\}$. Fix $p\in \{x\le b\}$ and consider its cuspidal neighborhood $\mathcal{D}_{p}(x(p))$ as in Definition \ref{def:cuspidal-neighbourhood}. Let $\widehat\omega_{0,x(p)}:=x(p)^{-1}\Phi_{x(p)}^\ast \omega_0$ and $\widetilde \omega_{0,x(p)}:=x(p)^{-1}\Phi_{x(p)}^\ast \omega$. Define $\widehat\omega_{t,x(p)}=(1+tx(p))\widehat\omega_{0,x(p)}$ and $\widetilde\omega_{t,x(p)}=(1+tx(p))\widetilde\omega_{0,x(p)}$, then both $(\widehat\omega_{t,x(p)})_{t\ge0}$ and $(\widetilde\omega_{t,x(p)})_{t\ge0}$ are K\"ahler-Ricci flow with respect to the same complex structure. Moreover, $(\widetilde\omega_{t,x(p)})_{t\ge0}$ is a Ricci-DeTurck flow.

    There exists a $r>0$ such that for all $p\in \{x\le b\}$, we have
    \begin{equation}
        \begin{split}
           & B_{\widehat g_{0,x(p)}}((\pi(p),0),r)\subset B_{g_D}(\pi(p),i_0)\times \mathbb D,\\
           &|(\nabla^{\widehat g_{t,x(p)}})^j\Rm(\widehat g_{t,x(p)})|_{\widehat g_{t,x(p)}}\le C_j,\quad \forall j\in\mathbb N.
        \end{split}
    \end{equation}
    By the choice of $b$, we have
    \begin{equation}
        H:=\sup_{B_{\widehat g_{0,x(p)}}((\pi(p),0),r)\times [0,\infty)}|\widehat g_{t,x(p)}-\widetilde g_{t,x(p)}|_{\widehat g_{t,x(p)}}\le  \sup_{\{x\le 2b\}}|\ddbar u|_{g_0}\le \eta_k.
    \end{equation}
    Then \cite[Lemma A.2 (a)]{BamlerKleiner} implies that for $r^2\ge t>0$
    \begin{equation}
        |(\nabla^{\widehat g_{t,x(p)}})^k(\widehat g_{t,x(p)}-\widetilde g_{t,x(p)})|_{\widehat g_{t,x(p)}}(\pi(p),0)\le C_k H t^{-\frac{k}{2}}.
    \end{equation}
    In particular, we have for $r^2\ge t>0$
    \begin{equation}
         |(\nabla^{g_0})^k\ddbar u|_{g_0}(p)\le C_k(1+(x(p)t)^{-1})^\frac{k}{2}H.
    \end{equation}
    Taking $t=r^2$ gives the desired bound in \eqref{eq: high order rough estimates}.
 \end{proof}
\begin{corollary}\label{interpolation inequality}
    For every complete solution to \eqref{eq:CMA}, we have
    \begin{equation}\label{eq:improvement by interpolation}
        \lim_{t\to0^+}\sup_{\{0.99t\le x\le1.01t\}}|(\nabla^{g_0})^2u|_{g_0}+t^{-\frac{1}{2}}|\nabla^{g_0}u|_{g_0}=0.
    \end{equation}
\end{corollary}
\begin{proof}
    Fix $p\in E$ such that $x(p)=t$, and it suffices to verify \eqref{eq:improvement by interpolation} on the cuspidal neighbourhood as in Definition~\ref{def:cuspidal-neighbourhood}. Let $\widehat\omega_{0,t}=t^{-1}\Phi_t^*\omega_0$ and $\widehat g_{0,t}$ be its Riemannian metric. Let $B(i_0)$ be the geodesic ball as in Definition~\ref{def:cuspidal-neighbourhood} and let $B_r$ denote the disk of radius $r$ centered at $0$ on $\C$.
    Consider the gradient tensor $V_t:=\Phi_t^*(\nabla^{g_0}u)$, it satisfies 
    \begin{equation}
        |(\nabla^{\widehat g_{0,t}})^kV_t|_{\widehat g_{0,t}}\le C_k.
    \end{equation}
    Moreover, by the interpolation inequality as in \cite[p.141]{GilbargTrudinger}, we have
    \begin{equation}
       \begin{split}
            \|V_t\|_{C^{2}(B(i_0/2)\times B_{\frac{1}{2}},\widehat g_{0,t})}&\le C\|V_t\|^{\frac{1}{4}}_{L^{\infty}(B(i_0)\times B_{1},\widehat g_{0,t})}\|V_t\|^{\frac{3}{4}}_{C^{2,\frac{2}{3}}(B(i_0)\times B_1,\widehat g_{0,t})}\\
            &\le C\|V_t\|^{\frac{1}{4}}_{L^{\infty}(B(i_0)\times B_{1},\widehat g_{0,t})}.
       \end{split}
    \end{equation}
    Thus, for $t>0$ sufficiently small, we have
    \begin{equation}
     \sup_{\{0.99t\le x\le1.01t\}}|(\nabla^{g_0})^2u|_{g_0}+t^{-\frac{1}{2}}|\nabla^{g_0}u|_{g_0}\le C\left(\sup_{\{t/2\le x\le 2t \}}t^{-\frac{1}{2}}|du|_{g_0}\right) ^{\frac{1}{4}},  
    \end{equation}
    which leads to \eqref{eq:improvement by interpolation}.
\end{proof}

\subsection{Cylindrical reduction and Schauder estimates}\label{subsec:long}
\subsubsection{Strong estimate in the \texorpdfstring{$\theta$}{\theta}-directions}\label{subsec: strong estimate on theta direction}
Let $(\mathcal{R}_\theta)_{\theta\in \mathbb S^1}$ be the fiberwise rotation action on $L$, with infinitesimal generator $\partial_\theta$. Since $\mathcal{R}_\theta^*\omega_0=\omega_0$ for all $\theta\in\mathbb S^1$, $\partial_\theta$ is a real-holomorphic Killing vector field with respect to $\omega_0$. Define $v=\mathcal{L}_{\partial_\theta} u$, where $\mathcal{L}_{\partial_\theta}$ is the Lie derivative in $\partial_\theta$-direction. Differentiating \eqref{eq:CMA} gives
\begin{equation}\label{eq:circle-linear}
 \Delta_{\omega}v=v.
\end{equation}
We can directly prove an even stronger estimate in the $\theta$-directions. We do this using an argument similar to \cite[Lemma~3.6]{FHJ}, which does not require the base to be flat. 
\begin{lemma}\label{lem: w_0 in terms of two directions}Let $d^c:=\sqrt{-1}(\bar\partial-\partial)$.
  Under the local chart $(z,\xi=re^{i\theta})$ of $E$ as in Definition~\ref{def:cuspidal-neighbourhood}, let $\alpha:=d\theta-\frac{1}{2}d^c\varphi$ be an $\mathbb S^1$-connection form, then $\alpha$ is globally defined and we have\begin{equation}
        g_0=(n+1)xg_D+2(n+1)x^2(\alpha^2+(J\alpha)^2).
    \end{equation}
    In addition, under local chart $(z,\xi=re^{i\theta})$, we have
    \begin{equation}
        \alpha=d\theta-\frac{1}{2}d^c\varphi,\quad J\alpha=r^{-1}dr-\frac{1}{2}d\varphi.
    \end{equation}
\end{lemma}
\begin{proof}
See \cite[Proof of Lemma~3.6]{FHJ}.
\end{proof}
\begin{proposition}\label{prop: theta direction}
    There exists a constant $a>0$ such that on $E$, we have
    \begin{equation}
        \sup_{E}e^{\frac{a}{x}}x^{\frac{k}{2}}|(\nabla^{g_0})^kv|_{g_0}<\infty.
    \end{equation}
\end{proposition}
\begin{proof}
Let $\alpha$ be defined as in Lemma \ref{lem: w_0 in terms of two directions}, then $\alpha=\frac{(\partial_\theta)_\flat}{2(n+1)x^2}$, where $(\partial_\theta)_\flat$ denotes the flat of $\partial_\theta$ with respect to metric $g_0$.
It follows that
\begin{equation}\label{eq: basic estimates of killing vf}
    \begin{split}
        |\partial_\theta|^2_{g_0}&=2(n+1)x^2,\\
       \nabla^{g_0}(\partial_\theta)_\flat&=\frac{1}{2}d(2(n+1)x^2\alpha)=2(n+1)xdx\wedge \alpha+(n+1)x^2d\alpha\\
       &=(n+1)x^2\left(4xJ\alpha\wedge \alpha+\omega_D\right).\\
    \end{split}
\end{equation}
Therefore 
\begin{equation}\label{eq: basic estimates of killing vf and its gradient}
     |\partial_\theta|_{g_0}+|\nabla^{g_0}\partial_\theta|_{g_0}\le Cx.
\end{equation}
   \eqref{eq: basic estimates of killing vf and its gradient} and \eqref{eq:gradient-small} imply that
\begin{equation}\label{eq:circle-start}
 |v|=O(x^{\frac32}).
\end{equation}
Moreover, \eqref{eq: basic estimates of killing vf and its gradient} and \eqref{eq:improvement by interpolation} give
\begin{equation}\label{eq: gradient bound of v}
    |\nabla^{g_0}v|_{g_0}\le |\partial_\theta|_{g_0}|(\nabla^{g_0})^2u|_{g_0}+|\nabla^{g_0}u|_{g_0}|\nabla^{g_0}\partial_\theta|_{g_0}\le Cx.
\end{equation}
The first bound makes $v\in L^2(E,g_0)$ since $\operatorname{Vol}(E,g_0)<\infty$; \eqref{eq: gradient bound of v} gives $v\in H^1(g_0,E)$. \cite[Lemma 3.6]{FHJ} therefore applies verbatim and yields that
\begin{equation}\label{eq:circle-decay}
 |(\nabla^{g_0})^k\mathcal L_{\partial_\theta}u|_{g_0}\leq C_kx^{-\frac k2}e^{-\frac ax}\qquad \forall k\in\mathbb N,
\end{equation}
holds for some $a>0$.
\end{proof}

\subsubsection{Cylindrical reduction}
Fix $t>0$, which is supposed to be sufficiently small without specific explanation. Take $\kappa>0$ which is uniformly small.  We consider the following $\mathbb S^1$-fibration:
\begin{equation}\label{eq: map Psi_t}
   \begin{split}
       \Psi_t: \mathscr{A}_{t,\kappa}:=&\left\{\exp\left(-\kappa\sqrt{\frac{2}{n+1}}\right)t\le x\le \exp\left(\kappa\sqrt{\frac{2}{n+1}}\right)t\right\}\mapsto D\times \R,\\
      &\Psi_t(q)=(\pi(q),\sqrt{\frac{n+1}{2t}}\log(tx(q)^{-1})), \quad \forall q\in \mathscr{A}_{t,\kappa}.
   \end{split}
\end{equation}
Recall that $\rho=-\sqrt{\frac{n+1}{2}}\log x$, then basic computations show $\Psi_t(\mathscr{A}_{t,\kappa})\subset D\times (-\kappa t^{-\frac{1}{2}},\kappa t^{-\frac{1}{2}})$. Obviously, $\Psi_t$ is a $\mathbb S^1$-fibration and each fibre is a $\mathbb S^1$-orbit of the rotation action $(\mathcal{R}_\theta)_{\theta\in\mathbb S^1}$. Hence, for every $\partial_\theta$-invariant smooth function $w$, $(\Psi_t)_\ast w$ is well-defined and smooth. 

Write $s$ as the $\R$-variable. For a smooth function $w$ defined on $D\times (-\kappa t^{-\frac{1}{2}},\kappa t^{-\frac{1}{2}})$, we define the linearized operator to be 
\begin{equation}\label{eq:def of operator P_t}
    \cP_t w:=(\Psi_t)_\ast\left((\Delta_{\omega_0}-\operatorname{Id})(t\Psi_t^\ast w)\right).
\end{equation}
\begin{proposition}\label{prop:Pt}
    On $D\times (-\kappa t^{-\frac{1}{2}},\kappa t^{-\frac{1}{2}})$, for any smooth function $w$, we have
  \begin{equation}\label{eq:Pt}
 \cP_t w=\frac12w_{ss}-\frac{n\sqrt{t}}{\sqrt{2(n+1)}}w_s-tw+\frac{a_t(s)}{n+1}\Delta_{\omega_D} w,\quad a_t(s)=e^{\sqrt{\frac{2t}{n+1}}s}.
\end{equation}
\end{proposition}
\begin{proof}
    We work under the local chart $(x_\alpha,y_\alpha,x,\theta), \alpha\in\{1,...,n-1\}$ as in \cite[Lemma~2.5]{FHJ}. Locally, one can factorize the $\mathbb S^1$-fibration $\Psi_t$ by the following commuting diagram:
   \begin{equation}\label{eq: reparametrization z,x,theta}
     \begin{tikzcd}
(z,\xi=re^{i\theta})\in \mathscr A_{t,\kappa} \arrow[r, "\widetilde\Psi"] \arrow[dr, "\Psi_t"]
& (z,x,\theta)\in D\times\mathbb R\times \mathbb R \arrow[d, "\operatorname{P}_t"] \\
& (z,s)\in D\times (-\kappa t^{-\frac{1}{2}},\kappa t^{-\frac{1}{2}})
\end{tikzcd}
   \end{equation}
Here $\widetilde\Psi$ is the reparametrisation map defined by
\begin{equation*}
    \widetilde\Psi(z,\xi)=(z,x(z,\xi),\arg \xi),
\end{equation*}
and $\operatorname{P}_t$ is a projection map such that 
\begin{equation*}
    \operatorname{P}_t(z,x,\theta)=(z,\sqrt{\frac{n+1}{2t}}\log (tx^{-1})).
\end{equation*}
Let $\widetilde w:=\operatorname{P}_t^\ast w$. Then \cite[Lemma~2.5]{FHJ} implies that
    \begin{equation*}
       \widetilde\Psi_\ast\left( (\Delta_{\omega_0}-\operatorname{Id})\widetilde\Psi^\ast(t\widetilde w)\right)=\frac{t}{n+1}\left(x^2\widetilde w_{xx}+(n+1)x\widetilde w_x-(n+1)\widetilde w+x^{-1}\Delta_{\omega_D}\widetilde w\right).
    \end{equation*}
    Since $\widetilde w=\operatorname{P}_t^\ast w$, we have
    \begin{equation*}
       \partial_sx=-\sqrt{\frac{2t}{n+1}} x \quad  \partial_s w=\partial_x \widetilde w\cdot  \partial_sx ,\quad \partial_s^2 w=\partial^2_x \widetilde w\cdot ( \partial_sx )^2+\partial_x \widetilde w\cdot  \partial^2_sx.
    \end{equation*}
  Locally we have $\Psi_t=\operatorname{P}_t\circ \widetilde\Psi$, we get
    \begin{equation*}
        \cP_tw=\frac{1}{2}w_{ss}-\frac{n\sqrt{t}}{\sqrt{2(n+1)}}w_s-tw+\frac{tx^{-1}\Delta_{\omega_D}w}{n+1}.
    \end{equation*}
    Then \eqref{eq:Pt} follows by defining $a_t(s)=tx^{-1}$.
\end{proof}

Define $g_{\mathrm{cyl}}:=g_D+ds^2$. For all $p\in D\times \R$ and $r>0$, let $B(p,r)$ denote the $g_{\mathrm{cyl}}$-geodesic ball of radius $r$ centered at $p$ . We use the following weighted H\"older norm as in \cite{HT20} throughout this section.
\begin{definition}[Weighted H\"older norm]
    For any $k\in\mathbb N,\alpha \in (0,1),\,\sigma,r\in(0,\infty)$, let $p\in D\times \mathbb R$, for any smooth tensor $T$ on $B(p,2r)$, we define the weighted H\"older norm as follows:
    \begin{equation}\label{eq:scaled-holder}
        \|T\|_{C_{\sigma}^{k,\alpha}(B(p,r))}:=\sum_{j=0}^k\sigma^j\|\nabla^{j,g_{\mathrm{cyl}}}T\|_{L^\infty(B(p,r))}+\sigma^{k+\alpha}[\nabla^{k,g_{\mathrm{cyl}}}T]_{C^\alpha(B(p,r))}.
    \end{equation}
    Here and below $\nabla$ and the H\"older seminorms are taken with respect to the fixed product metric $g_{\mathrm{cyl}}$.  We also take the convention that $ \|T\|_{C_{\sigma}^{k,0}(B(p,r))}=\|T\|_{C_{\sigma}^{k}(B(p,r))}$. 

Moreover, for smooth tensor $T$ defined on $D\times (-\kappa t^{-\frac{1}{2}},\kappa t^{-\frac{1}{2}})$, we define
    \begin{equation*}
        \mathbf A^{k,\alpha}_{\sigma,B(p,r)}(T):= \|\nabla^2T\|_{C_{\sigma}^{k,\alpha}(B(p,r))}+t^{\frac12} \|\nabla T\|_{C_{\sigma}^{k,\alpha}(B(p,r))}.
    \end{equation*}
\end{definition}
The following theorem is a minor extension of the Schauder estimates as in \cite[Theorem 3.14]{HT20}, since the operator $\cP_t$ as in \eqref{eq:def of operator P_t} has a warped product structure.
\begin{theorem}[Warped cylindrical Schauder estimate]\label{thm:long-cylinder}
Fix $\kappa,t\in (0,1]$. For all $k\in\mathbb N,\alpha\in (0,1)$, there exist constants $C_k=C_k(\alpha)>0,\delta_k=\delta_k(\alpha)>0$ such that for all $p\in D\times \R, 0<\rho<R\le \delta_kt^{-\frac{1}{2}}$ satisfying $B(p,2R)\subset D\times (-\kappa t^{-\frac{1}{2}},\kappa t^{-\frac12})$, we have
    \begin{equation}\label{eq:long-cylinder}
        \begin{split}
               \|w\|_{C_{R-\rho}^{k+2,\alpha}(B(p,\rho))}\le &C_k\left((R-\rho)^2\|\mathcal{P}_t w\|_{C^{k,\alpha}_{R-\rho}(B(p,R))}+\|w\|_{L^\infty(B(p,R))}\right),
          \end{split}
    \end{equation}
    for all scalar function $w\in C^{k+2,\alpha}_{\operatorname{loc}}(B(p,2R))$.
\end{theorem}
\begin{proof}
Take $\delta_k\in (0,1)$ sufficiently small and decrease it below if necessary. We prove \eqref{eq:long-cylinder} for $0<\rho<R\le \delta_kt^{-\frac12}$. Set $a=a_t(p)$ and define
\begin{equation}\label{eq:def of P^a}
    \cP^a:=\frac{1}{2}\partial_s^2+\frac{a}{n+1}\Delta_{\omega_D}.
\end{equation}
On $D\times (-\kappa t^{-\frac{1}{2}},\kappa t^{-\frac{1}{2}})$, we have
\begin{equation}\label{eq:image bound of a_t}
  e^{-\sqrt{\frac{2}{n+1}}\kappa} \le a_t(s)\le e^{\sqrt{\frac{2}{n+1}}\kappa},\quad \forall s\in (-\kappa t^{-\frac{1}{2}},\kappa t^{-\frac{1}{2}}).
\end{equation}
Then applying \cite[Theorem 3.14]{HT20} shows that
 \begin{equation}\label{eq:HT direct apply}
        \begin{split}
            [\nabla^{k+2}w]_{C^\alpha(B(p,\frac{R+\rho}{2}))}\le C_k\left([\nabla^k\mathcal{P}^a w]_{C^\alpha(B(p,R))}+(R-\rho)^{-k-2-\alpha}\|w\|_{L^\infty(B(p,R))}\right)
        \end{split}
    \end{equation}
    holds for some constant $C_k$ independent of $p$ and $a$. The interpolation inequality as in \cite[Lemma 3.5]{HT20} implies that
    \begin{equation}\label{eq:HT lemma 3.5}
       \begin{split}
            &\sum_{j=0}^{k+2}(R-\rho)^{j-2}\|\nabla^{j}w\|_{L^\infty(B(p,\rho))}\\\le& C_k\left((R-\rho)^{k+\alpha}[\nabla^{k+2}w]_{C^\alpha(B(p,\frac{R+\rho}{2}))}+(R-\rho)^{-2}\|w\|_{L^\infty(B(p,\frac{R+\rho}{2}))}\right).
       \end{split}
    \end{equation}
  Combining \eqref{eq:HT direct apply} and \eqref{eq:HT lemma 3.5} yields that
    \begin{equation}\label{eq:schauder for fixed op}
        \begin{split}
            &(R-\rho)^{-2}\|w\|_{C_{R-\rho}^{k+2,\alpha}(B(p,\rho))}
            \le C_k\left(\|\mathcal{P}^a w\|_{C^{k,\alpha}_{R-\rho}(B(p,R))}+(R-\rho)^{-2}\|w\|_{L^\infty(B(p,R))}\right).
        \end{split}
    \end{equation}
By definition \eqref{eq:def of operator P_t} and \eqref{eq:def of P^a},
    \begin{equation*}
        \mathcal{P}_t-\mathcal{P}^a=-\frac{n\sqrt{t}}{\sqrt{2(n+1)}}\partial_s-t\operatorname{Id}+\frac{a_t-a}{n+1}\Delta_{\omega_D}.
    \end{equation*}
Then it follows by \eqref{eq:schauder for fixed op} that
    \begin{equation}\label{eq:substitution of P^a by P_t}
        \begin{split}
           (R-\rho)^{-2}\|w\|_{C_{R-\rho}^{k+2,\alpha}(B(p,\rho))}\le &C_k\left(\|\mathcal{P}_t w\|_{C^{k,\alpha}_{R-\rho}(B(p,R))}+(R-\rho)^{-2}\|w\|_{L^\infty(B(p,R))}\right)\\
            &+C_k\sqrt{t}\|\nabla w\|_{C_{R-\rho}^{k,\alpha}(B(p,R))}+C_kt\|w\|_{C_{R-\rho}^{k,\alpha}(B(p,R))}\\
            &+C_k \|(a_t-a)\Delta_{\omega_D}w\|_{C_{R-\rho}^{k,\alpha}(B(p,R))}.
        \end{split}
    \end{equation}
     Observe that on $B(p,R)$, for all $j\in\mathbb N,\alpha\in (0,1)$, by defining $c:=\sup_{D\times (-\kappa t^{-\frac12},\kappa t^{-\frac12})}a_t$, we have
    \begin{equation}\label{eq:before Holder bound for a_t}
   \begin{split}
       & \sup_{B(p,R)}|a_t-a|\le cRt^{\frac12}\\
       &\sup_{B(p,R)}|\nabla^{j+1}(a_t-a)|_{g_{\mathrm{cyl}}}\le ct^{\frac {j+1}2},\\
       &[\nabla^j(a_t-a)]_{C^\alpha(B(p,R))}\le ct^{\frac{j+1}{2}}R^{1-\alpha}.
   \end{split}
    \end{equation}
   The bound $R-\rho<R\le \delta_k t^{-\frac12}$ implies that
    \begin{equation}\label{eq:Holder bound for a_t}
        \|a_t-a\|_{C^k_{R-\rho}(B(p,R))}\le \|a_t-a\|_{C^{k,\alpha}_R(B(p,R))}\le c\delta_k,\quad \forall j\in\mathbb N,\alpha\in [0,1).
    \end{equation}
   Condition $R-\rho<R\le\delta_kt^{-\frac12}$, \eqref{eq:substitution of P^a by P_t} together with \eqref{eq:Holder bound for a_t} give
    \begin{equation}\label{eq:ingredient to use HT lemma 3.4}
          \begin{split}
           (R-\rho)^{-2}\|w\|_{C_{R-\rho}^{k+2,\alpha}(B(p,\rho))}\le &C_k\left(\|\mathcal{P}_t w\|_{C^{k,\alpha}_{R-\rho}(B(p,R))}+(R-\rho)^{-2}\|w\|_{L^\infty(B(p,R))}\right)\\
            &+C_k\delta_k(R-\rho)^{-2}\|w\|_{C_{R-\rho}^{k+2,\alpha}(B(p,R))}.
        \end{split}
    \end{equation}
We can take $\delta_k>0$ such that $C_k\delta_k\le\varepsilon<1$. Then for all $0<\rho<R\le \delta_k t^{-\frac{1}{2}}$, we have
   \begin{equation}\label{eq:ingredient to use HT lemma 3.4*}
          \begin{split}
           (R-\rho)^{-2}\|w\|_{C_{R-\rho}^{k+2,\alpha}(B(p,\rho))}\le &C_k\left(\|\mathcal{P}_t w\|_{C^{k,\alpha}_{R-\rho}(B(p,R))}+(R-\rho)^{-2}\|w\|_{L^\infty(B(p,R))}\right)\\
            &+\varepsilon(R-\rho)^{-2}\|w\|_{C_{R-\rho}^{k+2,\alpha}(B(p,R))}.
        \end{split}
    \end{equation}
Applying \cite[Lemma 3.4]{HT20} yields that
    \begin{equation}
        \begin{split}
               \|w\|_{C_{R-\rho}^{k+2,\alpha}(B(p,\rho))}\le &C_k\left((R-\rho)^2\|\mathcal{P}_t w\|_{C^{k,\alpha}_{R-\rho}(B(p,R))}+\|w\|_{L^\infty(B(p,R))}\right),
          \end{split}
    \end{equation}
    holds for all $0<\rho<R\le \delta_k t^{-\frac{1}{2}}$, and $C_k$ is a constant independent of $t$.
\end{proof}

\subsection{Non-linear analysis on the Monge-Amp\`re equation}\label{subsec:formal}
Fix small $t,\kappa\in (0,1]$ and consider the region $\mathscr A_{t,\kappa}$. Let $\Psi_t$ be the map defined in \eqref{eq: map Psi_t}.

\begin{lemma}\label{lem: comparability of g_0 and pull-back metric}
    On $\mathscr A_{t,\kappa}$, there exist constants $C>1,\{C_k>0\}_{k\in\mathbb N}$ independent of $t$ and $\kappa$ such that 
    \begin{equation}\label{eq: comparability of g_0 and pull-bacl metric}
        \begin{split}
            &C^{-1}g_0\le t(\Psi_t)^\ast g_{\mathrm{cyl}}+t^2\alpha^2\le C g_0,\\
           & \sup_{\mathscr A_{t,\kappa}}\left|(\nabla^{g_0})^k\left(t(\Psi_t)^\ast g_{\mathrm{cyl}}+t^2\alpha^2-g_0\right)\right|_{g_0}\le C_k t^{-\frac{k}{2}},\quad \forall k\in\mathbb N.
        \end{split}
    \end{equation}
\end{lemma}
\begin{proof}
    Indeed, we have
    \begin{equation}
        \begin{split}
            t(\Psi_t)^\ast g_{\mathrm{cyl}}+t^2\alpha^2&=tg_D+\frac{n+1}{2}x^{-2}dx^2+t^2\alpha^2\\
            &=tg_D+2(n+1)x^2 J\alpha^2+t^2\alpha^2
        \end{split}
    \end{equation}
    Then \eqref{eq: comparability of g_0 and pull-bacl metric} follows directly from Lemma \ref{lem:derivatives of x}.
\end{proof}

\begin{lemma}\label{lem: well-defined metric on D}
   There exist constants $\varepsilon_0>0,C>1$ such that the following holds:

   Fix $\kappa,t\in (0,1]$. Let $u$ be a $\partial_\theta$-invariant smooth function defined on $\mathscr A_{t,\kappa}$ satisfying that
    \begin{equation}\label{eq: smalness in lemma 4.12}
        \sup_{\mathscr A_{t,\kappa}}|(\nabla^{g_0})^2u|_{g_0}+t^{-\frac{1}{2}}|\nabla^{g_0}u|_{g_0}\le \varepsilon,\qquad\varepsilon\in [0,\varepsilon_0].
    \end{equation}
    Then for all fixed $x\in (e^{-\sqrt{\frac{2}{n+1}}\kappa }t,e^{\sqrt{\frac{2}{n+1}}\kappa }t)$, the following Hermitian 2-form on $D$
    \begin{equation}\label{eq: metric well defined on D}
        h_x:=(1+(n+1)^{-1}xu_x)\omega_D-\frac{x\sqrt{-1}\partial u_x\wedge\bar\partial u_x}{(n+1)^2+(n+1)(2xu_x+x^2u_{xx})}+\frac{\ddbar u}{(n+1)x}
    \end{equation}
    defines a metric on $D$ and 
    \begin{equation}\label{comparability of metric well-defined on D}
    C^{-1}\omega_D\le     h_x\le C\omega_D
    \end{equation}
\end{lemma}
\begin{proof}
Here we abuse the notation $u$. Let $u=(\Psi_t)_\ast u$, then all the $\partial_x$-derivatives are taken for the function $u$ living on $D\times (-\kappa t^{-\frac12},\kappa t^{-\frac12})$. Lemma \ref{lem: comparability of g_0 and pull-back metric} allows us to obtain
\begin{equation*}
  \begin{split}
       & |u_x|\le |\partial_x||\nabla u|\le C(n)x^{-1}t^{-\frac{1}{2}}|\nabla u|\le Cx^{-1}|\nabla^{g_0}u|_{g_0};\\
       &|\partial u_x|_{g_D}\le C(n)\left(|\nabla \partial_x||\nabla u|+|\partial_x||\nabla^2 u|\right)\le Cx^{-1}\left(|\nabla^{g_0}u|_{g_0}+t^{\frac12}|(\nabla^{g_0})^2u|_{g_0}\right);\\
       & |u_{xx}|\le C(n)|\partial_x|\left(|\nabla\partial_x||\nabla u|+|\partial_x||\nabla^2 u|\right)\le Cx^{-2}\left(t^{-\frac12}|\nabla^{g_0}u|_{g_0}+|(\nabla^{g_0})^2u|_{g_0}\right);\\
       &|\ddbar u|_{g_D}\le |\nabla^2 u|\le Ct\left(t^{-\frac12}|\nabla^{g_0}u|_{g_0}+|(\nabla^{g_0})^2u|_{g_0}\right).
  \end{split}
\end{equation*}
The control in \eqref{eq: smalness in lemma 4.12} implies that
    \begin{equation*}
        |xu_x|+|x^2u_{xx}|+x^{\frac{1}{2}}|\partial u_x|_{g_D}+x^{-1}|\ddbar u|_{g_D}\le C\varepsilon.
    \end{equation*}
    Then $h_x$ is a well-defined Hermitian metric on $D$ and \eqref{comparability of metric well-defined on D} holds for some constant $C$ depending on the upper bound of $\varepsilon_0$, provided that $\varepsilon_0$ is sufficiently small.
\end{proof}
\begin{definition}
    For any smooth tensor $T$ defined on $D\times (-\kappa t^{-\frac{1}{2}},\kappa t^{-\frac{1}{2}})$, let $k\in\mathbb N^*,\alpha\in (0,1),\,\sigma>0$, for $p\in D\times \R$ and $r>0$ satisfying $$B(p,2r)\subset D\times (-\kappa t^{-\frac{1}{2}},\kappa t^{-\frac{1}{2}}),$$ we define
    \begin{equation*}
        \mathbf P^{k,\alpha}_{\sigma,B(p,r)}(T)=\sum_{1\le j\le k}\sum_{\substack{1\le i_1,...,i_j\le k\\ \sum_{l=1}^ji_l=k}}\sum_{l=1}^j\mathbf A^{i_l,\alpha}_{\sigma,B(p,r)}(T)\prod_{\substack{q=1\\q\neq l}}^j\mathbf A^{i_q,0}_{\sigma,B(p,r)}(T).
    \end{equation*}
    Here our conventions for $k=0$ and $\alpha=0$ are:
    \begin{equation*}
        \begin{split}
               \mathbf P^{0,\alpha}_{\sigma,B(p,r)}(T)=\mathbf A^{0,\alpha}_{\sigma,B(p,r)}(T),\qquad  \mathbf P^{0,0}_{\sigma,B(p,r)}(T)=\mathbf A^{0,0}_{\sigma,B(p,r)}(T).
        \end{split}
    \end{equation*}
\end{definition}
\begin{lemma}\label{lem: tech base}
Let $\varepsilon_0>0$ be as in Lemma~\ref{lem: well-defined metric on D}.
Let $t,\kappa\in (0,1],\alpha\in (0,1)$ and let $u,v$ be two $\partial_\theta$-invariant functions on $\mathscr A_{t,\kappa}$. Suppose there are constants $C>1,\{C_k>0\}_{k\in\mathbb N}$ such that
    \begin{equation}
        \begin{split}
        &\sup_{\mathscr A_{t,\kappa}}|(\nabla^{g_0})^2u|_{g_0}+t^{-\frac{1}{2}}|\nabla^{g_0}u|_{g_0}\le \varepsilon_0,\\
            &C^{-1}\omega_0\le \omega_0+\ddbar u\le C\omega_0,\\
            &\sup_{\mathscr A_{t,\kappa}}|(\nabla^{g_0})^ku|_{g_0}\le C_k t^{1-\frac{k}{2}},\quad \forall k\in\mathbb N.
        \end{split}
    \end{equation}
Then the function 
    \begin{equation}
      \psi_{u,v}:=  (\Delta_{\omega_0}-\Delta_{\omega_0+\ddbar u})v,
    \end{equation}
    is $\partial_\theta$-invariant. Moreover, there exist constants $\{A_k>0\}_{k\in\mathbb N}$ depending on the upper bound of  $C,\{C_k\}_{k\in\mathbb N}$ and independent of $t$ and $\kappa$ such that for all $k\in\mathbb N, p\in D\times \R$ and $0<\sigma\le R$ satisfying $$B(p,2R)\subset D\times (-\kappa t^{-\frac{1}{2}},\kappa t^{-\frac{1}{2}}),$$ we have
    \begin{equation}\label{eq: bound useful for induction formula}
  \begin{aligned}
    \left\|(\Psi_t)_\ast\psi_{u,v}\right\|_{C^{k,\alpha}_\sigma(B(p,R))}\le A_k\sum_{\substack{0\le a,b\le k\\ a+b=k}}\bigl\{&\mathbf P_{\sigma,B(p,R)}^{a,\alpha}(U)\mathbf A_{\sigma,B(p,R)}^{b,0}(V) \\
    &+\mathbf P_{\sigma,B(p,R)}^{a,0}(U)\mathbf A_{\sigma,B(p,R)}^{b,\alpha}(V)\bigr\}.
  \end{aligned}
    \end{equation}
    Here $U=t^{-1}(\Psi_t)_\ast u, V=t^{-1}(\Psi_t)_\ast v$.
\end{lemma}
\begin{proof}
    Since $\partial_\theta$ is a real-holomorphic Killing vector filed, we have $\mathcal{L}_{\partial_\theta}(\omega_0+\ddbar u)=0$, which allows us to show that
    \begin{equation}
        \mathcal{L}_{\partial_\theta}\left((\Delta_{\omega_0}-\Delta_{\omega_0+\ddbar u})v\right)=0.
    \end{equation}
    
    In the following, we work under the local chart $(x_\alpha,y_\alpha,x,\theta), \alpha\in\{1,...,n-1\}$ as in \cite[Lemma~2.5]{FHJ}. Locally, one can factorize the $\mathbb S^1$-fibration as in \eqref{eq: reparametrization z,x,theta}. For any $\partial_\theta$-invariant function $w$, the Hermitian matrix $M$ of $\ddbar w$ is given by:
    \begin{equation}\label{eq: hermitian matrix of ddbar u}
    \begin{split}
         & M_{\alpha\bar\beta}=w_{\alpha\bar\beta}+x^2g_{D\alpha\bar\beta}w_x-x^2\varphi_\alpha w_{x\bar\beta}-x^2\varphi_{\bar\beta}w_{\alpha x}+(x^4w_{xx}+2x^3w_x)\varphi_{\alpha}\varphi_{\bar\beta},\\
           &M_{n\bar\alpha}=\frac{x^2}{z_n}(w_{\bar\alpha x}-\varphi_{\bar\alpha}(2xw_x+x^2w_{xx})),\\
           & M_{n\bar n}=\frac{1}{|z_n|^2}(2x^3w_x+x^4w_{xx}).
    \end{split}
    \end{equation}
    Define $E_w:=\frac{1}{n+1}(2xw_x+x^2w_{xx})$. The Hermitian matrix $H$ of metric $\omega_0+\ddbar u$ is:
    \begin{equation}\label{eq: hermitian matrix of w+ddbar u}
       \begin{split}
           & H_{\alpha\bar\beta}=u_{\alpha\bar\beta}+((n+1)x+x^2u_x)g_{D\alpha\bar\beta}+(n+1)x^2\varphi_\alpha\varphi_{\bar\beta}(1+E_u)-x^2\varphi_\alpha u_{x\bar\beta}-x^2\varphi_{\bar\beta}u_{\alpha x},\\
           &H_{n\bar\alpha}=\frac{x^2}{z_n}u_{x\bar\alpha}-\frac{(n+1)x^2}{z_n}\varphi_{\bar\alpha}(1+E_u),\\
           &  H_{n\bar n}=\frac{(n+1)x^2}{|z_n|^2}(1+E_u).
       \end{split}
    \end{equation}
  For $\alpha,\beta\in\{1,...,n-1\}$, define 
  \begin{equation}
      (n+1)xh_{\alpha\bar\beta}:=u_{\alpha\bar\beta}+((n+1)x+x^2u_x)g_{D\alpha\bar\beta}-\frac{x^2u_{\alpha x}u_{\bar\beta x}}{(n+1)(1+E_u)}.
  \end{equation}
  By Lemma \ref{lem: well-defined metric on D}, $h$ is a definite positive matrix. A simple calculation shows that
    \begin{equation}\label{eq: H^-1}
    \begin{split}
        & H^{\bar\beta\alpha}=((n+1)x)^{-1}h^{\bar\beta \alpha},\\
        & H^{\bar\alpha n}=\frac{1}{(n+1)x}h^{\bar\alpha\beta}\left(\varphi_{\beta}  z_n-\frac{ z_nu_{x\beta}}{(n+1)(1+E_u)}\right),\\
        & H^{n\bar n}=\frac{|z_n|^2}{(n+1)x^2(1+E_u)}+\frac{|z_n|^4}{(n+1)^3x^5(1+E_u)^2}H_{n\bar\alpha}h^{\bar\alpha\beta}H_{\beta\bar n}.
    \end{split}
    \end{equation}
    Hence, one can compute the K\"ahler Laplacian of $v$ with respect to $\omega_0+\ddbar u$ in the following way:
    \begin{equation}
        \begin{split}
            \Delta_{\omega_0+\ddbar u}v=((n+1)x)^{-1}h^{\alpha\bar\beta}V_{\alpha\bar \beta}+2\Re (H^{n\bar\alpha}V_{\bar\alpha n})+H^{n\bar n}V_{n\bar n}
        \end{split}
    \end{equation}
   Moreover, \eqref{eq: H^-1} implies that
    \begin{equation*}
       \begin{split}
            h^{\alpha\bar\beta}-g_D^{\alpha\bar\beta}=&-h^{\alpha\bar\delta}\left(\frac{1}{(n+1)x}u_{\bar\delta\gamma}+\frac{x}{n+1}u_xg_{D\bar\delta\gamma}-\frac{xu_{\bar\delta x}u_{\gamma x}}{(n+1)^2(1+E_u)}\right)g_D^{\gamma\bar\beta},\\
             H^{n\bar\alpha}-((n+1)x)^{-1}g_D^{\bar\alpha\gamma}\varphi_{\gamma}z_n=&\frac{1}{(n+1)x}\left(h^{\bar\alpha \beta}-g_D^{\bar \alpha\beta}\right)\varphi_\beta z_n-h^{\bar\alpha\beta}\frac{z_nu_{x\beta}}{(n+1)^2x(1+E_u)},\\
               H^{n\bar n}-\frac{|z_n|^2(1+g_{D}^{\alpha\bar\beta}\varphi_\alpha\varphi_{\bar\beta}x)}{(n+1)x^2}=&-\frac{|z_n|^2E_u}{(n+1)x^2(1+E_u)}+\frac{|z_n|^4}{(n+1)^3x^5(1+E_u)^2}H_{n\bar\alpha}h^{\bar\alpha\beta}H_{\beta\bar n}\\&-\frac{|z_n|^2g_{D}^{\alpha\bar\beta}\varphi_\alpha\varphi_{\bar\beta}}{(n+1)x}\\
            =&-\frac{|z_n|^2E_u}{(n+1)x^2(1+E_u)}+\frac{|z_n|^2}{(n+1)x}\varphi_\alpha\varphi_{\bar\beta}(h^{\alpha\bar\beta}-g_D^{\alpha\bar\beta})\\
            &+\frac{|z_n|^2u_{x\alpha}u_{x\bar\beta}h^{\alpha\bar\beta}}{(n+1)^3x(1+E_u)^2}-2|z_n|^2\Re \frac{\varphi_\alpha u_{x\bar\beta}h^{\alpha\bar\beta}}{(n+1)^2x(1+E_u)} .
       \end{split}
    \end{equation*}
    Thus, we can express $\Delta_{\omega_0+\ddbar u}v-\Delta_{\omega_0}v$ into three parts as follows:
    \begin{equation}
         \Delta_{\omega_0+\ddbar u}v-\Delta_{\omega_0}v=F+G+L,
    \end{equation}
    where we have 
    \begin{equation*}
      \begin{split}
          F= &\frac{1}{(n+1)x}\left(h^{\alpha\bar\beta}-g_D^{\alpha\bar\beta}\right)V_{\alpha\bar\beta}\\
          =&-h^{\alpha\bar\delta}\left(\frac{1}{(n+1)x}u_{\bar\delta\gamma}+\frac{xu_xg_{D\bar\delta\gamma}}{n+1}-\frac{xu_{\bar\delta x}u_{\gamma x}}{(n+1)^2(1+E_u)}\right)g_D^{\gamma\bar\beta}\frac{V_{\alpha\bar\beta}}{(n+1)x},
      \end{split}
    \end{equation*}
    \begin{equation*}
      \begin{split}
            G=&2\Re \left(  H^{n\bar\alpha}-((n+1)x)^{-1}g_D^{\bar\alpha\gamma}\varphi_{\gamma}z_n\right)V_{\bar\alpha n}\\
            =& 2\Re\left(\frac{(h^{\bar\alpha\beta}-g_D^{\bar\alpha\beta})\varphi_\beta }{n+1}-\frac{h^{\bar\alpha\beta}u_{x\beta}}{(n+1)^2(1+E_u)}\right)x\left(v_{\bar\alpha x}-\varphi_{\bar\alpha}(n+1)E_v\right),
      \end{split}
    \end{equation*}
    \begin{equation*}
    \begin{split}
        L= & \left(H^{n\bar n}-\frac{|z_n|^2(1+g_{D}^{\alpha\bar\beta}\varphi_\alpha\varphi_{\bar\beta}x)}{(n+1)x^2}\right) V_{n\bar n}\\
        =&-\frac{E_uE_v}{1+E_u}+xE_v\varphi_\alpha\varphi_{\bar\beta}(h^{\alpha\bar\beta}-g_D^{\alpha\bar\beta})+\frac{xE_vu_{x\alpha}u_{x\bar\beta}h^{\alpha\bar\beta}}{(n+1)^2(1+E_u)^2}-2xE_v\Re \frac{\varphi_\alpha u_{x\bar\beta}h^{\alpha\bar\beta}}{(n+1)(1+E_u)}.
    \end{split}
    \end{equation*}
    Here $E_v=\frac{1}{n+1}(2xv_x+x^2v_{xx})$.

    Now we change the variable $x$ to $s$, the chain rule implies that $-\sqrt{\frac{2}{n+1} }x\sqrt{t}u_x=u_s $. It follows that
    \begin{equation}
        E_u=\frac{1}{2t}u_{ss}-ct^{-\frac{1}{2}}u_s,\quad E_v=\frac{1}{2t}v_{ss}-ct^{-\frac{1}{2}}v_s,\quad c=\frac{1}{\sqrt{2(n+1)}}.
    \end{equation}
    Hence, locally we also have
    \begin{equation*}
      \begin{split}
            F=&-h^{\alpha\bar\delta}\left(\frac{1}{(n+1)x}u_{\bar\delta\gamma}-ct^{-\frac{1}{2}}u_s g_{D\bar\delta\gamma}-c^2\frac{u_{\bar\delta s}u_{\gamma s}}{xt(1+E_u)}\right)g_D^{\gamma\bar\beta}\\
            &\times\left(\frac{v_{\alpha\bar\beta}}{(n+1)x}-ct^{-\frac{1}{2}}v_s g_{D\alpha\bar\beta}+ct^{-\frac{1}{2}}\varphi_\alpha v_{\bar\beta s}+ct^{-\frac{1}{2}}\varphi_{\bar\beta}v_{\alpha s}+xE_v\varphi_\alpha\varphi_{\bar\beta}\right),
      \end{split}
    \end{equation*}
    \begin{equation*}
       \begin{split}
           G=&2\Re\left(\frac{(h^{\bar\alpha\beta}-g_D^{\bar\alpha\beta})\varphi_\beta }{n+1}+c\frac{h^{\bar\alpha\beta}u_{s\beta}}{(n+1)x\sqrt{t}(1+E_u)}\right)\left(-\sqrt{\frac{n+1}{2}}t^{-\frac{1}{2}}v_{\bar\alpha s}-x\varphi_{\bar\alpha}(n+1)E_v\right),
       \end{split}
    \end{equation*}
    \begin{equation*}
         \begin{split}
        L
        =&-\frac{E_uE_v}{1+E_u}+xE_v\varphi_\alpha\varphi_{\bar\beta}(h^{\alpha\bar\beta}-g_D^{\alpha\bar\beta})+c^2\frac{E_vu_{s\alpha}u_{s\bar\beta}h^{\alpha\bar\beta}}{xt(1+E_u)^2}+2ct^{-\frac{1}{2}}E_v\Re \frac{\varphi_\alpha u_{s\bar\beta}h^{\alpha\bar\beta}}{(1+E_u)}.
    \end{split}
    \end{equation*}
    For any fixed $s\in (-\kappa t^{-\frac{1}{2}},\kappa t^{-\frac{1}{2}})$, $h$ is the Hermitian matrix of Hermitian metric 
    \begin{equation}
      h_s:=  (1-ct^{-\frac{1}{2}}u_s)\omega_D-c^2t^{-1}x^{-1}(1+E_u)^{-1}\sqrt{-1}\partial u_s\wedge \bar\partial u_s+\frac{1}{(n+1)x}\ddbar u,
    \end{equation}
    defined on $D$.  Let $V=t^{-1}(\Psi_t)_{\ast}v, U=t^{-1}(\Psi_t)_{\ast}u$, $H_P:=ds^2+h_s$.
    We have the following rough expression of $(\Psi_t)_{\ast}\left(\Delta_{\omega_0+\ddbar u}v-\Delta_{\omega_0}v\right)$ by tensors' contractions:
     \begin{equation}
   \begin{split}
        (\Psi_t)_{\ast}\left(\Delta_{\omega_0+\ddbar u}v-\Delta_{\omega_0}v\right)=&\left(1+(1+E_u)^{-1}+(1+E_u)^{-2}\right)\\
        &*\left(g_{\mathrm{cyl}}^{-1}+H_P^{-1}\right)*\left(\nabla^{2}U+\sqrt{t}\nabla U+tx^{-1}\nabla^{2}U*\nabla^{2}U\right)\\
        &*\left((tx^{-1}+\sqrt{t}+x)\nabla^{2}V+(\sqrt{t}+x\sqrt{t}+t)\nabla V\right)
   \end{split}
    \end{equation}
  Then \eqref{eq: bound useful for induction formula} follows by the induction argument.
\end{proof}
 Let $u$ be the global solution to \eqref{eq:CMA} and let $\overline u$ be its average under the isometric action of $(\mathcal{R}_\theta)_{\theta\in\mathbb S^1}$. Let $\varepsilon_0$ be as in Lemma \ref{lem: well-defined metric on D}, then we take sufficiently small $t>0$ such that 
 \begin{equation}
     \sup_{\{0.99t\le x\le 1.01t\}}|(\nabla^{g_0})^2u|_{g_0}+t^{-\frac{1}{2}}|\nabla^{g_0}u|_{g_0}\le\varepsilon_0,
 \end{equation}
 thanks to Corollary \ref{interpolation inequality}. Now take $\kappa\in (0,1]$ such that $\mathscr A_{t,\kappa}\subset \{0.99t\le x\le1.01t\}$. Let $\overline u:=\frac{1}{2\pi}\int_{\mathbb S^1}(\mathcal{R}_\theta^\ast u)d\theta$ and define $w=t^{-1}(\Psi_t)_\ast \overline u$.
\begin{lemma}\label{lem: quasi-linear equation}
   On $D\times (-\kappa t^{-\frac{1}{2}},\kappa t^{-\frac{1}{2}})$, we have
\begin{equation}\label{eq:averaged}
 \cP_tw=\cQ_t(w)+E_t.
\end{equation}
In particular, for any $k\in \mathbb N,\alpha\in (0,1)$, there are constants $C_{k,\alpha},a_{k,\alpha}>0$ independent of $t$ such that for all $p\in D\times \R$ and $0<\sigma\le R$ satisfying $$B(p,2R)\subset D\times (-\kappa t^{-\frac{1}{2}},\kappa t^{-\frac{1}{2}}),$$ we have
\begin{equation}\label{eq:quadratic}
  \begin{aligned}
    \|\cQ_t(w)\|_{C^{k,\alpha}_{\sigma}(B(p,R))}\le C_{k,\alpha}\sum_{\substack{0\le a,b\le k\\ a+b=k}}\bigl\{&\mathbf P_{\sigma,B(p,R)}^{a,\alpha}(w)\mathbf A^{b,0}_{\sigma,B(p,R)}(w) \\
    &+\mathbf P_{\sigma,B(p,R)}^{a,0}(w)\mathbf A^{b,\alpha}_{\sigma,B(p,R)}(w)\bigr\},
  \end{aligned}
\end{equation}
and  $\|E_t\|_{C_\sigma^{k,\alpha}(B(p,R))}\leq C_{k,\alpha}e^{-a_{k,\alpha}/t}$.  
\end{lemma}
\begin{proof}
     Indeed, we have
    \begin{equation}
        \begin{split}
            \Delta_{\omega_0}\overline u-\overline u
            =&u-\overline u+\Delta_{\omega_0}\overline u-u\\
            =&u-\overline u+\Delta_{\omega_0}\overline u-\log\frac{\omega^n}{\omega_0^n}\\
            =&u-\overline u+\log\frac{(\omega_0+\ddbar\overline u)^n}{(\omega_0+\ddbar u)^n}+\Delta_{\omega_0}\overline u-\log\frac{(\omega_0+\ddbar\overline u)^n}{\omega_0^n}
        \end{split}
    \end{equation}
    We define $\cQ_t:=(\Psi_t)_{\ast}\left(\Delta_{\omega_0}\overline u-\log\frac{(\omega_0+\ddbar\overline u)^n}{\omega_0^n}\right)$. More precisely, we have
    \begin{equation}
        \begin{split}
          \Delta_{\omega_0}\overline u-\log\frac{(\omega_0+\ddbar\overline u)^n}{\omega_0^n}&=\Delta_{\omega_0}\overline u-\int_{0}^1\Delta_{\omega_0+s\ddbar \overline u} \overline uds\\
           &=\int_0^1(\Delta_{\omega_0}-\Delta_{\omega_0+s\ddbar \overline u})\overline uds.\\
        \end{split}
    \end{equation}
    Then \eqref{eq:quadratic} follows by Lemma \ref{lem: tech base}.
    
    On the other hand, we have
    \begin{equation}\label{eq: relation btw u and bar u}
        \begin{split}
         u-\overline u&=\frac{1}{2\pi}\int_{\mathbb S^1}(u-\mathcal{R}_\alpha^\ast u)d\alpha\\
            &=\frac{1}{2\pi}\int_{\mathbb S^1}\int_{\alpha}^0(\mathcal{R}_\theta^\ast v)d\theta d\alpha
        \end{split}
    \end{equation}
   Therefore, we have
    \begin{equation}
        \begin{split}
        \omega_0+\ddbar \overline u=\omega_0+\ddbar u-\ddbar \left(\frac{1}{2\pi}\int_{\mathbb S^1}\int_\alpha^0(\mathcal{R}_\theta^*v)d\theta d\alpha\right).
        \end{split}
    \end{equation}
    We define $E_t:=u-\overline u+\log\frac{(\omega_0+\ddbar\overline u)^n}{(\omega_0+\ddbar u)^n}=\log\frac{(\omega_0+\ddbar\overline u)^n}{\omega_0^n}-\overline u$, then the corresponding estimates hold for $E_t$ by Proposition \ref{prop: theta direction}.
\end{proof}

\begin{proposition}\label{prop: induction}
    On $E$, we have
    \begin{equation}
        |(\nabla^{g_0})^k u|_{g_0}\le C_k x,\quad \forall k\in\mathbb N.
    \end{equation}
\end{proposition}
\begin{proof}
    By Proposition \ref{prop: theta direction} and \eqref{eq: relation btw u and bar u}, it remains to show that
    \begin{equation}\label{eq: induction hypothesis}
         |(\nabla^{g_0})^k \overline u|_{g_0}\le C_k x,\quad \forall k\in\mathbb N.
    \end{equation}
    Pick $q\in E$ and suppose that $t:=x(q)$ is sufficiently small.
    Fix $\kappa\in (0,1]$ small as well and take $\alpha\in(0,1)$. We consider the region $\mathscr A_{t,\kappa}$. Let $p=\Psi_t(p)$ and $w=t^{-1}(\Psi_t)_\ast\overline u$. Let $\{\delta_k\}_{k\in\mathbb N}$ be the psotive constants given in Theorem \ref{thm:long-cylinder}. Without loss of generality, we assume that $\{\delta_k\}_{k\in\mathbb N}$ is decreasing and $\delta_0\le\kappa$.
    By Lemma \ref{lem: comparability of g_0 and pull-back metric}, it suffices to show that
    \begin{equation}\label{eq: induction assumption}
      \|w\|_{C^{k+2,\alpha}_{R_k}(B(p,R_k))}\le C_k,\quad \forall k\in\mathbb N, \quad R_k:=\frac{2^{-k}}{100}\delta_k t^{-\frac{1}{2}}.
    \end{equation}
  We prove it by induction. Theorem \ref{thm:long-cylinder} and Lemma \ref{lem: quasi-linear equation} imply that there is a constant $C>0$ such that for $0<\rho<R\le 2R_0$, 
    \begin{equation}
       \begin{split}
         (R-\rho)^{-2} \|w\|_{C^{2,\alpha}_{R-\rho}(B(p,\rho))}\le& C\mathbf A_{R-\rho,B(p,R)}^{0,\alpha}(w)\mathbf A^{0,0}_{R-\rho,B(p,R)}(w)\\
            &+C\|E_t\|_{C^{0,\alpha}_{R-\rho}(B(p,R))}+C(R-\rho)^{-2}\|w\|_{L^\infty(B(p,R))}.
       \end{split}
    \end{equation}
    By Corollary \ref{interpolation inequality}, taking $t$ sufficiently small such that $C \mathbf A_{R-\rho,B(p,R)}^{0,0}(w)\le\varepsilon<1$ yields that
     \begin{equation}
       \begin{split}
          (R-\rho)^{-2} \|w\|_{C^{2,\alpha}_{R-\rho}(B(p,\rho))}\le&\varepsilon (R-\rho)^{-2} \|w\|_{C^{2,\alpha}_{R-\rho}(B(p,R))}
            +C\|E_t\|_{C^{0,\alpha}_{R-\rho}(B(p,R))}\\
            &+C(R-\rho)^{-2}\|w\|_{L^\infty(B(p,R))},
       \end{split}
    \end{equation}
    holds for all $0<\rho<R\le R_0$.
  Then \cite[Lemma 3.4]{HT20} implies that
    \begin{equation}
           \|w\|_{C^{2,\alpha}_{R-\rho}(B(p,\rho))}\le C(R-\rho)^2\|E_t\|_{C^{0,\alpha}_{R-\rho}(B(p,R))}+C\|w\|_{L^\infty(B(p,R))},
    \end{equation}
        holds for all $0<\rho<R\le R_0$. Taking $\rho=R_0$ and $R=2R_0$ shows that
        \begin{equation}
         \|w\|_{C^{2,\alpha}_{R_0}(B(p,R_0))}\le CR_0^2\|E_t\|_{C^{0,\alpha}_{R_0}(B(p,2R_0))}+C\|w\|_{L^\infty(B(p,R))}\le C.    
        \end{equation}
    Suppose that \eqref{eq: induction hypothesis} is true for all $l\le k$. For $k+1$, and for all $0<\rho<R\le 2R_{k+1}$, we have
    \begin{equation}
         \begin{split}
            &(R-\rho)^{-2} \|w\|_{C^{k+3,\alpha}_{R-\rho}(B(p,\rho))}\\\le& C_{k+1}\sum_{\substack{0\le a,b\le k+1\\a+b=k+1}}\mathbf P_{R-\rho,B(p,R)}^{a,\alpha}(w)\mathbf A^{b,0}_{R-\rho,B(p,R)}(w)+\mathbf P_{R-\rho,B(p,R)}^{a,0}(w)\mathbf A^{b,\alpha}_{R-\rho,B(p,R)}(w)\\
              &+C_{k+1}\|E_t\|_{C^{k+1,\alpha}_{R-\rho}(B(p,R)}+C_{k+1}(R-\rho)^{-2}\|w\|_{L^\infty(B(p,R))}.
         \end{split}
    \end{equation}
    Since $2R_{k+1}\le R_k$ and $R-\rho<2R_{k+1}$, then
    by induction hypothesis and Proposition \ref{prop: theta direction}, we have
    \begin{equation*}
       \begin{split}
           (R-\rho)^{-2} \|w\|_{C^{k+3,\alpha}_{R-\rho}(B(p,\rho))}\le& C_{k+1}t+C_{k+1}(R-\rho)^{-2}+C_{k+1}\mathbf A^{0,0}_{R-\rho,B(p,R)}(w)\mathbf A^{k+1,\alpha}_{R-\rho,B(p,R)}(w)\\
            &+C_{k+1}\mathbf A^{0,\alpha}_{R-\rho,B(p,R)}(w)\mathbf A^{k+1,0}_{R-\rho,B(p,R)}(w)\\
            \le &C_{k+1}t+C_{k+1}(R-\rho)^{-2}+C_{k+1}t\mathbf A^{k+1,\alpha}_{R-\rho,B(p,R)}(w),
       \end{split}
    \end{equation*}
    holds for all $0<\rho<R\le 2R_{k+1}$.
    Then by taking $t$ sufficiently small, \cite[Lemma 3.5]{HT20} implies that for all $0<\rho<R\le 2R_{k+1}$, we have
    \begin{equation}
        \|w\|_{C^{k+3,\alpha}_{R-\rho}(B(p,\rho))}\le C_{k+1}t(R-\rho)^2+C_{k+1}.
    \end{equation}
    Set $\rho=R_{k+1}$ and $R=2R_{k+1}$, we get
    \begin{equation}
          \|w\|_{C^{k+3,\alpha}_{R_{k+1}}(B(p,R_{k+1}))}\le C_{k+1}.
    \end{equation}
   The induction principle shows that \eqref{eq: induction assumption} holds for all $k\in\mathbb N.$
\end{proof}
\begin{proof}[Proof of Theorem \ref{thm: asymptotics by power of x}]
    As the discussion in \cite[Subsection 3.2]{FHJ}, it suffices to show $u=\mathbf O (x)$ (see \cite[Definition 3.2]{FHJ}). (3.3) of \cite[Definition 3.2]{FHJ} is verified by Proposition \ref{prop: induction}. 
    
    Fix a point $p\in E$ such that $t:=x(p)$ is sufficiently small. Fix $\kappa$ to be also small. Consider the region $\mathscr A_{t,\kappa}$ and the fibration $\Psi_t$. Let $\overline u$ be the circle average of $u$ and let $w:=t^{-1}(\Psi_t)_\ast \overline{u}$. Let $d_D$ be the exterior differential operator on $D$. We show that for all $ N\in\mathbb N$, there is a constant $C_{N}$ independent of $t$ such that
    \begin{equation}\label{eq:bootstrap improvement in the proof of thm 4.1}
        \sup_{D\times (-\kappa t^{-\frac{1}{2}},\kappa t^{-\frac12})}|d_Dw|\le C_{N}t^N.
    \end{equation}
  Proposition \ref{prop: induction} gives that
  \begin{equation}
     \sup_{s\in (-\kappa t^{-\frac12},\kappa t^{-\frac12})}\sup_{D\times\{s\}} |(\nabla^{g_D})^kw|\le C_k t^{\frac{k}{2}}.
  \end{equation}
\cite[Lemma 3.3]{HT20} implies that for all $s\in (-\kappa t^{-\frac12},\kappa t^{-\frac12}),k\ge 2$, we have
\begin{equation}
  \|\nabla^{g_D}w\|_{L^\infty(D\times\{s\})}\le C_k\|(\nabla^{g_D})^kw\|_{L^\infty(D\times\{s\})}\le C_kt^{\frac{k}{2}}.
\end{equation}
Varying $k$ proves \eqref{eq:bootstrap improvement in the proof of thm 4.1}.
\end{proof}

\begin{proof}[Proof of Theorem \ref{thm:asymptotics}]
 Now we are able to complete the proof of the asymptotics Theorem \ref{thm:asymptotics} by improving the remainder $O(x^\infty)$ of Theorem \ref{thm: asymptotics by power of x} to the decay rate of the next generation of solutions of the homogeneous linearized PDE. The method follows exactly the argument of Fu--Hein--Jiang \cite[Section~4]{FHJ}. For a non-flat base, the step corresponding to Claim~2 in their proof of Proposition~4.4 requires the cylindrical estimate of Theorem~\ref{thm:long-cylinder}. We therefore defer the full proof to Appendix~\ref{sec:sharp}.
\end{proof}

\section{Geometry of cusp ends}\label{sec:geometry of cusp}

In the previous section, we obtain the existence of complete K\"ahler--Einstein metrics and their precise asymptotics on punctured negative line bundles over compact Ricci-flat manifolds. In this section, we study the precise end geometry and prove Theorem~\ref{thm:cusp-end-geometry}, and illustrate some explicit models. We keep the same notation as before.

\subsection{Volume and diameter estimates}

It follows from Lemma \ref{lem: w_0 in terms of two directions} and $J \alpha=dx/2x^2$ that,
\begin{equation} \label{eq:model-Riem-metric}
g_0=(n+1)xg_D+\frac{n+1}{2x^2}\,dx^2+2(n+1)x^2\alpha^2,
\end{equation}
and
\begin{equation} \label{eq:model-Riem-vol}
d\operatorname{Vol}_{g_0}=(n+1)^n x^{n-1}\,dx\wedge \alpha\wedge d\operatorname{Vol}_{g_D}.
\end{equation}
By Proposition~\ref{prop: induction} with $k=2$, together with \eqref{eq:CMA} and \eqref{eq:initial-decay}, we obtain
\begin{equation}\label{eq:volume-change}
 (1-Cx)g_0\leq g\leq(1+Cx)g_0,\qquad d\operatorname{Vol}_g=(1+O(x))d\operatorname{Vol}_{g_0}.
\end{equation}
We first see the volume asymptotics of ends.
\begin{proposition}\label{prop:distance-volume}
There exist $R_0,C_0>1$ such that for all $R\ge R_0$, we have
    \begin{equation} \label{eq:vol-tail}
     C_0^{-1} \exp\!\left(-n\,\sqrt{\frac2{n+1}}\,R\right) \le \operatorname{Vol}_g\{p\in E:d_g(p,Y)>R\}\le C_0\exp\!\left(-n\,\sqrt{\frac2{n+1}}\,R\right).
    \end{equation}
    In particular, $E$ has finite volume.
\end{proposition}
\begin{proof}
Fix $p\in E^\circ$. Let $(\gamma(t))_{t\in [0,T)}$ be the integral curve of vector field $\frac{\nabla^{g_0}x}{|\nabla^{g_0}x|_{g_0}^2}$ such that
\begin{equation}
    \begin{split}
       \frac{d}{dt}\gamma(t)&=\frac{\nabla^{g_0}x}{|\nabla^{g_0}x|_{g_0}^2}(\gamma(t)),\qquad \forall t\in [0,T)\\
       \gamma (0)&=p.
    \end{split}
\end{equation}
Here $T$ is defined as the maximum time such that $\gamma(t)\in E$ for all $t<T.$ We compute that
\begin{equation}
    \frac{d}{dt}x(\gamma(t))=1.
\end{equation}
Therefore, for all $t\in [0,T)$ we have $x(\gamma(t))-x(p)=t.$  By the definition of $T$, we have
\begin{equation}
    \lim_{t\to T^-}x(\gamma(t))=x_0.
\end{equation}
As a consequence, it follows from \eqref{eq:model-Riem-metric} and \eqref{eq:volume-change} that
    \begin{align*}
       d_g(p,Y)\le&\int_0^T \left|\frac{d}{dt}\gamma (t)\right|_{g}dt\\
       \le&  \int_0^T  (1 + Cx(\gamma(t))^{\frac12} \left|\frac{d}{dt}\gamma (t)\right|_{g_0}dt\\
       =& \sqrt{\frac{n+1}{2}}\int_0^T \frac{(1 + Cx(\gamma(t))^{\frac12}}{x(\gamma(t))}d(x(\gamma(t)))\\
       \le&\sqrt{\frac{n+1}{2}}\int_{x}^{x_0} \frac{(1 + Cx(\gamma(t))}{x(\gamma(t))}d(x(\gamma(t)))\\
       \le&\sqrt{\frac{n+1}2}\log\frac{x_0}{x}+C(x_0-x).
    \end{align*}
    On the other hand, for any tangent vector $V$, we have
    \begin{equation}\label{eq:V-lower}
    |V|_g\ge(1-Cx)^{\frac12}|V|_{g_0}\ge \sqrt{\frac{n+1}{2}}\frac{(1-Cx)^{\frac12}|V(x)|}{x}\ge \sqrt{\frac{n+1}{2}}\frac{(1-Cx)|V(x)|}{x}.
    \end{equation}
    Integrating \eqref{eq:V-lower} along any path $\gamma\colon [0,1] \to E$ from any $p\in E$ to $Y$ with $\gamma(0)=p$ and $\gamma(1)\in Y$ gives
    \begin{align*}
        \operatorname{Length}_g(\gamma) &\ge \sqrt{\frac{n+1}{2}}\int^1_0 \frac{1-Cx(\gamma(s))}{x(\gamma(s))} |dx(\dot\gamma(s))|ds \\
        &\ge \left|\sqrt{\frac{n+1}{2}}\int^1_0 \frac{d}{ds}\left(\log(x\circ \gamma(s))-Cx\circ \gamma(s)\right) ds \right|\\
        &=\sqrt{\frac{n+1}{2}}\left(\log\frac{x_0}{x(p)}-C(x_0-x(p))\right).
    \end{align*}
    Therefore, by taking the infimum along all such paths $\gamma$, we obtain
    \begin{equation} \label{eq:distance-estimate}
    \left|d_g(p,Y)-\sqrt{\frac{n+1}{2}}\log\frac{x_0}{x(p)}\right| \le \sqrt{\frac{n+1}{2}}C(x_0-x(p))\le \sqrt{\frac{n+1}{2}}Cx_0.
    \end{equation}

    Integrating \eqref{eq:model-Riem-vol} over $D$, the circle, and $0<x<t$, and using \eqref{eq:volume-change} and the Coarea formula gives
    \begin{equation}\label{eq:tail-volume}
    \operatorname{Vol}_g\{0<x<t\}=\frac{2\pi(n+1)^n}{n}\operatorname{Vol}_{g_D}(D)t^n(1+O(t)).
    \end{equation}

It follows from \eqref{eq:distance-estimate} that if $x(p)<x_0e^{-R/\sqrt{\frac{n+1}{2}}-Cx_0}$, then $d_g(p,Y)>R$. Conversely, if $d_g(p,Y)>R$, then $x(p)<x_0e^{-R/\sqrt{\frac{n+1}{2}}+Cx_0}$. Therefore, for $R>0$ sufficiently large, we have
\begin{equation*}
    \left\{0<x<x_0e^{-R/\sqrt{\frac{n+1}{2}}-Cx_0}\right\} \subset \left\{p\in E:d_g(p,Y)>R\right\} \subset \left\{0<x<x_0e^{-R/\sqrt{\frac{n+1}{2}}+Cx_0}\right\}.
\end{equation*}
Combining these inclusions with \eqref{eq:tail-volume}, we obtain \eqref{eq:vol-tail}.
\end{proof}

We next study the intrinsic diameter estimate of the section $Y_t$ for sufficiently small $x$, and its Gromov--Hausdorff limit with respect to the rescaled metric.

\begin{proposition} \label{prop:diameter}
Recall $Y_t=\{x=t\}\subset E$ and write $g_t=g|_{Y_t}$. Then
\begin{equation} \label{eq:diameter-end}
C^{-1} t^{\frac12}\le\operatorname{diam}(Y_t,g_t)\le C t^{\frac12},\qquad\forall t\in (0,x_0]
\end{equation}
holds for some uniform constant $C>1$. Moreover, as $t$ tends to $0$, we have the following convergence in the sense of the Gromov-Hausdorff topology.
\begin{equation}\label{eq:GH-section}
\left(Y_t,\frac{g_t}{(n+1)t}\right)\xrightarrow{\mathrm{GH}}(D,g_D).
\end{equation}
\end{proposition}
\begin{proof}
Write $g_{0,t}:=g_0|_{Y_t}=(n+1)t\,\pi^*g_D+2(n+1)t^2\alpha^2$, and let $d_{0,t}$ be the intrinsic distance induced by $g_{0,t}$ on $Y_t$. Choose $p_1,p_2 \in Y_t$ with $q_i=\pi(p_i) \in D$ for $i=1,2$. For any curve $\gamma \subset Y_t$ connecting $p_1,p_2$, we have
 \begin{equation*}
      |\dot\gamma|_{g_{0,t}}^2=(n+1)t\,|d\pi(\dot\gamma)|_{g_D}^2+2(n+1)t^2\alpha(\dot\gamma)^2\ge (n+1)t\,|d\pi(\dot\gamma)|_{g_D}^2,
 \end{equation*}
    which yields
  \begin{equation*}
        \operatorname{Length}_{g_{0,t}}(\gamma)\ge \sqrt{(n+1)t}\,\operatorname{Length}_{g_D}(\pi\circ\gamma)\ge \sqrt{(n+1)t}\,d_D(q_1,q_2).
  \end{equation*}
    By taking the infimum for all such curves, we obtain
    \begin{equation} \label{eq:distance-low}
    d_{0,t}(p_1,p_2)\ge\sqrt{(n+1)t}\,d_D(q_1,q_2).
    \end{equation}

Choose a minimizing geodesic $\ell\subset D$ starting from $\ell(0)=q_1$ and ending with $\ell(1)=q_2$. Let $\tilde \ell \subset Y_t$ be the lift of $\ell$ satisfying $\tilde \ell(0)=p_1$ such that $\pi \circ \tilde \ell = \ell$ and $\alpha(\dot{\tilde \ell})=0$. Hence
\begin{equation*}
    \operatorname{Length}_{g_{0,t}}(\tilde\ell)=\sqrt{(n+1)t}\,\operatorname{Length}_{g_D}(\ell)=\sqrt{(n+1)t}\,d_D(q_1,q_2).
\end{equation*}
However, $\tilde \ell(1)=\tilde p_2$ may be different from $p_2$, while they lie on the same circle with radius $\sqrt{2(n+1)}\,t$. We choose the shorter arc linking $\tilde p_2,p_2$ with length at most $\pi\sqrt{2(n+1)}\,t$, so that
\begin{equation} \label{eq:distance-up}
d_{0,t}(p_1,p_2)\le\sqrt{(n+1)t}\,d_D(q_1,q_2)+\pi\sqrt{2(n+1)}\,t.
\end{equation}
Combing \eqref{eq:distance-up} and \eqref{eq:distance-low}, we get
\begin{equation} \label{eq:distance-comparison}
0\le d_{0,t}(p_1,p_2)-\sqrt{(n+1)t}\,d_D(q_1,q_2)\le \pi\sqrt{2(n+1)}\,t.
\end{equation}
Consequently, we obtain
\begin{equation}
\sqrt{(n+1)t}\,\operatorname{diam}(D,g_D)\le \operatorname{diam}(Y_t,g_{0,t})\le \sqrt{(n+1)t}\,\operatorname{diam}(D,g_D) +\pi\sqrt{2(n+1)}\,t.
\end{equation}
Combining with \eqref{eq:volume-change}, we obtain \eqref{eq:diameter-end}.

Finally, write
\begin{equation*}
    \widehat g_{0,t}=\frac{g_{0,t}}{(n+1)t}=\pi^*g_D+2t\alpha^2,\qquad\widehat d_{0,t}=\frac{d_{0,t}}{\sqrt{(n+1)t}}.
\end{equation*}
It follows from \eqref{eq:distance-comparison} that 
\begin{equation} \label{eq:rescal-distance-comparison1}
0\le\widehat d_{0,t}(p_1,p_2)-d_D(q_1,q_2)\le \pi\sqrt{2t}.
\end{equation}
By \eqref{eq:volume-change}, we have
\begin{equation} \label{eq:rescal-distance-comparison2}
\sqrt{1-Ct}\,\widehat d_{0,t}\le \widehat d_{t}\le \sqrt{1+Ct}\,\widehat d_{0,t}, \qquad \widehat d_{t}:= \frac{d_{g|_{Y_t}}}{\sqrt{(n+1)t}}.
\end{equation}
Consequently, combining \eqref{eq:rescal-distance-comparison1} with \eqref{eq:rescal-distance-comparison2}, we have
\begin{equation*}
    \sup_{p_1,p_2\in Y_t}\left|\widehat d_t(p_1,p_2)-d_D( \pi(p_1),\pi(p_2))\right|\le \pi\sqrt{2t}+Ct\longrightarrow0,
\end{equation*}
which yields the desired convergence.
\end{proof}

\subsection{Pointed Gromov--Hausdorff limits and injectivity radius}

The previous proposition shows that the rescaled sections $Y_t$ converge to $(D,g_D)$. At fixed scale, $Y_x$ on bounded radial intervals about $p_j$ has diameters tending uniformly to zero. Since the radial term is $ds^2$ for $s=\sqrt{\frac{n+1}{2}}\log(xt^{-1}_j)$, the pointed limit at this scale is a line. For a complex hyperbolic cusp in dimension $2$, Datar--Fu--Song obtained this unrescaled line limit \cite[Corollary~1.1]{DFS}. They also asked which products arise as pointed limits under further rescaling \cite[Remark~1.2]{DFS}. We now consider the two scales at which the Ricci-flat base and the circle fibers, respectively, remain visible.

\begin{proposition}
Let $p_j\in E$ satisfy $t_j \coloneqq x(p_j)\to0$. Then the following holds:
\begin{enumerate}
    \item if $\pi(p_j)\to q\in D$, then \begin{equation} \label{eq:GH1}
\left(M,\frac{g}{(n+1)t_j},p_j\right) \longrightarrow (D\times\mathbb R,g_D+ds^2,(q,0))
\end{equation}
in the pointed Gromov--Hausdorff sense.
\item  Moreover, at the scale of the circle fibers,
\begin{equation} \label{eq:GH2}
    \left(M,\frac{g}{2(n+1)t_j^2},p_j\right) \longrightarrow \left(\mathbb R^{2n-1}\times\mathbb S^1, g_{\mathrm{eucl}}+d\theta^2,(0,1)\right),
\end{equation}
in the pointed Cheeger-Gromov sense, where $\theta$ has period $2\pi$.
\end{enumerate}

\end{proposition}
\begin{proof}
Fix $R>1$. By \eqref{eq:distance-estimate}, the distance from $p_j$ to $Y$ tends to infinity in both metrics $g_0$ and $g$. The corresponding $3R$-balls centered at $p_j$ are contained in $E$ for all sufficiently large $j$. 

First, set
\begin{equation*}
    s_j(p)=\frac{1}{\sqrt{2t_j}}\log\frac{x(p)}{t_j},\qquad g_{0,j}=\frac{g_0}{(n+1)t_j},\qquad g_j=\frac{g}{(n+1)t_j}.
\end{equation*}
Substituting $x=t_j e^{\sqrt{2t_j}\,s_j}$ into \eqref{eq:model-Riem-metric} gives
\begin{equation*}
    g_{0,j}=e^{\sqrt{2t_j}\,s_j}\pi^*g_D+ds_j^2+2t_j e^{2\sqrt{2t_j}\,s_j}\alpha^2.
\end{equation*}
Consider the geodesic ball $B_{g_{0,j}}(p_j,R)=B_{g_0}(p_j,\sqrt{(n+1)t_j}R)$. For any fixed $\varepsilon>0$, \eqref{eq:volume-change} implies that
\begin{equation*}
   \begin{split}
      B_{g_{0,j}}(p_j,(1-\varepsilon)R)\subset B_{g_j}(p_j,R)&=B_{g}(p_j,\sqrt{(n+1)t_j}R)\subset B_{g_{0,j}}(p_j,(1+\varepsilon)R),\\
      (1-\varepsilon)g_{0,j}\le g_{j}&\le (1+\varepsilon)g_{0,j}\quad \text{on } B_{g_{0,j}}(p_j,2R),
   \end{split}
\end{equation*}
holds for sufficiently large $j$.

For large $j$, consider the map $f_j: M\mapsto D\times \R$ such that
\begin{equation*}
    f_j(p)=(\pi(p),s_j(p))\in D\times \R,\qquad \forall p\in M\setminus\{p_j\}, \qquad f(p_j)=(q,0).
\end{equation*}
Then the distortion of the map between metric spaces $f_j:(B_{g_j}(p_j,R),d_{g_j})\mapsto (D\times \R,d_{g_D+ds^2})$ can be estimated by:
\begin{equation}\label{eq:distotion estimate}
   \begin{split}
        \operatorname{dis}f_j=&\sup_{p_1,p_2\in B_{g_j}(p_j,R)}\left|d_{g_D+ds^2}(f_j(p_1),f_j(p_2))-d_{g_j}(p_1,p_2)\right|\\
        \le&\sup_{p_1,p_2\in B_{g_j}(p_j,R)}\left|d_{g_D}(\pi(p_1),\pi(p_2))+|s_j(p_1)-s_j(p_2)|-d_{g_{0,j}}(p_1,p_2)\right|\\
        &+d_{g_D}(\pi(p_j),q)+\sup_{p_1,p_2\in B_{g_j}(p_j,R)}\left|d_{g_j}(p_1,p_2)-d_{g_{0,j}}(p_1,p_2)\right|.
   \end{split}
\end{equation}
There is a uniform constant $A>0$ independent of $R$ and $j$ such that one has $\sup_{B_{g_{0,j}}(p_j,2R)}|s_j|\le AR$.
Write
\begin{equation*}
    \widehat g_{0,j}\coloneqq\frac{g_0|_{TY_{t_j}}}{(n+1)t_j}=\pi^*g_D+2t_j\alpha^2.
\end{equation*}
Therefore, on $B_{g_{0,j}}(p_j,2R)$, we have
\begin{equation} \label{eq:rescale-metric-comprison-GH1}
(1-AR\sqrt{t_j})(\widehat g_{0,j}+ds_j^2)\le g_{0,j}\le (1+AR\sqrt{t_j})(\widehat g_{0,j}+ds_j^2).
\end{equation}
By \eqref{eq:distotion estimate} and \eqref{eq:rescale-metric-comprison-GH1}, we have
\begin{equation*}
     \operatorname{dis}f_j\le CR\sqrt{t_j}+C\varepsilon R+d_{g_D}(\pi(p_j),q),
\end{equation*}
holds for some constant $C$ independent of $j$. Moreover, \eqref{eq:rescale-metric-comprison-GH1} implies that
\begin{equation*}
 f_j\left(B_{\widehat g_{0,j}+ds_j^2}\big(p_j,(1-ARt_j^{\frac12})(1-\varepsilon)R\big)\right)\subset f_j(B_{g_{0,j}}(p_j,(1-\varepsilon)R))  \subset f_j(B_{g_j}(p_j,R))
\end{equation*}
Observe that
\begin{equation*}
    B_{g_D+ds^2}\left(q,(1-ARt_j^{\frac12})(1-\varepsilon)R-Ct_j^{\frac{1}{2}}-d_{g_D}(\pi(p_j),q)\right)\subset  f_j\left(B_{\widehat g_{0,j}+ds_j^2}\big(p_j,(1-ARt_j^{\frac12})(1-\varepsilon)R\big)\right),
\end{equation*}
holds for some uniform constant $C>0$. Hence, by \cite[Definition 8.1.1]{2BuragoSergei}, as $j$ tends to infinity, 
\begin{equation*}
    \left(M,g_j,p_j\right)\xrightarrow{\mathrm{pointed~GH}} (D\times\mathbb R,g_D+ds^2,(q,0))
\end{equation*}
on the $R$-ball. Since $R>0$ is arbitrary and $q_j\to q$, this proves \eqref{eq:GH1}.

\vspace{2mm}

Next, set
\begin{equation*}
    \tau_j(p)=\frac{1}{2t_j}\log\frac{x(p)}{t_j},\qquad g_{0,j}=\frac{g_0}{2(n+1)t_j^2},\qquad g_j=\frac{g}{2(n+1)t_j^2}.
\end{equation*}
By \eqref{eq:model-Riem-metric}, we have
\begin{equation*}
    g_{0,j}=d\tau_j^2+\frac{e^{2t_j\tau_j}}{2t_j}\pi^*g_D+e^{4t_j\tau_j}\alpha^2.
\end{equation*}
Moreover, by \eqref{eq:volume-change}, we have, for any fixed $\varepsilon\in (0,1)$ and $N\in\mathbb N$, 
\begin{equation}\label{eq:Ck closeness}
   \begin{split}
       B_{g_{0,j}}(p_j,(1-\varepsilon)R)\subset B_{g_j}(p_j,R)&=B_{g}(p_j,\sqrt{2(n+1)}t_jR)\subset B_{g_{0,j}}(p_j,(1+\varepsilon)R),\\
     \sup_{0\le k\le N} |(\nabla^{g_{0,j}})^k(g_{0,j}-g_j)|_{g_{0,j}}&\le \varepsilon\quad \text{on } B_{g_{0,j}}(p_j,3R)
   \end{split}
\end{equation}
holds for sufficiently large $j$. There exists a uniform constant $A>1$ such that
\begin{equation*}
    B_{g_{0,j}}(p_j,3R)\subset \{|\tau_j|\le AR\}\cap \pi^{-1}\left(B_{g_D}(\pi(p_j),ARt_j^\frac12)\right),
\end{equation*}
holds for large $j$.
Choose a normal coordinate $z$ on $D$ centered at $q_j$ with respect to the injectivity radius of $g_D$ such that $z(q_j)=0\in\mathbb R^{2n-2}$. Let $y=\sqrt{2t_j}^{-1}z$. Trivialize the circle bundle by parallel transport along radial $g_D$-geodesics from $q_j$, and choose the angular origin so that $p_j$ has angle zero. Assume that the trivialization is denoted by $\theta_j$. Consider the map 
\begin{equation*}
    (\sqrt{2t_j}^{-1}z,\tau_j,\theta_j):\{|\tau_j|\le AR\}\cap\pi^{-1}\!\left(B_{g_D}(q_j,AR\sqrt{t_j})\right)\mapsto \R^{2n-2}\times\R\times\mathbb S^1
\end{equation*}
Let $f_j$ denote the inverse of this map from its image to $M$. Then we have $f_j((0,0,(0,1)))=p_j$.
For the fixed region $\{|y|\le \frac12R,\ |\tau|\le \frac12R\}$, its image by $f_j$ is contained in $B_{g_{0,j}}(p_j,3R)$ for large $j$. We compute $f_j^\ast g_{0,j}-(g_{\operatorname{eucl}}+d\tau^2+d\theta^2)$ on $\{|y|\le \frac12R,\ |\tau|\le \frac12R\}$:
\begin{align*}
f_j^\ast g_{0,j}-(g_{\operatorname{eucl}}+d\tau^2+d\theta^2)=  e^{2t_j\tau}\sum_{a,b}(g_D)_{ab}(\sqrt{2t_j}\,y)\,dy^a dy^b-\sum_{a,b}dy^ady^b+e^{4t_j\tau}(f_j^\ast\alpha)^2-d\theta^2
\end{align*}
As $j$ tends to infinity, the above converges to 0 for any $C^k$-norm with all $k \ge 0$ on the fixed region $\{|y|\le \frac12R,\ |\tau|\le \frac12R\}$. Together with \eqref{eq:Ck closeness}, we conclude that 
\begin{equation*}
    (M,g_j,p_j) \xrightarrow{\text{pointed $C^\infty$-Cheeger-Gromov}} (\mathbb R^{2n-1}\times\mathbb S^1, g_{\mathrm{eucl}}+d\theta^2,(0,1)),
\end{equation*}
which completes the proof.
\end{proof}

We next use the circle-scale limit \eqref{eq:GH2} to determine the injectivity radius of the end.

\begin{proposition}
     As $x(p) \to 0$ uniformly, we have
    \begin{equation} \label{eq:inj}
      \operatorname{inj}_g(p)=\pi\sqrt{2(n+1)}\,x(p)(1+o(1)).   
    \end{equation}
\end{proposition}
\begin{proof}
Let $p_j\in E$ satisfy $t_j=x(p_j)\to 0^+$.
    We keep the same notation as in the proof of \eqref{eq:GH2}. Let $N=\mathbb R^{2n-1}\times\mathbb S^1$ endowed with $g'=g_{\mathrm{eucl}}+d\theta^2$, and let $o=(0,1)$. Then $\operatorname{inj}_{g'}(o)=\pi$ on $N$. By \eqref{eq:GH2}, the exponential map $\exp^{f_j^\ast g_j}_{o} \to \exp^{g'}_{o}$ on bounded sets smoothly. 
    
    Take any $a < \pi$, since $\exp^{g'}_{o}$ is a diffeomorphism on the closed ball \{$v\in T_oN:|v|_{g'}\le a$\}, for any $j$ sufficiently large, $\exp^{g_j}_{p_j}$ is injective without conjugate points on $\{v\in T_{p_j}M:|v|_{g_j}\le a\}$. Hence, $\operatorname{inj}_{g_j}(p_j)\ge a$. Let $a \nearrow \pi$, we obtain
    \begin{equation} \label{eq:inj-low}
    \liminf_{j\to\infty}\operatorname{inj}_{g_j}(p_j)\ge\pi.
    \end{equation}
    
    Let $v_\pm=(0,\pm\pi) \in T_oN$ be two vectors. Then $\exp^{g'}_{o}(v_-)=\exp^{g'}_{o}(v_+)=(o,-1)$. Because $\exp^{g'}_{o}$ is a local diffeomorphism near $v_-$ and $v_+$, for sufficiently large $j$, there exist distinct $v_{j,+},v_{j,-}$, such that
    \begin{equation*}
         \exp_{o}^{f_j^\ast g_j}(v_{j,+})=\exp_{o}^{f_j^\ast g_j}(v_{j,-}),\qquad|v_{j,\pm}|_{f_j^\ast g_j}\longrightarrow\pi.
    \end{equation*}
    Therefore,
    \begin{equation*}
        \operatorname{inj}_{g_j}(p_j)\le\max\{|v_{j,+}|_{f_j^\ast g_j},|v_{j,-}|_{f_j^\ast g_j}\}=\pi+o(1).
    \end{equation*}
    Combining with \eqref{eq:inj-low}, we obtain $\operatorname{inj}_{g_j}(p_j)\rightarrow\pi$. Since
 \begin{equation*}
      \operatorname{inj}_{g_j}(p_j)=\frac{\operatorname{inj}_g(p_j)}{\sqrt{2(n+1)}\,t_j},
 \end{equation*}
 by rescaling, we then have
    \begin{equation} \label{eq:inj-j}
            \operatorname{inj}_g(p_j)=\pi\sqrt{2(n+1)}\,t_j(1+o(1)).
    \end{equation}

    Finally, we need to show \eqref{eq:inj-j} is uniform in $x$. Assume by contradiction that there exists $\varepsilon>0$, and $x(p_j)\to0$ such that 
   \begin{equation*}
         \left|\frac{\operatorname{inj}_g(p_j)}{\sqrt{2(n+1)}\,x(p_j)}-\pi\right|\ge\varepsilon\qquad\text{for every }j.
   \end{equation*}
 We can choose a subsequence $\{p_{j_k}\}$ such that $\operatorname{inj}_{g_{j_k}}(p_{j_k})=\pi +o(1)$ by the previous arguments. This gives a contradiction, which proves \eqref{eq:inj}.
\end{proof}

\begin{remark}
On the Ricci-flat $I_b$ ends studied by Hein, the injectivity radius is of order $r^{-1/3}$ at distance $r$ from a fixed point \cite[Theorem~1.5]{Hein12}. On our cusp, \eqref{eq:distance-estimate} and \eqref{eq:inj} give $\operatorname{inj}_g(p)\sim e^{-\sqrt{2/(n+1)}\,r}$, where $r=d_g(p,Y)$.
\end{remark}

\subsection{Curvature estimates}

In this part, we study the curvature behaviour on the cusp end. We first relate the curvature of the end to that of the Ricci-flat base $D$.

\begin{lemma}
    On $E$, we have
    \begin{equation} \label{eq:rm-g}
        |\Rm(g)|_g(p)=\frac{|\Rm(g_D)|_{g_D}(\pi(p))}{(n+1)x(p)}+O(1).
    \end{equation}
\end{lemma}
\begin{proof}
By \eqref{eq:model-curvature} and \eqref{eq:model-Riem-metric}, we have \begin{equation*}
    |\Rm(g_0)|_{g_0}=\frac{|\Rm(g_D)|_{g_D}\circ\pi}{(n+1)x}+O(1).
\end{equation*} It follows from \eqref{eq:sharp-main} that \begin{equation*}
    \bigl||\Rm(g)|_g-|\Rm(g_0)|_{g_0}\bigr|\le C,
\end{equation*} which completes the proof.
\end{proof}

Combining \eqref{eq:rm-g} with the volume density gives the following characterization of bounded curvature and finite critical curvature energy.

\begin{proposition}
The following conditions are equivalent:
    \begin{equation} \label{eq:iff-curvature}
     g_D\text{ is flat}\quad\Longleftrightarrow\quad\sup_E|\Rm(g)|_g<\infty\quad\Longleftrightarrow\quad \int_E|\Rm(g)|_g^n\,dV_g<\infty.
    \end{equation}    
    In particular, if $g_D$ is non-flat, then, for $1\le q<\infty$,
\begin{equation} \label{eq:rm-q}
    \Rm(g)\in L^q(E,g)\quad\Longleftrightarrow\quad q<n.
\end{equation}
\end{proposition}
\begin{proof}
    The first equivalence in \eqref{eq:iff-curvature} follows directly from \eqref{eq:rm-g}. For the second equivalence, by \eqref{eq:model-Riem-vol}, \eqref{eq:volume-change} and \eqref{eq:rm-g}, we have
\begin{equation}\label{eq:critical-energy-growth}
\begin{aligned}
&\int_{\{t<x<x_0\}}|\Rm(g)|_g^n\,dV_g\\
=&\int_{\{t<x<x_0\}}\left(\frac{|\Rm(g_D)|_{g_D}^n\circ\pi}{(n+1)^n x^n}+O(x^{1-n})\right)(n+1)^n x^{n-1}(1+O(x))\,\alpha\,dx\,dV_{g_D}\\
=&\int_{\{t<x<x_0\}}\left(\frac{|\Rm(g_D)|_{g_D}^n\circ\pi}{x}+O(1)\right)\,\alpha\,dx\,dV_{g_D}\\
=&2\pi\left(\int_D|\Rm(g_D)|_{g_D}^n\,dV_{g_D}\right)\log\frac{x_0}{t}+O(1).
\end{aligned}
\end{equation}
Letting $t\to0$, we obtain
\begin{equation*}
    \int_E|\Rm(g)|_g^n\,dV_g<\infty\quad\Longleftrightarrow\quad g_D\text{ is flat}.
\end{equation*}

Finally, assume that $g_D$ is non-flat. By \eqref{eq:rm-g} and compactness of $D$, we have $|\Rm(g)|_g\le Cx^{-1}$. Thus, for $1\le q<n$, \eqref{eq:model-Riem-vol} and \eqref{eq:volume-change} give
\begin{equation*}
    \int_E|\Rm(g)|_g^q\,dV_g \le C_q\int_0^{x_0}x^{n-1-q}\,dx =\frac{C_q x_0^{n-q}}{n-q}<\infty.
\end{equation*}
On the other hand, \eqref{eq:iff-curvature} implies $\Rm(g)\notin L^n(E,g)$. Since $E$ has finite volume, H\"older's inequality gives, for $q>n$,
\begin{equation*}
    \int_E|\Rm(g)|_g^n\,dV_g\le\left(\int_E|\Rm(g)|_g^q\,dV_g\right)^{n/q} \operatorname{Vol}_g(E)^{1-n/q}.
\end{equation*}
Hence $\Rm(g)\notin L^q(E,g)$ for every $q\ge n$, which proves \eqref{eq:rm-q}.
\end{proof}

Combining all the above, we proved Theorem~\ref{thm:cusp-end-geometry}.

\vspace{2mm}

We conclude with some examples. Let $D$ be a smooth connected projective manifold with $c_1(K_D)=0$ in $H^2(D,\R)$, and let $L$ be a negative holomorphic line bundle on $D$. By \cite{Yau78Calabi}, we can choose a Ricci-flat metric $\omega_D$ in $2\pi c_1(L^{-1})$ and equip $L$ with a Hermitian metric whose dual has curvature form $\omega_D$. On the punctured disk bundle $E=\{0<x\leq x_0\}\subset L$, each smooth outer boundary value gives a unique solution whose metric is complete at the zero section thanks to Theorem~\ref{thm:existence}. The following Table~\ref{tab:cusp-curvature} presents the curvature bounds and the finite exponents $q\geq1$ for which $\Rm(g)\in L^q(E,g)$, as determined by \eqref{eq:iff-curvature} and \eqref{eq:rm-q}.

\begin{table}[htbp]
\centering
\caption{Curvature of cusp ends over typical Ricci-flat manifolds}
\label{tab:cusp-curvature}
\small
\renewcommand{\arraystretch}{1.15}
\begin{tabular}{@{}lccc@{}}
\hline
Base $D$ & $\dim_{\C}E$ & $\lvert\Rm(g)\rvert_g$ & $\Rm(g)\in L^q(E,g)$ \\
\hline
Elliptic curve & $2$ & bounded & $1\leq q<\infty$ \\
Abelian surface & $3$ & bounded & $1\leq q<\infty$ \\
Projective K3 surface & $3$ & unbounded & $1\leq q<3$ \\
Enriques surface & $3$ & unbounded & $1\leq q<3$ \\
Smooth quintic threefold & $4$ & unbounded & $1\leq q<4$ \\
Projective K3 surface $\times$ elliptic curve & $4$ & unbounded & $1\leq q<4$ \\
\hline
\end{tabular}
\end{table}

\section{Complete K\"ahler–Einstein metrics and compactifications}\label{sec:compactification}

In this section, we first prove Theorem~\ref{thm:iff} which characterizes the existence of complete K\"ahler--Einstein metrics of negative scalar curvature on the complements of smooth divisors admitting Ricci-flat metrics. We then consider the converse problem on compactification of a complete K\"ahler--Einstein metric whose ends are biholomorphic to the punctured disk bundle as in Section~\ref{sec:geometry}.

\subsection{An existence criterion} 

Let $\overline M$ be a compact complex manifold of $\dim_\mathbb{C} \overline M=n\ge2$, and let $D=D_1\sqcup\cdots\sqcup D_m$ be a nonempty smooth reduced divisor with connected components $D_j$. Define
\begin{equation*}
    M:=\overline M\setminus D,\qquad \Kpair:=K_{\overline M}+D,\qquad L_j:=N_{D_j/\overline M}.
\end{equation*}

Recall that a holomorphic tubular neighborhood of $D_j$ in $\overline{M}$ is a neighborhood of $D_j$ in $\overline M$ biholomorphic to a neighborhood of the zero section in $L_j$ by a map restricting to the identity on $D_j$. 

\begin{remark} \label{rk:holo-nbd}
    A smooth divisor $D$ admits a holomorphic tubular neighborhood if and only if there exists a holomorphic $S^1$-action on a neighborhood of $D$ which fixes $D$ and induces the standard fibrewise rotation on $N_{D/\overline M}$. One direction is immediate, while the other direction follows from the argument as in \cite[Lemma~5.3]{RossSinger2017}
\end{remark}

\begin{remark} \label{rk:flat-her}
If $D_j$ admits a holomorphic tubular neighborhood, then for each $j$, we can identify a neighbourhood of $D_j$ with a disk bundle in $\pi:L_j \to D_j$. Shrinking $U$ if necessary, we may assume that $U \cap D=D_j$. If follows from
$$
0\longrightarrow \pi^* L_j \longrightarrow TU \longrightarrow \pi^* TD_j \longrightarrow 0
$$
that $K_U\simeq \pi^*(K_{D_j} \otimes L_j^{-1})$. Consequently, we have
$$
\Kpair|_U \simeq K_U \otimes \mathcal O_U(D_j) \simeq K_U \otimes \pi^*L_j \simeq \pi^*K_{D_j}. 
$$
In particular, if $D_j$ is K\"ahler with $c_1(D_j)=0$, then $\Kpair|_U$ admits a flat Hermitian metric.
\end{remark}

Throughout this section, we assume that each $D_j$ is K\"ahler and $c_1(D_j)=0$ in $H^2(D_j,\mathbb R)$. By the adjunction formula, we have $\Kpair|_{D_j}=K_{D_j}$ since each $D_j$ is disjoint. Therefore, we have
\begin{equation} \label{eq:tangent-positive}
    \left.\bigl(c_1(\Kpair)-\varepsilon c_1(\mathcal O_{\overline M}(D))\bigr)\right|_{D_j}=c_1(K_{D_j})-\varepsilon c_1(L_j)=-\varepsilon c_1(L_j).
\end{equation}
We first show that $L_j$ is a negative line bundle for each $j$.

\begin{lemma} \label{lem:L-negative}
Suppose each $D_j$ has a holomorphic tubular neighbourhood in $\overline{M}$. If $M$ admits a K\"ahler metric $\omega$ so that $\Ric(\omega)=-\omega$, then each $L_j$ is negative.
\end{lemma}
\begin{proof}
  Let $h_{\omega}$ be a Hermitian metric on $\Kpair|_M \simeq K_M$ induced by $\omega^n$ whose curvature is $\omega$. Fix $j$ and identify a neighbourhood of $D_j$ with a disk bundle in $\pi:L_j \to D_j$. By Remark~\ref{rk:flat-her}, $\Kpair|_U$ admits a flat Hermitian metric denoted by $h_0$. Let $h$ be an arbitrary Hermitian metric on $L_j$. Then $h_0 \otimes \pi^* h^{-1}$ is a Hermitian metric on $K_U$ and induces a volume form $dV$ on $U$. Write $h_{\omega}=e^{-F}h_0$ for some smooth function $F$ on $U\setminus D_j$. Since on $U\setminus D_j$, $K_U \simeq \Kpair|_{U\setminus D_j}$, we have
  $$
  \frac{dV}{ \omega^n/n!} =e^{-F}h .
  $$
  Applying the Schwarz--Yau lemma \cite{Yau1978schwartz} to $\iota:(\Delta^{n-1}\times \Delta^*,\omega_{\mathrm{hyp}}) \rightarrow (M,\omega)$ where $\Delta^{n-1}$ is the polydisk of complex dimension $n-1$, $\Delta^{*}$ is the punctured unit disk and $\omega_{\mathrm{hyp}}$ is the complete product Poincar\'e metric, gives
 $$
\omega^n \le \frac{C dV}{h(-\log h)^2}.
$$
Consequently, as $h \to 0$, we have
\begin{equation}
F=\log \frac{h \omega^n}{n!dV} \le -2 \log(-\log h) + C \longrightarrow -\infty.
\end{equation}
Since
  $$
  \ddbar F = -\Ric(\omega) -0=\omega>0,
  $$
  for sufficiently negative regular value $a <0$, $\{F < a\} \cup D_j$ is a strongly pseudoconvex neighbourhood of $D_j$ whose defining function is exactly $F-a$. By \cite[Satz~9]{Grauert1962ICM}, $L_j^{-1}$ is ample.
\end{proof}

By \eqref{eq:tangent-positive} and Lemma~\ref{lem:L-negative}, $\Kpair - \eps D$ is positive in the tangential direction. We now show that this positivity extends to $\overline{M}$ for sufficiently small $\eps >0$.

\begin{proposition} \label{prop:positivity}
  There are $\eps \in \mathbb Q_{>0}$, such that $\Kpair - \eps D$ is ample. In particular, $\overline{M}$ is projective.
\end{proposition}
\begin{proof}
  Since $\mathcal{O}_{\overline{M}}(-D)|_{D_j}\simeq L_j^{-1}$ is positive by Lemma~\ref{lem:L-negative}, it follows from \cite[Proposition~3.3(i)]{DP2004} that there exists a smooth representative $\gamma \in 2\pi c_1(\mathcal{O}_{\overline{M}}(-D))$ such that $\gamma$ is positive in a neighbourhood $V$ of $D_j$ in $\overline{M}$.

  We keep the notations as in the proof of Lemma~\ref{lem:L-negative}. For each $j$, after shrinking $U$, we assume that $\overline U \Subset V$. Choose $a < \min_{\partial U} F$. Let $\chi : \mathbb R \to \mathbb R$ be a smooth, convex and non-decreasing function such that $\chi$ is constant on $(-\infty, a-1]$ and $\chi(t)=t$ for $t \ge a$. On $U \setminus D_j$, replace $h_\omega$ by $h^\chi_\omega:=e^{-\chi(F)} h_0$. Clearly, $h^\chi_\omega$ extends smoothly across $D_j$ as a Hermitian metric on $\Kpair$ and agrees with $h_\omega$ near $\partial U$. Moreover, the curvature form $\Theta$ of $h^\chi_\omega$ is
  $$
  \Theta= -\ddbar \log (e^{-\chi(F)} h_0) = \ddbar \chi(F)=\chi'(F)\, \omega + \chi''\, \sqrt{-1} \partial F \wedge \bar \partial F \ge 0.
  $$
  Hence, $h^\chi_\omega$ is a smooth Hermitian metric on $\overline M$ with semi-positive curvature form $\Theta$ equal to $\omega$ on $\overline M \setminus V$.

  It follows that $\Theta + \eps \gamma >0$ on $V$ for every small $\eps >0$. Since $\gamma$ is smooth and $\overline M \setminus V$ is compact, there is $C>0$ such that $\gamma > -C \omega$ on $\overline M \setminus V$. Therefore
  $$
  \Theta + \eps \gamma \ge( 1-\eps C) \omega >0 , 
  $$
  for $\eps$ small enough. Taking $\eps \in \mathbb Q$, we complete the proof.
\end{proof}

The preceding proposition proves the ``only if'' direction of Theorem~\ref{thm:iff}. For the ``if'' direction, we first establish the following simple algebraic property for $\Kpair$.

\begin{lemma} \label{lem:log-canonical-semiampleness}
   Suppose that $\Kpair -\eps D$ is ample for some $\eps \in \mathbb Q_{>0}$. Then $\Kpair$ is semi-ample and big.
\end{lemma}
\begin{proof}
We first see that $\Kpair$ is nef. Let $C$ be any irreducible curve. If $C \subset D$, then we have
\begin{equation*}
    \Kpair\cdot C=K_{D_j}\cdot C=0.
\end{equation*}
If $C\not\subset D$, then 
\begin{equation*}
    \Kpair \cdot C = (\Kpair-\varepsilon D)\cdot C + \varepsilon D \cdot C > 0.
\end{equation*}
Hence, $\Kpair$ is nef. Moreover, since $\Kpair =  (\Kpair-\varepsilon D) + \varepsilon D$ is the sum of an ample $\mathbb Q$-divisor and an effective $\mathbb Q$-divisor, by Kodaira's Lemma, $\Kpair$ is big.

By \cite[Theorem~$3'$]{Bogomolov75}, each $K_{D_j}$ is a torsion in $\operatorname{Pic}(D_j)$. Since the components $D_j$ are disjoint and each $\Kpair|_{D_j}\simeq K_{D_j}$ is a torsion, $\Kpair|_D$ is semi-ample. Hence, $\Kpair$ is semi-ample thanks to \cite[Lemma~4.3]{FujinoLiu}.
\end{proof}
\begin{remark} \label{rk:ample-prime}
    In particular, for every $ 0<\varepsilon'\le\varepsilon$,
 \begin{equation*}
     \Kpair-\varepsilon'D=\left(1-\frac{\varepsilon'}{\varepsilon}\right)\Kpair+\frac{\varepsilon'}{\varepsilon}(\Kpair-\varepsilon D)
 \end{equation*}
    is ample, since the right-hand side is the sum of a nef and an ample divisor.
\end{remark}

We now ready to prove Theorem~\ref{thm:iff}

\begin{proof}[Proof of Theorem~\ref{thm:iff}]
  We only prove the ``if'' direction. Suppose that $\Kpair-\varepsilon D$ is ample for some $\varepsilon\in\mathbb Q_{>0}$. By \eqref{eq:tangent-positive}, $L_j^{-1}$ is ample for each $j$.
  
  By Lemma~\ref{lem:log-canonical-semiampleness}, $2\pi c_1(\Kpair)$ has a smooth semi-positive representative $\theta$ and $\Kpair^n>0$. Since $\Kpair-\varepsilon D$ is ample, $M$ lies in the ample locus of $\Kpair$. By \cite[Theorem~C]{BG2014}, there exists a quasi-plurisubharmonic function $\varphi$ normalized with $\sup_M \varphi =0$ such that $\omega = \theta + \ddbar \varphi$ is a smooth K\"ahler metric on $M$, with
  \begin{equation*}
      \Ric(\omega)=-\omega, \qquad \int_M \omega^n = \left(2\pi \Kpair\right)^n.
  \end{equation*}
  
  Fix $j$ and identify a neighborhood of $D_j$ in $\overline M$ with a neighborhood of the zero section in $L_j$. Let $\omega_{D_j}$ be the Ricci-flat K\"ahler metric in $2\pi c_1(L_j^{-1})$ given by the celebrated Yau's theorem \cite{Yau78Calabi}. Choose a Hermitian metric $h$ on $\pi:L_j\to D_j$ whose dual has curvature $\omega_{D_j}$. As in Subsection~\ref{subsec:models}, set
  \begin{equation*}
      x=(-\log h)^{-1},\qquad \omega_0=(n+1)\ddbar\log x.
  \end{equation*}
  By Remark~\ref{rk:ample-prime} and \cite[Theorem~4.6 and Remark~4.10]{BG2014}, for every sufficiently small $\varepsilon'>0$, we have, uniformly near $D_j$,
  \begin{equation}\label{eq:varphi is o(sigma)}
      -\varepsilon' x^{-1}+2\log x-C_{\varepsilon'}\leq\varphi\leq0.
  \end{equation}
  For each $i$, let $s_i$ be the canonical section of $\mathcal O_{\overline M}(D_i)$, equipped with a smooth Hermitian metric, with zero divisor $D_i$. Then $\varphi$ solves the Monge--Amp\`ere equation as in \cite[Theorem~4.6]{BG2014}:
  \begin{equation}\label{eq:BG-MA}
      \omega^n = \frac{e^{\varphi}dV}{\prod_i |s_i|^2}
  \end{equation}
  for a smooth positive volume form $dV$ on $\overline M$.
  
  On the other hand, near $D_j$, by \eqref{eq:geom-model-vol}, we have
  \begin{equation*}
      \omega_0^n=n(n+1)^n x^{n+1}\pi^*(\omega_{D_j}^{\,n-1})\wedge\frac{\sqrt{-1}\,d\xi\wedge d\bar\xi}{|\xi|^2}.
  \end{equation*}
  Since $x^{-1}=-\log|s_j|^2+O(1)$, it follows that
  \begin{equation}\label{eq:bound of w_0/dv}
      \log\frac{\omega_0^n}{dV}=x^{-1}+(n+1)\log x+O(1).
  \end{equation}
  Then \eqref{eq:BG-MA} and \eqref{eq:bound of w_0/dv} give us that
  \begin{equation}
      u_j=\log\frac{\omega^n}{\omega_0^n}=\varphi-(n+1)\log x+O(1).
  \end{equation}
  Together with \eqref{eq:varphi is o(sigma)}, we conclude that $u_j=o(x^{-1})$ when approaching $D_j$. By Proposition~\ref{prop:complete-trace}, $\omega$ is complete at $D_j$, hence extending completely to $M$. Then all the geometric consequences follow, as in Theorems~\ref{thm:asymptotics} and~\ref{thm:cusp-end-geometry}.
  \end{proof}

\subsection{Compactifications of complete K\"ahler--Einstein manifolds} \label{subsec:compactification}

Let $(M,\omega)$ be a complete K\"ahler--Einstein manifold of complex dimension $n \ge 2$ with $\Ric(\omega)=-\omega$. Suppose that $M$ has finitely many ends $E_j$, each biholomorphic to a punctured disk bundle in a holomorphic line bundle $\pi:L_j \to D_j$ based on a Ricci-flat compact K\"ahler manifold $D_j$. At each end $E_j$, we adopt the notation as in Section~\ref{sec:geometry} with $\omega_{D_j}$ a Ricci-flat metric representing $2\pi c_1(L_j^{-1})$.

Patching the zero section of $L_j$ to each end $E_j$ via the given biholomorphism, we obtain a compact K\"ahler manifold $\overline M$ with smooth reduced divisor 
$$
D=\bigsqcup_j D_j,\qquad M=\overline M\setminus D.
$$
By construction, each $D_j$ admits a holomorphic tubular neighbourhood in $\overline M$ and $N_{D_j/\overline M} \simeq L_j$. For a proper morphism $\mu:X \to Y$ of projective varieties, recall that a Cartier divisor $D$ on $X$ is $\mu$-\emph{ample} if there exists a $\mathbb Q$-ample divisor $A$ on $Y$, such that $\mu^*A + \eps D$ is ample for all $\eps\in \mathbb Q_{>0}$ sufficiently small.

\begin{proposition} \label{prop:canonical-modification}
There is a birational morphism $\mu: \overline{ M} \rightarrow X$ with connected fibres onto a normal projective variety $X$ with isolated log canonical singularities such that $\mu$ restricts to an isomorphism $M \simeq X_{\mathrm{reg}}$ and $\operatorname{Exc}(\mu)=D$. Moreover, $K_X$ is ample and $\mathbb Q$-Cartier so that 
  \begin{equation} \label{eq:contraction}
  \Kpair = \mu^* K_X,\qquad -D \text{ is } \mu\text{-ample}.
  \end{equation}
\end{proposition}
\begin{proof}
The existence of the complete K\"ahler--Einstein metric on $M$ guarantees the validity of Proposition~\ref{prop:positivity}. Hence by Lemma~\ref{lem:log-canonical-semiampleness}, $\Kpair$ is semi-ample and big. By \cite[Theorem~2.1.27 and Example~2.1.15]{Lazarsfeld1}, there exists a birational morphism
$$
\mu: \overline{ M} \longrightarrow X
$$
with connected fibres onto a normal projective variety such that $\mu_*\mathcal O_{\overline{M}}=\mathcal O_X$. Moreover, there exists ample Cartier divisor $A$ on $X$ and integer $m$ such that
$$
m \Kpair \sim \mu^* A.
$$
Hence, for any irreducible curve $C\subset\overline M$, we have
$$
m\Kpair\cdot C=A\cdot\mu_*C.
$$
Since $A$ is ample, $C$ is contracted by $\mu$ if and only if  $\Kpair\cdot C=0$. As in the proof of Lemma~\ref{lem:log-canonical-semiampleness}, this is also equivalent to $C\subset D$. Since $D_j$ is projective, any two points in $D_j$ are joined by an algebraic curve. Because each fibre of $\mu$ is connected and $D_j$ are disjoint, $\mu(D_j)$ are isolated points for each $j$. By Zariski's main Theorem, $ \operatorname{Exc}(\mu)=D$ and $M \simeq X\setminus\mu(D)$.

Replacing $A$ by a linearly equivalent divisor, we may assume that $m\Kpair = \mu^*A$. Pushing forward $\Kpair$ by $\mu$, we obtain
$$
A=m\mu_* \Kpair = m K_X.
$$
Therefore, $K_X$ is ample and $\mathbb Q$-Cartier. Moreover, $\Kpair=\mu^*K_X$. By Proposition~\ref{prop:positivity}, $-D$ is $\mu$-ample, proving \eqref{eq:contraction}.

It remains to prove $X_{\mathrm{sing}}= \mu(D)$ and $X_{\mathrm{sing}}$ is log canonical. Since $D$ is reduced and smooth, the pair $(\overline M,D)$ is log canonical. By \cite[Lemma~3.10 and Corollary~3.12]{Kollar1997}, $X$ is log canonical, and each $D_j$ has discrepancy $-1$. Hence $\mu(D) \subset X_{\mathrm{sing}}$. On the other hand, as we show $ X \setminus \mu(D) \simeq M$ is smooth, we obtain $X_{\mathrm{sing}} \subset \mu(D)$. Therefore, $X_{\mathrm{sing}} = \mu(D)$ is log canonical, completing the proof.
\end{proof}

Conversely, for a resolution of normal compact $\mathbb Q$-Gorenstein K\"ahler variety with isolated log canonical singularities satisfying \eqref{eq:contraction}, we can apply Theorem~\ref{thm:iff} to obtain the canonical complete K\"ahler--Einstein metric on $X_{\mathrm{reg}}$.

\begin{corollary} \label{cor:canonical-cusp}
    Let $X$ be a normal projective variety of dimension $n\geq2$ with ample $\mathbb Q$-Cartier canonical divisor and isolated singularities. Let $\mu:\overline{M} \to X$ be a projective resolution satisfying \eqref{eq:contraction} such that $\operatorname{Exc}(\mu)=D=\sqcup_j D_j$ with each $D_j$ admitting a holomorphic tubular neighbourhood. Then the canonical K\"ahler--Einstein metric on $X_{\mathrm{reg}}\simeq \overline{M}\setminus D$ is complete and satisfies the conclusions of Theorems B and C near each singularity.
\end{corollary}
\begin{proof}
By \eqref{eq:contraction}, each $D_j$ has discrepancy $-1$. Then $X$ has log canonical singularities. Hence $X_{\mathrm{reg}}\simeq \overline{M}\setminus D$ is smooth.

Choose an integer $r>0$ with $rK_X$ Cartier and ample. Since $\mu(D_j)$ is a point, \begin{equation*}
    (r\Kpair)|_{D_j}\simeq\mu^*(rK_X)|_{D_j}\simeq (\mu|_{D_j})^*(rK_X)\simeq \mathcal O_{D_j}.
\end{equation*}By the adjunction formula, we have \begin{equation*}
    rK_{D_j}\simeq (r\Kpair)|_{D_j} \simeq \mathcal O_{D_j}.
\end{equation*} 
Since $-D$ is $\mu$-ample, for sufficiently large $k$, $k\mu^*(rK_X)-D$ is ample. Dividing both sides with $kr$ gives the ampleness of $\Kpair-\eps D$ where $\varepsilon=(kr)^{-1}$ because $\Kpair=\mu^*K_X$. 

By Theorem~\ref{thm:iff}, we obtain a complete K\"ahler--Einstein $\omega$ on $\overline{M}\setminus D$ with $\Ric(\omega)=-\omega$ and \begin{equation*}
    \int_{X_{\mathrm{reg}}}\omega^n=(2\pi)^n \Kpair^n=(2\pi)^n K_X^n.
\end{equation*} 
By \cite[Theorem~A and Proposition~2.3]{BG2014}, $\omega$ is the canonical K\"ahler--Einstein metric on $X_{\mathrm{reg}}\simeq \overline{M}\setminus D$, completing the proof.
\end{proof}

\begin{remark}
  By the uniqueness in Theorem~\ref{thm:iff}, the complete K\"ahler--Einstein metric $\omega$ on $M$ coincides with the canonical K\"ahler--Einstein metric on $X_{\mathrm{reg}}$. The completeness assertion can also be followed from the recent work of Fu-Song \cite{FuSong2026}, since every singular point of $X$ is non-klt.
\end{remark}

By \cite[Proposition~5.1]{AndreottiSiu1970}, $X$ is the unique normal compactification of $M$ by adding finite points, up to an isomorphism which is the identity on $M$. Moreover, by Proposition~\ref{prop:canonical-modification}, $\mu:\overline M \to X$ is the canonical modification of $X$. Therefore, every smooth compactification $(\overline M,D)$ of $M$ satisfying the hypotheses of Theorem~\ref{thm:iff} is unique up to an isomorphism which is the identity on $M$ thanks to \cite[Theorem~1.31]{Kollar2013}. Consequently, both compactifications are uniquely determined by the complex structure of $M$, and the complete canonical K\"ahler--Einstein metric $\omega$ extends as a closed positive current representing $2\pi c_1(K_{\overline M}+D)$ on $\overline M$ and $2\pi c_1(K_X)$ on $X$.

\vspace{2mm}

Finally, we relate the two canonical compactifications of $M$ to the geometry of its ends. Fix an end $E_j$ correspending to $D_j$ and write $\mu(D_j)=p_j$. Recall that, from Proposition~\ref{prop:diameter}, the level set $Y_t$ collapses to a point in the original scale and converges to the compact Ricci-flat manifold $(D_j,g_{D_j})$ after rescaling by $((n+1)t)^{-1}$. The two different limits are realized by the respective boundaries of $M$ in $X$ and $\overline{M}$ with a log canonical morphism $\mu: \overline M \to X$ contracting $D_j$ to $p_j$.

$$
\begin{array}{ccccc}
\displaystyle
\left(Y_t,\frac{g_t}{(n+1)t}\right)&\xrightarrow{\ \mathrm{GH}\ }&(D_j,g_{D_j})&\lhook\joinrel\longrightarrow&\overline M\\[12pt]
\big\downarrow{\scriptstyle\mathrm{id}}&&\big\downarrow{\scriptstyle\mu|_{D_j}}&&\big\downarrow{\scriptstyle\mu}
\\[10pt]
(Y_t,g_t)&\xrightarrow{\ \mathrm{GH}\ }&\{\mu(D_j)\}&\lhook\joinrel\longrightarrow&
X
\end{array}
$$

\begin{appendix}
\section{Boundary estimates for the second derivatives}
In this section, we prove the key lemma to the \emph{a priori} estimates for the second derivatives (the \emph{real} Hessian) on the boundary, which is attributed to Guan--Li \cite{GuanLi}. 
\begin{proposition}[\cite{GuanLi}]\label{Prop:app;guanLi}
Let $(X,\omega)$ be a K\"ahler manifold of complex dimension $n\geq2$, and let $\Omega\Subset X$ be a domain with smooth boundary. Let $\Sigma$ be a connected component of $\partial\Omega$. Let $\mathcal{V}$ be an open neighborhood such that $\mathcal{V}\cap\partial\Omega\neq \emptyset$ and $\overline{\mathcal V}\cap\partial\Omega=\overline{\mathcal V}\cap\Sigma$, and define $\mathcal U:=\mathcal V\cap\Omega$. Let $f\in C^\infty(\Sigma)$ and let $F\in C^\infty(\overline\Omega\times\mathbb R)$ be positive. Suppose that a smooth real-valued function $\phi\in C^\infty(\overline\Omega)$ satisfies
\begin{equation*}
    \omega_\phi:=\omega+\ddbar \phi>0,\qquad\omega_\phi^n=F(z,\phi)\omega^n\quad\text{on }\mathcal U,\qquad\phi=f\quad\text{on }\Sigma.
\end{equation*}
Assume that there are constants $K,B\geq1$ and $\kappa,m>0$ such that the following conditions hold.
\begin{enumerate}
\item The solution satisfies
\begin{equation}\label{eq:app;C1 bound}
    \|\phi\|_{C^1(\overline{\mathcal U})}\leq K.
\end{equation}

\item There is a real-valued function $\underline \phi\in C^4(\overline{\mathcal U})$ satisfying
\begin{equation}\label{eq:app;lower sol1}
    \underline \phi\leq \phi\quad\text{on }\overline{\mathcal U},\qquad\underline \phi=f\quad\text{on }\overline{\mathcal V}\cap\Sigma,
\end{equation}
and
\begin{equation}\label{eq:app;upper sol2}
    \omega+\ddbar\underline \phi\geq\kappa\omega\quad\text{on }\overline{\mathcal U},\qquad\|\underline \phi\|_{C^4(\overline{\mathcal U})}\leq B.
\end{equation}
\item The prescribed function $F$ satisfies
\begin{equation}\label{eq: app;bound of F}
    F(z,t)\geq m\quad\text{on }\overline{\mathcal U}\times[-K,K],\qquad\|F\|_{C^1(\overline{\mathcal U}\times[-K,K])}\leq B.
\end{equation}
\end{enumerate}
For any $q\in \overline{\mathcal{V}}\cap\Sigma$, let $\nu_q\in T_qX$ be the interior unit normal, define
\begin{equation*}
    \begin{split}
        &\mathcal{A}(q):=\max_{\substack{v\in T_q\Sigma,\\|v|_g=1}}\left\{|\left((\nabla^g)^2 \phi\right)(v,v)|+|\left((\nabla^g)^2 \phi\right)\phi(\nu,v)|\right\},\\
        &\mathcal{B}(q):=\min_{\substack{v\in T_q\Sigma,\\|v|_g=1,\\v\perp_g J\nu_q}}g_\phi(v,v).
    \end{split}
\end{equation*}
Then for all $p\in \mathcal{V}\cap\Sigma$ and $\delta>0$ such that $B_{g}(p,\delta)\cap\Omega\subset \mathcal{U}$, we have
\begin{equation*}
  \mathcal{A}(p)\leq C.
\end{equation*}
If in addition, we suppose that $\mathcal{B}(p)=\min_{q\in \overline{\mathcal{V}}\cap\Sigma}\mathcal{B}(q)$, then we further have
\begin{equation*}
    \mathcal{B}(p)\ge c_0.
\end{equation*}
Here, constants $C,c_0$ depend on $n$, $\delta^{-1}$, $K$, $B$, $\kappa^{-1}$, $m^{-1}$, and the collar width and $C^4$-geometry of $(\overline{\mathcal U},g)$ near $\Sigma$, measured in local holomorphic charts or covering charts.
\end{proposition}
\subsection{Upper bound of $\mathcal{A}$}
Let $\sigma$ be the distance function to $\Sigma$. Note that $|\nabla^g\sigma|_g=1$ on $\Sigma$, there exists a $\delta_0>0$ such that $\sigma$ is smooth and $\nabla\sigma\neq 0$ in 
\begin{equation*}
    \Sigma_{\delta_0}:=\{z\in X:\,\sigma(z)<\delta_0\},
\end{equation*}
which we call the $\delta_0$-neighborhood of $\Sigma$. We can then write 
\begin{equation}\label{eq:app;1-order expansion of phi}
    \phi-\underline\phi=h\sigma, \qquad\text{on}\ \overline {\mathcal{U}}\cap\Sigma_{\delta_0},
\end{equation}
where $h$ is a smooth function satisfying $h\ge0$ on $\overline{\mathcal{U}}$.

Consider a boundary point $p\in \mathcal{V}\cap\Sigma$. We choose a local holomorphic coordinates $z=(z_1,...,z_n), z_j=x_j+\sqrt{-1}y_j$, around $p$ in a neighborhood which we assume to be contained in $\Sigma_{\delta_0}$ such that $\frac{\partial}{\partial x_n}$ is the interior normal direction to $\Sigma$ at $p$ where we also assume $g_{i\bar j}=\delta_{ij}$. For convenience we set
\begin{equation*}
    t_{2k-1}=y_k,\quad t_{2k}=x_k,\qquad 1\le k\le n.
\end{equation*}

At point $p$, we have $\sigma(p)=0,\sigma_{x_n}(p)=1$. We conclude that
\begin{equation*}
    (\phi-\underline \phi)_{x_n}(p)=h_{x_n}(p)\sigma(p)+h(p)\sigma_{x_n}(p)=h(p),
\end{equation*}
and for $j,k<n$
\begin{equation}\label{eq:app second derivative}
  \begin{split}
       (\phi-\underline \phi)_{j\bar k}(p)=&(h_{j\bar k}\sigma+h\sigma_{j\bar k}+h_j\sigma_{\bar k}+h_{\bar k}\sigma_j)(p)\\
       =&h(p)\sigma_{j\bar k}(p)=(\phi-\underline \phi)_{x_n}(p)\sigma_{j\bar k}(p).
  \end{split}
\end{equation}
Similarly, for $\alpha,\beta<2n$,
\begin{equation*}
  \begin{split}
       (\phi-\underline \phi)_{t_\alpha t_\beta}(p)=& (\phi-\underline \phi)_{x_n}\sigma_{t_\alpha t_\beta}(p).
  \end{split}
\end{equation*}
Then by \eqref{eq:app;C1 bound}, we have
\begin{equation}
     |(\phi)_{t_\alpha t_\beta}(p)|\le (K+B)|\sigma_{t_\alpha t_\beta}(p)|+B\le C.
\end{equation}
Here $C$ depends on $K$, $B$ and the principle curvatures of $\overline{\mathcal{U}}\cap\Sigma$.

To estimate $u_{t_\alpha x_n}(p)$ for $\alpha\le 2n$, we employ a barrier function of the form
\begin{equation}\label{eq:app;barrier fct}
    \psi=  (\phi-\underline \phi)+t\sigma-N\sigma^2,
\end{equation}
where $t,N$ are positive constants to be determined. Recall that on $\overline{\mathcal{U}}$, \eqref{eq:app;upper sol2} gives 
\begin{equation}\label{eq:app;local comparision of metric}
    g_{j\bar k}+(\underline \phi)_{j\bar k}\ge \kappa g_{j\bar k}.
\end{equation}
\begin{lemma}\label{lem:app;1}
    For $N$ sufficiently large and $t,\delta$ sufficiently small,
    \begin{equation*}
        \begin{split}
            g_\phi^{i\bar j}\psi_{i\bar j}&\le-\frac{\kappa}{4}(1+g_\phi^{i\bar j}g_{i\bar j}),\quad \text{in }\,B_\delta\cap\Omega ,\\
            \psi&\ge 0,\quad \text{on }\,\partial (B_\delta\cap\Omega ),
        \end{split}
    \end{equation*}
    where $B_\delta$ is the $g$-geodesic ball of radius $\delta$ centered at $p$ such that $B_\delta\cap\Omega \subset \mathcal{U}$. The choice of $N,t,\delta$ only depends on $\kappa^{-1},B$ and the $C^4$-geometry of $(\overline{\mathcal U},g)$.
\end{lemma}
\begin{proof}
    First, \eqref{eq:app;local comparision of metric} gives
    \begin{equation}
        g_\phi^{i\bar j}(\phi_{i\bar j}-\underline \phi_{i\bar j})= g_\phi^{i\bar j}(g_{\phi,i\bar j}-g_{i\bar j}-\underline \phi_{i\bar j})\le n-\kappa   g_\phi^{i\bar j}g_{i\bar j}.
    \end{equation}

There exists a constant $C_1$ depending only on the $C^4$-geometry of $(\overline{\mathcal U},g)$ such that $|\sigma_{i\bar j}|\le C_1 g_{i\bar j}$. This implies
\begin{equation*}
 \left|g_\phi^{i\bar j}\sigma_{i\bar j}\right|\le  C_1  g_\phi^{i\bar j}g_{i\bar j}.
\end{equation*}
Therefore,
\begin{equation}
    \begin{split}
          g_\phi^{i\bar j}\psi_{i\bar j}\le& n-\kappa g_\phi^{i\bar j}g_{i\bar j}+(t-2N\sigma )g_\phi^{i\bar j}\sigma_{i\bar j}-2Ng_\phi^{i\bar j}\sigma_i\sigma_{\bar j}\\
          \le &n+\left(C_1(t+2N\sigma)-\kappa\right) g_\phi^{i\bar j}g_{i\bar j}-2Ng_\phi^{i\bar j}\sigma_i\sigma_{\bar j}.
    \end{split}
\end{equation}
Notice that wherever $\sigma$ is smooth
\begin{equation*}
   (g^{i\bar j}g_{\phi,i\bar j}) (g_\phi^{i\bar j}\sigma_i\sigma_{\bar j})\ge |\partial\sigma|_g^2=\frac{1}{2}.
\end{equation*}
By the elementary inequality, we also have
\begin{equation*}
     (g^{i\bar j}g_{\phi,i\bar j})\le (g_\phi^{i\bar j}g_{i\bar j})^{n-1}\frac{\omega_\phi^n}{\omega^n}. 
\end{equation*}
Hence,
\begin{equation*}
    (g_\phi^{i\bar j}\sigma_i\sigma_{\bar j})\ge \frac{1}{2}\frac{\omega^n}{\omega_\phi^n}(g_\phi^{i\bar j}g_{i\bar j})^{1-n}\ge\frac{1}{2B}(g_\phi^{i\bar j}g_{i\bar j})^{1-n}.
\end{equation*}
Finally, we get
\begin{equation*}
      g_\phi^{i\bar j}\psi_{i\bar j}\le n+\left(C_1(t+2N\sigma)-\kappa\right) g_\phi^{i\bar j}g_{i\bar j}-\frac{N}{B}(g_\phi^{i\bar j}g_{i\bar j})^{1-n}.
\end{equation*}
Take $N>1$ sufficiently large such that $n-\frac{N}{B}x^{1-n}\le\frac{\kappa}{4}x-\kappa$ holds for all $x>0$. Then by letting $t,\delta>0$ sufficiently small, in $B_\delta\cap\Omega $ we have
\begin{equation*}
     g_\phi^{i\bar j}\psi_{i\bar j}\le -\frac{\kappa}{4}\left(1+ g_\phi^{i\bar j}g_{i\bar j}\right).
\end{equation*}

On $\Sigma\cap B_\delta$ we have $\psi=0$. On $\partial B_\delta\cap \Omega$,
\begin{equation*}
    v\ge t\sigma-N\sigma^2\ge (t-N\delta)\sigma\ge 0,
\end{equation*}
if we require in addition $N\delta\le t$.
\end{proof}
\begin{lemma}\label{lem:app;2}
    Let $w\in C^2(\Omega\cap B_\delta)$. Suppose that $w$ satisfies
    \begin{equation*}
        g_\phi^{i\bar j}w_{i\bar j}\ge-C_1(1+g_{\phi}^{i\bar j}g_{i\bar j})\quad \text{in }B_\delta\cap\Omega ,
    \end{equation*}
    and 
    \begin{equation*}
        w\le C_0\rho^2,\quad \text{on } B_\delta\cap \Sigma,\quad w(p)=0,
    \end{equation*}
    where $\rho$ is the distance function to the point $p$. Then $w_\nu(p)\le C$, where $\nu$ is the interior unit normal to $\Sigma$, and $C$ depends on $\kappa^{-1},C_0,C_1,\|w\|_{C^0( B_\delta\cap\Omega )},K$ and the constants $N,t,\delta$ determined in Lemma \ref{lem:app;1}.
\end{lemma}
\begin{proof}
    First, on $B_\delta\cap \Sigma$, $B\rho^2-w\ge 0$ holds for all $B\ge C_0$. Moreover, $B\rho^2-w\ge 0$ is true on $\partial B_\delta$ when $B\ge \delta^{-2} \|w\|_{C^0(B_\delta\cap\Omega )}$. Hence, one can take $B>1$ such that $B\rho^2-w\ge 0$ holds on $\partial(B_\delta\cap\Omega )$.

    By Lemma \ref{lem:app;1}, we can take $A>1$ sufficiently large such that $A\psi+B\rho^2-w\ge 0$ on $\partial (B_\delta\cap\Omega )$ and such that
    \begin{equation*}
         g_\phi^{i\bar j}(A\psi+B\rho^2-w)_{i\bar j}\le0,\quad \text{on }B_\delta\cap\Omega .
    \end{equation*}
    Then, the maximum principle implies that on $\overline{B_\delta\cap\Omega }$, we have
    \begin{equation*}
        A\psi+B\rho^2-w\ge 0.
    \end{equation*}
    Consequently,
    \begin{equation*}
        A\psi_\nu(p)-w_\nu(p)=(A\psi+B\rho^2-w)_\nu\ge 0,
    \end{equation*}
    since $A\psi+B\rho^2-w=0$ at point $p.$
\end{proof}
Fix $\alpha<2n$ and write $\eta=\frac{\sigma_{t_\alpha}}{\sigma_{x_n}}$. Define
\begin{equation*}
    \mathcal{T}:=\nabla^{g}_{\frac{\partial}{\partial t_\alpha}}-\eta\nabla^{g}_{\frac{\partial}{\partial x_n}},
\end{equation*}
and 
\begin{equation*}
    w:=(\phi_{y_n}-\underline \phi_{y_n})^2\pm \mathcal{T}(\phi-\underline \phi).
\end{equation*}
\eqref{eq:app;C1 bound} and \eqref{eq:app;lower sol1} give
\begin{equation*}
    |\mathcal{T}(\phi-\underline \phi)|+(\phi_{y_n}-\underline \phi_{y_n})^2\le C,\quad \text{on } \overline{\mathcal{U}}\cap B_\delta.
\end{equation*}
On $B_\delta\cap \Sigma$, we have $w=0$, and $(\phi_{y_n}-\underline \phi_{y_n})^2\le C\rho^2$.

The computations in \cite[Section 4]{GuanLi} show that
\begin{equation}
    g_\phi^{i\bar j}w_{i\bar j}\ge -C(1+g_\phi^{i\bar j}g_{i\bar j}),
\end{equation}
holds on $\Omega\cap B_\delta$ for some constant $C$ depending on $m^{-1}$ and $B$. Applying Lemma \ref{lem:app;2} implies that \begin{equation}
  \pm((\phi-\underline\phi)_{t_\alpha x_n}-\eta_{x_n}(\phi-\underline\phi)_{x_n})  =(\pm\mathcal{T(\phi-\underline \phi)})_\nu= w_\nu\le C,
\end{equation}
holds at point $p.$ Hence $|\phi_{t_\alpha x_n}(p)|\le C$ holds for some uniform constant. Combining with the early estimates on $|\phi_{t_\alpha t_\beta}(p)|$, we show the upper boundedness of $\mathcal{A}(p)$.

\subsection{Lower bound of $\mathcal{B}$}
Now we further suppose that $\mathcal{B}(p)=\min_{\overline{\mathcal{V}}\cap \Sigma}\mathcal{B}$. It suffices to show
\begin{equation}\label{eq:app ellipticity}
   \sum_{i,j<n}(g_{i\bar j}+\phi_{i\bar j})(p)\xi_i\bar\xi_j\ge c_0|\xi|^2, \quad\forall \xi\in\C^{n-1},
\end{equation}
\begin{proposition}
    There exists a $c_0=c_0(m^{-1},\kappa^{-1},\underline \phi)>0$ such that \eqref{eq:app ellipticity} holds.
\end{proposition}
\begin{proof}
    Let $T_{\C}\Sigma\subset T_\C X$ be the complex tangent bundle of $\Sigma$ and we have the following characterization of elements in $T^{1,0}\Sigma$:
    \begin{equation*}
        T^{1,0}\Sigma=\{\xi\in T^{1,0}X:\, d\sigma(\xi)=0\}.
    \end{equation*}
    In the local coordinates around the point $p$,
    \begin{equation*}
        T^{1,0}\Sigma=\{\xi=\xi_i\frac{\partial}{\partial z_i}\in T^{1,0}X:\, \sum_i\xi_i\sigma_i=0\}.
    \end{equation*}
    Then for all $q\in \overline{\mathcal{V}}\cap \Sigma$, 
    \begin{equation*}
        \mathcal{B}(q)=\min_{\substack{\xi\in T_q\Sigma,\\|\xi|_g^2=1}}g_\phi(\xi,\bar\xi).
    \end{equation*}
    Let $m_0:=\mathcal{B}(q)$. We assume that 
    \begin{equation*}
        m_0=\mathcal{B}(q)=g_{\phi}(\frac{\partial}{\partial z_1},\frac{\partial}{\partial \bar z_1})=g_{1\bar 1}(p)+\phi_{1\bar1}(p).
    \end{equation*}
By \eqref{eq:app second derivative}, at point $p$,
\begin{equation*}
    (\phi-\underline\phi)_{1\bar 1}=(\phi-\underline\phi)_{x_n}\sigma_{1\bar1}.
\end{equation*}
We can assume that $\phi_{1\bar 1}(p)\le \frac{1}{2}(\underline\phi_{1\bar 1}(p)-g_{1\bar 1}(p))$ and $(\phi-\underline\phi)_{x_n}(p)>0$; otherwise, the desired bound has been found. It follows that
\begin{equation*}
    (\phi-\underline\phi)_{x_n}\sigma_{1\bar1}\le-\frac12(\underline\phi_{1\bar 1}+g_{1\bar 1})\le-\frac{\kappa}{2}g_{1\bar 1}.
\end{equation*}
Let $\delta>0$ be small enough so that 
\begin{equation*}
    w=\left|-\sigma_n\frac{\partial}{\partial z_1}+\sigma_1\frac{\partial}{\partial z_n}\right|_g>0,\qquad \text{in } \Omega\cap B_\delta.
\end{equation*}
Define $\zeta=\sum_i\zeta_i\frac{\partial}{\partial z_i}\in T^{1,0}X$ in $X\cap B_\delta$ satisfying
\begin{equation*}
    \begin{cases}
        &\zeta_1=-\frac{\sigma_n}{w},\\
        &\zeta_j=0,\quad 2\le j\le n-1,\\
        &\zeta_n=\frac{\sigma_1}{w},
    \end{cases}
\end{equation*}
    and \begin{equation*}
        \Phi:=(\underline\phi_{j\bar k}+g_{j\bar k})\zeta_j\bar\zeta_k+\frac{(\phi-\underline\phi)_{x_n}\sigma_{j\bar k}\zeta_j\bar\zeta_k}{\sigma_{x_n}}-m_0.
    \end{equation*}
Notice that by \eqref{eq:app second derivative},
\begin{equation*}
    \Phi=(\phi_{j\bar k}+g_{j\bar k})\zeta_j\bar\zeta_k-m_0\ge 0, \qquad \text{on } B_\delta\cap \Sigma,
\end{equation*}
and $\Phi(p)=0$. Moreover, by the computations in the proof of \cite[Proposition 4.4]{GuanLi}, we have
\begin{equation}
    g_\phi^{i\bar j}[(\phi_{y_n}-\underline \phi_{y_n})^2-\Phi]_{i\bar j}\ge -C(1+g_\phi^{i\bar j}g_{i\bar j}), 
\end{equation}
holds in $B_\delta\cap \Omega$ for some uniform constant $C>0$. Recall that we have 
\begin{equation*}
    (\phi_{y_n}-\underline \phi_{y_n})^2-\Phi\le (\phi_{y_n}-\underline \phi_{y_n})^2\le C\rho^2,\qquad \text{on }B_\delta\cap\Sigma.
\end{equation*}
Then, applying Lemma \ref{lem:app;2} to $(\phi_{y_n}-\underline \phi_{y_n})^2-\Phi$ implies that 
\begin{equation*}
    \Phi_{x_n}(p)\ge -C.
\end{equation*}
    By the definition of $\Phi$, we conclude that
    \begin{equation*}
       \phi_{x_nx_n}(p)\le -\frac{C}{\sigma_{1\bar 1}(p)}\le C(\phi-\underline\phi)_{x_n}(p)\le C,
    \end{equation*}
    and\begin{equation*}
    0\le g_{n\bar n}(p)+\phi_{n\bar n}(p)=g_{n\bar n}(p)+\frac{1}{4}(\phi_{x_n x_n}(p)+\phi_{y_n y_n}(p))\le C.
\end{equation*}

To finish the proof, we recall the complex Monge-Amp\`ere equation
\begin{equation*}
    \omega_\phi^n=F(z,\phi)\omega^n,\quad \forall z\in \mathcal{U}.
\end{equation*}
Since, we already have
\begin{equation*}
    |\phi_{t_\alpha t_\beta}|(p)+|\phi_{t_\alpha x_n}|(p)\le C,\qquad \forall \alpha,\beta<2n,
\end{equation*}
the complex Monge-Ampere equation at point $p$ can be deduced to
\begin{equation*}
    F(p,\phi(p))\det g_{i\bar j}(p)=\det(g_{i\bar j}+\phi_{i\bar j})(p)=a(g_{n\bar n}+\phi_{n\bar n})(p)+b.
\end{equation*}
Here $b=b(\phi_{t_\alpha t_\beta}(p),\phi_{t_\alpha x_n}(p))$ is bounded and 
\begin{equation*}
    a=\det ((g_{i\bar j}+\phi_{i\bar j})|_{1\le i,j\le n-1})(p).
\end{equation*}
The upper boundedness of $(g_{n\bar n}+\phi_{n\bar n})(p)$ gives a uniform positive lower bound of $a$, which is equivalent to \eqref{eq:app ellipticity}.
\end{proof}

\section{Improvement of the remainder}\label{sec:sharp}
In this section, we complete the proof of the asymptotics Theorem \ref{thm:asymptotics} by improving the remainder $O(x^\infty)$ of Theorem \ref{thm: asymptotics by power of x} to the decay rate of the next generation of solutions of the homogeneous linearized PDE. The method follows the argument of Fu--Hein--Jiang \cite[Section~4]{FHJ}. For a non-flat base, the step corresponding to Claim~2 in their proof of Proposition~4.4 requires the cylindrical estimate of Theorem~\ref{thm:long-cylinder}.

Let $c\in\R$ be the constant as in Theorem \ref{thm: asymptotics by power of x}. By replacing $\omega_0$ by $\omega_0+\ddbar U_c$ and $u$ by $u-U_c$, Theorem~\ref{thm: asymptotics by power of x} gives
\begin{equation*}
    |(\nabla^{g_0})^k u|_{g_0}=O(x^\infty).
\end{equation*}
To prove Theorem~\ref{thm:asymptotics}, by the standard interior estimates for elliptic estimates with small scale $\sqrt{x}$ (see also \cite[Reduction~4.1]{FHJ}), it suffices to show
\begin{equation}\label{eq: reduction of asymptotics}
    |u|=O\left(x^{-\frac{n}{2}+\frac{1}{4}}e^{-\frac{2\sqrt{\lambda_1}}{\sqrt{x}}}\right).
\end{equation}
Let $\mathring u$ be the circle average of $u$. The Monge-Amp\`ere equation and \cite[Lemma 2.5]{FHJ} imply that
\begin{equation*}
    x^2\mathring u_{xx}+(n+1)x\mathring u_x-(n+1)\mathring u+x^{-1}\Delta_{\omega_D}\mathring u=\mathring G.
\end{equation*}
Here, $\mathring G=(n+1)\left(\Delta_{\omega_0}-\operatorname{Id}\right)\mathring u$, as in Lemma \ref{lem: quasi-linear equation}, we further have
\begin{equation*}
   \begin{split}
        \mathring G=&(n+1)\left(\Delta_{\omega_0}\mathring u-\log\frac{(\omega_0+\ddbar \mathring u)^n}{\omega_0^n}+\log\frac{(\omega_0+\ddbar \mathring u)^n}{(\omega_0+\ddbar u)^n}+u-\mathring u\right)\\
        :=&\cQ+E.
   \end{split}
\end{equation*}
Here,
\begin{equation}\label{eq:def of Q and E}
   \begin{split}
        &\cQ:=(n+1)\left(\Delta_{\omega_0}\mathring u-\log\frac{(\omega_0+\ddbar \mathring u)^n}{\omega_0^n}\right),\\
        &E:=(n+1)\left(\log\frac{(\omega_0+\ddbar \mathring u)^n}{(\omega_0+\ddbar u)^n}+u-\mathring u\right).
   \end{split}
\end{equation}

Let $\lambda_\ell,\varphi_\ell$ denote the eigenvalues and $L^2$-orthonormalized eigenfunctions of the operator $-\Delta_{\omega_D}$ on $D$, where $\ell\in\mathbb N$ and $0=\lambda_0<\lambda_1\le\lambda_2\le...$. We use the Fourier decompositions 
\begin{equation*}
    \mathring u=\sum_{\ell=0}^\infty \mathring u_\ell(x)\varphi_\ell,\quad \mathring G=\sum_{\ell=0}^\infty \mathring G_\ell(x)\varphi_\ell,
\end{equation*}
which converge in $C_{\operatorname{loc}}^\infty$ as usual. Each $\mathring u_\ell$ solves the ODE equation on $x$:
\begin{equation*}
    x^2\mathring u_\ell''(x)+(n+1)x\mathring u_\ell'(x)-(n+1)\mathring u_\ell(x)-\lambda_\ell x^{-1}\mathring u_\ell(x)=\mathring G_\ell (x).
\end{equation*}
Let $\alpha=n+2$. For all $\ell\in\mathbb N^*$ denote
\begin{equation*}
    H_{1,\ell}(x)=\frac{1}{x^{\frac{n}{2}}}I_\alpha\left(2\frac{\sqrt{\lambda_\ell}}{\sqrt{x}}\right),\quad H_{2,\ell}=\frac{1}{x^{\frac{n}{2}}}K_\alpha\left(2\frac{\sqrt{\lambda_\ell}}{\sqrt{x}}\right),
\end{equation*}
where $I_\alpha(s)$ is the modified Bessel function of the first kind and $K_\alpha(s)$ is the modified Bessel function of the second kind.
\begin{proposition}\cite[Proposition 4.2]{FHJ}
    Assume that $ O(x^\infty)$ as $x\to0^+$. Denote the restriction of a function $v$ on the total space to the slice $\{x=t\}$ by $v(t)$. Fix $0<x_0\ll 1$. Then, with all the infinite sums converging in $C^0_{\operatorname{loc}}$, it holds on $(0,x_0]\times D$ that
    \begin{equation}\label{eq: represent formula}
        \begin{split}
            \mathring u(x)=&-\frac{x^{-n-1}}{n+2}\int_{0}^xt^n\mathring G_0(t)dt+\frac{x}{n+2}\int_0^xt^{-2}\mathring G_0(t)dt\\
            &+\sum_{\ell=1}^\infty\left(\frac{\mathring u_\ell(x_0)}{H_{2,\ell}(x_0)}+\frac{2H_{1,\ell}(x_0)}{H_{2,\ell}(x_0)}\int_0^{x_0}t^{n-1}H_{2,\ell}(t)\mathring G_\ell(t)dt\right)H_{2,\ell}(x)\varphi_\ell\\
            &-\sum_{\ell=1}^\infty\left(2H_{1,\ell}(x)\int_0^xt^{n-1}H_{2,\ell}\mathring G_\ell(t)dt\right)\varphi_\ell\\
            &-\sum_{\ell=1}^\infty\left(2H_{2,\ell}(x)\int_x^{x_0}t^{n-1}H_{1,\ell}(t)\mathring G_\ell(t)dt\right)\varphi_\ell.
        \end{split}
    \end{equation}
\end{proposition}

From now on, we repeat the proof in Section 4.2 in \cite{FHJ} with a modified Claim 2. Since Claim 2 is the only point where they used the flatness of $D$, apart from Claim 2, we won't provide a proof for other claims and arguments.

Fix $N\in (0,1)$ once and for all. Define 
\begin{equation*}
    H(x):=x^{-\frac{n}{2}+\frac{1}{4}}e^{-\frac{2\sqrt{\lambda_1}}{\sqrt{x}}}.
\end{equation*}
Given $x_0\in (0,1]$, $C>0$ and $x\in (0,x_0]$, consider the statement
\begin{equation}\label{eq: hypotheses argument}
    \mathbf S_{x_0,C}(x):\ \textnormal{`` $\forall y\in (0,x_0],$ we have that $\max |u(y)|\le$} \begin{cases}
      CH(y)\quad &\text{if $y\in [x_,x_0]$}\\
        CH(x)\left(\frac{y}{x}\right)^N\quad &\text{if $y\in (0,x].$ "}
   \end{cases}
\end{equation}
\begin{proposition}
    Assume that $|u|=O(x^\infty)$. There exist $x_0\in (0,1]$ and $C>0$ such that $\inf\{x\in (0,x_0]: \mathbf S_{x_0,C}(x)\ is\ true\}=0.$
\end{proposition}
\begin{proof}
    We begin by setting notation and explaining some conventions that will be in force throughout the proof. Fix $M>\max\{\frac{3}{2},2-N\}$ and a constant $C_M$ such that $\max|u(x)|\le C_Mx^M$ for all $x\in (0,1]$. We let $C_0$ denote a generic constant that can increase from line to line or even within the same line, but that is not allowed to depend on the constants $x_0,C$, which are still to be chosen, or on any unproved properties of $u$. By contrast, $C$ will always denote the specific constant in \eqref{eq: hypotheses argument}.

    We will show that the proposition holds for all sufficiently small values of $x_0$ and for sufficiently large values of $C$. Thus, there is no harm in assuming that $C\ge 1$ and $x_0\le\frac{1}{2}$. We will also assume that $x_0$ is so small that $x_0\le x_1$ as in \cite[Lemma 4.5]{FHJ}, that the representation formula \eqref{eq: represent formula} holds on $(0,x_0]\times D$, and that $\max|u(x)-\mathring u(x)|\le \frac{1}{10}H(x)$ for all $x\in (0,x_0]$. The latter is possible by Proposition \ref{prop: theta direction}.

    Consider any two numbers $x_0$ and $C$ satisfying these constraints. We begin by observing that if, in addition, $CH(x)\ge C_M x_0^N$, then the statement $\mathbf S_{x_0,C}(x_0)$ is true because $\max |u(x)|\le C_Mx^M$ for all $x\in (0,1]$, where $M\ge N$. Thus, the set of all $x\in (0,x_0]$ for which $\mathbf{S}_{x_0,C}(x)$ is true is not empty.

    The infimum $x_*$, of this set is an element of $[0,x_0]$. We may assume that $x_*>0$ for all admissible choices of $x_0$ and $C$, aiming to derive a contradiction if $x_0$ is small and $C$ is large. Because $\max|u(y)|$ is continuous in $y$, clearly $S_{x_0,C}(x)$ is true for $x=x_*$ but not for $x<x_*$.
    \begin{claim}\label{claim 1}
       The inequality in \eqref{eq: hypotheses argument} with $x=x_*$ is an equality, i.e., $\max|u(x_\ast)|=CH(x_\ast)$.
    \end{claim}
    \begin{proof}[Proof of Claim \ref{claim 1}]
        See \cite[Claim 1, Proposition 4.4]{FHJ}.
    \end{proof}
   For a contradiction, it then clearly suffices to prove that $\max|u(x_*)|\le\frac{5}{6}CH(x_*)$ if $x_0$ is small and $C$ is large. This follows if we can prove that $\max|\mathring u(x_*)|=\frac{2}{3}CH(x_*)$, and doing so will take up the rest of this proof.

    For $t\in (0,x_0],\kappa\in (0,1]$ which is considered to be small, we consider the region $\mathscr A_{t,\kappa}$ as in \eqref{eq: map Psi_t}.
    \begin{claim}\label{claim: claim 2}
    There exist constants $0<\varepsilon_1<c_1<\infty,\varepsilon_2\in (0,\frac{1}{2}), a>0$ independent of $C$ and $x_0$ such that the following holds: 

    For any $Q\in\mathbb N$, there exists a constant $C_Q>0$, and for all $\eta\in (0,M-1)$, there exists a number $x_{0,\eta}>0$ such that if $x_0\le x_{0,\eta}$, then for all $t\in (0,x_0]$ and all $(\ell,Q)\in \{0,0\}\cup(\mathbb N^*\times \mathbb N)$, 
    \begin{enumerate}
        \item \label{i of claim 5.4} for all $\kappa\in [\varepsilon_1\sqrt{t},c_1\sqrt{t}]$, we have that
    \begin{equation}
        |\mathring G_\ell(t)|\le C_Q(1+\lambda_\ell)^{-Q}\left(\frac{\sqrt{t}}{\kappa}\right)^{2Q}\frac{t^\eta}{\kappa^2}\sup_{\mathscr A_{t,\kappa}}|u|;
    \end{equation}
    \item \label{ii of claim 5.4} for all $\kappa\in [\varepsilon_1\sqrt{t},\varepsilon_2]$, we have that
    \begin{equation}
        |\mathring G_\ell(t)|\le C_Q(1+\lambda_\ell)^{-Q}\left(\left(\frac{\sqrt{t}}{\kappa}\right)^{2Q}\frac{t^\eta}{\kappa^2}\sup_{\mathscr A_{t,\kappa}}|u|+e^{-\frac{a}{t}}\right).
    \end{equation}
    \end{enumerate} 
    \end{claim}
     Before giving the proof of Claim \ref{claim: claim 2}, we invite the readers to check that our estimate region $\mathscr A_{t,\kappa}$ takes the same role as $A_r(t)$ in \cite{FHJ}, and their parameter $r$ is replaced by $\kappa$, which shares the same range as $r$.
\begin{proof}[Proof of Claim \ref{claim: claim 2}]
   \eqref{i of claim 5.4}: This is exactly \cite[Claim 2, Proposition 4.4]{FHJ} when their $r\sim \sqrt{t}$, is comparable to $\sqrt{t}.$ This result only depends on the local standard Schauder theory on $\C^n$ and they didn't use the flatness of $D$.

   \eqref{ii of claim 5.4}: Let $a>0$ such that for all $\kappa\in (0,1]$,
   \begin{equation}
       \sup_{\mathscr A_{t,\kappa}}|(\nabla^{g_0})^k(\partial_\theta u)|_{g_0}\le C_k e^{-\frac{2a}{t}},\quad \forall k\in\mathbb N,
   \end{equation}
   holds as in Proposition \ref{prop: theta direction}. Recall that
   \begin{equation}
       \begin{split}
           \mathring G=&(n+1)\left(\Delta_{\omega_0}\mathring u-\mathring u\right)\\
           =&(n+1)\left(\Delta_{\omega_0}\mathring u-\log\frac{(\omega_0+\ddbar \mathring u)^n}{\omega_0^n}+\log\frac{(\omega_0+\ddbar \mathring u)^n}{(\omega_0+\ddbar u)^n}+u-\mathring u\right)\\
           :=&\cQ+E.
       \end{split}
   \end{equation}
   Here, we have
   \begin{equation}
       \cQ=(n+1)\left(\Delta_{\omega_0}\mathring u-\log\frac{(\omega_0+\ddbar \mathring u)^n}{\omega_0^n}\right),
   \end{equation}
   and \begin{equation}
       E=(n+1)\left(\log\frac{(\omega_0+\ddbar \mathring u)^n}{(\omega_0+\ddbar u)^n}+u-\mathring u\right).
   \end{equation}
   By our previous estimates in Proposition \ref{prop: induction} and by sacrificing a small positive part of $2a$, we have
   \begin{equation}
      \sup_{\mathscr A_{t,\kappa}} |(\nabla^{g_0})^kE|_{g_0}\le C_k e^{-\frac{a}{t}},\quad \forall k\in\mathbb N.
   \end{equation}
   Let $\Psi_t$ be the fibration map as in \eqref{eq: map Psi_t} and let $\mathcal{\mathring G}:=(\Psi_t)_\ast \mathring G$, we have
   \begin{equation}\label{eq: control g by Q and e-at}
    \sup_{D} |(\nabla^{g_D})^k\mathcal{\mathring G}|_{g_D}(0)\le C_k \left(\sup_{D\times (-\kappa t^{-\frac{1}{2}},\kappa t^{-\frac{1}{2}})}|(\nabla^{g_{\mathrm{cyl}}})^k(\Psi_t)_\ast \mathcal{Q})|_{g_{\mathrm{cyl}}}+e^{-\frac{a}{t}}\right),\quad \forall k\in\mathbb N.
   \end{equation}
   As in the proof of Proposition \ref{prop: induction}, by taking $R,\rho\sim \kappa t^{-\frac{1}{2}}$, we can show that
   \begin{equation}\label{eq: corollary of prop 4.16}
     |(\nabla^{g_{\mathrm{cyl}}})^k(\Psi_t)_\ast \mathcal{Q})|_{g_{\mathrm{cyl}}}(t)\le C_k \left(\frac{\sqrt{t}}{\kappa}\right)^k\left(e^{-\frac{a}{t}}+( \kappa ^{-2}\sup_{\mathscr A_{t,\kappa}}|u|)^2\right).
   \end{equation}
   Hence, \eqref{eq: control g by Q and e-at} and \eqref{eq: corollary of prop 4.16} yield that
   \begin{equation}
     \sup_{D} |(\nabla^{g_D})^k\mathring G|_{g_D}(t)\le C_k\left(e^{-\frac{a}{t}}+\left(\frac{\sqrt{t}}{\kappa}\right)^k (\kappa^{-2}\sup_{\mathscr A_{t,\kappa}}|u|)^2\right).
   \end{equation}
   By the definition of $\mathring G_\ell(t)$, for $\ell\ge 1$, we have
   \begin{equation}
       (n-1)! G_\ell(t)=\lambda_\ell^{-Q}
 \int_D(\Delta_{\omega_D}^QG(t))\varphi_\ell \omega_D^{n-1},\quad \forall Q\in\mathbb N.
   \end{equation}
   Therefore, for all $\ell\in\mathbb N^\ast$, we have
   \begin{equation}
   \begin{split}
      |\mathring G_\ell (t)|&\le C_{Q}(1+\lambda_\ell)^{-Q}\sup_D  |(\nabla^{g_D})^{2Q}\mathring G(t)|_{g_D}\|\varphi_\ell\|_{L^1(g_D)}\\
      &\le C_Q(1+\lambda_\ell)^{-Q}\left(e^{-\frac{a}{t}}+\left(\frac{\sqrt{t}}{\kappa}\right)^{2Q} (\kappa^{-2}\sup_{\mathscr A_{t,\kappa}}|u|)^2\right).
      \end{split}
   \end{equation}
   The choice of $M$ and $\kappa$ imply that $\kappa^{-2}\sup_{\mathscr A_{t,\kappa}}|u|\le \kappa^{-2} t^{M}\le C_0 t^{M-1}\le C_0t^\eta$. Hence,
   \begin{equation}
      (\kappa^{-2} \sup_{\mathscr A_{t,\kappa}}|u|)^2\le C_0\frac{t^\eta}{\kappa ^2}\sup_{\mathscr A_{t,\kappa}}|u|,
   \end{equation}
   and then we have
   \begin{equation}
        |\mathring G_\ell (t)|
      \le C_Q(1+\lambda_\ell)^{-Q}\left(e^{-\frac{a}{t}}+\left(\frac{\sqrt{t}}{\kappa}\right)^{2Q} \frac{t^\eta}{\kappa^2}\sup_{\mathscr A_{t,\kappa}}|u|\right),
   \end{equation}
   as expected. The proof for $\ell=0$ is verbatim.
\end{proof}
We are now able to estimate the right-hand side of \eqref{eq: represent formula} at $x=x_*$ and prove the desired result, i.e., that $\max|\mathring u(x_*)|\le\frac{2}{3}CH(x_*)$ if $x_0$ is small and $C$ is large. Evaluate \eqref{eq: represent formula} at $x=x_*$, take $L^\infty$ norms over $D\times \{x_*\}$, apply the triangle inequality, and absorb irrelevant numerical constants. This yields the following:
    \begin{equation}
\begin{aligned}
\frac12 \max |\mathring u(x_*)| \le& {}\text{\textcircled{\scriptsize 4}}\,x_*^{\,n-1}\int_0^{x_*}t^n |\mathring G_0(t)|\,dt+\text{\textcircled{\scriptsize 5}}\,x_*\int_0^{x_*}t^{-2}|\mathring G_0(t)|\,dt\\
&+\sum_{\ell=1}^{\infty}\text{\textcircled{\scriptsize 1}}\left(\text{\textcircled{\scriptsize a}}\,\frac{|u_\ell(x_0)|}{H_{2,\ell}(x_0)}+\text{\textcircled{\scriptsize b}}\,\frac{H_{1,\ell}(x_0)}{H_{2,\ell}(x_0)}\int_0^{x_0}t^{n-1}H_{2,\ell}(t)|\mathring G_\ell(t)|\,dt\right)\\
&\qquad\qquad {}\times H_{2,\ell}(x_*) \|\varphi_\ell\|_{L^\infty(D)} \\
&+ \sum_{\ell=1}^{\infty} \text{\textcircled{\scriptsize 3}} \left( H_{1,\ell}(x_*) \int_0^{x_*} t^{n-1}H_{2,\ell}(t) |\mathring G_\ell(t)|\,dt \right) \|\varphi_\ell\|_{L^\infty(D)} \\
&+ \sum_{\ell=1}^{\infty} \text{\textcircled{\scriptsize 2}} \left( H_{2,\ell}(x_*) \int_{x_*}^{x_0} t^{n-1}H_{1,\ell}(t) |\mathring G_\ell(t)|\,dt \right) \|\varphi_\ell\|_{L^\infty(D)}.
\end{aligned}
\label{eq:estimate}
\end{equation}
\begin{claim}\label{claim: claim 3}
    One can choose small $x_0$ and large $C$ such that
    \begin{equation}
        \textnormal{\textcircled{\scriptsize 1}}+ \textnormal{\textcircled{\scriptsize 2}}+ \textnormal{\textcircled{\scriptsize 3}}\le \frac{1}{5}CH(x_*).
    \end{equation}
\end{claim}
\begin{proof}[Proof of Claim \ref{claim: claim 3}]
    The proof follows directly from \cite{FHJ} because they only used \eqref{i of claim 5.4} in Claim \ref{claim: claim 2}. 
\end{proof}
\begin{claim}\label{claim: claim 4}
     One can choose small $x_0$ and large $C$ such that
     \begin{equation}\label{eq: label of 4}
         \textnormal{\textcircled{\scriptsize 4}}\le \frac{1}{20}CH(x_*),
     \end{equation}
       \begin{equation}\label{eq: label of 5}
         \textnormal{\textcircled{\scriptsize5}}\le \frac{1}{20}CH(x_*).
     \end{equation}
\end{claim}
\begin{proof}[Proof of Claim \ref{claim: claim 4}].
    For all $t\in (0,x_*]$ and small $\kappa>0$, if $\mathscr A_{t,\kappa}\subset \{0<x\le x_*\}$, then we have
    \begin{equation}\label{property useful in claim 4}
        \sup_{\mathscr A_{t,\kappa}}|u|\le C_0CH(x_*)\left(\frac{t}{x_*}\right)^N.
    \end{equation}
    Equivalently, \eqref{property useful in claim 4} holds for $t\le e^{-\kappa\sqrt{\frac{2}{n+1}}} x_*$. For all $t\in [e^{-\kappa\sqrt{\frac{2}{n+1}}} x_*,x_*]$, consider $\kappa(t)=\kappa \sqrt{t}$. Similarly, if $t\le e^{-\kappa\sqrt{\frac{2t}{n+1}}} x_*$, we have $\mathscr A_{t,\kappa(t)}\subset \{0<x\le x_*\}$ and \eqref{property useful in claim 4} holds.
    
    Otherwise, we have $t\in (e^{-\kappa\sqrt{\frac{2t}{n+1}}} x_*,x_\ast]$. Let $t_*>0$ such that $ \sup_{\mathscr A_{t,\kappa(t)}}|u|=\max |u|(t_*)$, then if $t_*\le x_*$, we have
    \begin{equation}
         \sup_{\mathscr A_{t,\kappa(t)}}|u|\le  C_0CH(x_*)\left(\frac{t}{x_*}\right)^N.
    \end{equation}
    If $t_\ast\ge x_\ast$, we have 
    \begin{equation}
        \sup_{\mathscr A_{t,\kappa(t)}}|u|=\max |u|(t_*)\le CH(t_*)\le CH(x_*)\frac{H(t_*)}{H({x_*})}\le C_0CH(x_*).
    \end{equation}
    Therefore, \eqref{property useful in claim 4} holds for all $t\in [e^{-\kappa\sqrt{\frac{2}{n+1}}} x_*,x_*]$ with $\kappa(t)$. If we define $\kappa(t)=\kappa$ for $t\le e^{-\kappa\sqrt{\frac{2}{n+1}}} x_*$ and $\kappa(t)=\kappa\sqrt{t}$ for all $t\in [e^{-\kappa\sqrt{\frac{2}{n+1}}} x_*,x_*]$, we have
     \begin{equation}
        \sup_{\mathscr A_{t,\kappa(t)}}|u|\le C_0CH(x_*)\left(\frac{t}{x_*}\right)^N,\qquad \forall t\in (0,x_\ast].
    \end{equation}

    For \eqref{eq: label of 4}: Take $\eta>1$. Since we have $|\mathring G_0(t)|\le C_0\left(e^{-\frac{a}{t}}+\frac{t^\eta}{\kappa(t)^2}\sup_{\mathscr A_{t,\kappa(t)}}|u|\right)$, then we have
    \begin{equation}
        |\mathring G_0(t)|\le C_0\left(e^{-\frac{a}{t}}+\frac{t^\eta}{\kappa(t)^2}CH(x_*)\right).
    \end{equation}
    Therefore,
    \begin{equation}
        \begin{split}
             \textnormal{\textcircled{\scriptsize 4}}\le &C_0x_*^{-n-1}\int_0^{x_*}t^n\left(e^{-\frac{a}{t}}+\frac{t^\eta}{\kappa (t)^2}\frac{t^N}{x_*^N}CH(x_*)\right)dt\\
             \le&C_0e^{-\frac{a}{x_*}}+C_0CH(x_*)x_*^{\eta-1}\le \frac{1}{20}CH(x_*).
        \end{split}
    \end{equation}

       For \eqref{eq: label of 5}: Similarly, we have
       \begin{equation}
            \begin{split}
             \textnormal{\textcircled{\scriptsize 5}}\le &C_0x_*\int_0^{x_*}t^{-2}\left(e^{-\frac{a}{t}}+\frac{t^\eta}{\kappa (t)^2}\frac{t^N}{x_*^N}CH(x_*)\right)dt\\
             \le&C_0e^{-\frac{a}{2x_*}}+C_0CH(x_*)x_*^{\eta-1}\le \frac{1}{20}CH(x_*).
        \end{split}
       \end{equation}
       Hence, \eqref{eq: label of 4} and \eqref{eq: label of 5} hold as expected if $x_0$ is sufficiently small and $C$ is sufficiently large.
\end{proof}
\end{proof}

\end{appendix}
\bibliographystyle{alpha}
\bibliography{references}

\bigskip
\footnotesize
Longteng Chen, \textsc{Universit\'e Paris-Saclay, CNRS, Laboratoire de Math\'ematiques d’Orsay, 91405 Orsay, France}\par\nopagebreak
Email address: \texttt{longteng.chen@universite-paris-saclay.fr}\par\nopagebreak

\bigskip
\footnotesize
Zehao Sha, \textsc{C. N. Yang Institute for Mathematics and Fundamental Physics, 230088 Hefei, China}\par\nopagebreak
Email address: \texttt{zhsha@imfp.org.cn}\par\nopagebreak

\end{document}